\documentclass[moor]{informs2}

\normalfont\normalsize

\usepackage[utf8]{inputenc}
\usepackage{natbib}
\NatBibNumeric
\def\bibfont{\small}%
\bibpunct[, ]{[}{]}{,}{n}{}{,}%

\TheoremsNumberedThrough
\EquationsNumberedThrough

\usepackage{amsmath}
\usepackage{amssymb}
\usepackage{bm}
\usepackage{float}
\usepackage[ruled,vlined,linesnumbered]{algorithm2e}
\usepackage{enumerate}
\usepackage{booktabs}
\usepackage{array}
\usepackage{tabularx}
\usepackage{adjustbox}
\usepackage{placeins}
\usepackage{graphicx}
\usepackage{xspace}
\usepackage[colorlinks=true,linkcolor=blue,citecolor=blue,urlcolor=blue]{hyperref}
\usepackage{bbding}

\SetKwInput{Require}{Require}
\SetKwInput{Ensure}{Ensure}
\SetKwFor{ForAll}{for all}{do}{}
\SetArgSty{textnormal}
\SetCommentSty{textnormal}
\SetKwComment{AlgoHeading}{}{}
\DontPrintSemicolon
\SetNlSty{textnormal}{}{:}
\SetAlgoNlRelativeSize{-1}
\SetNlSkip{2pt}
\SetInd{0.35em}{0.65em}
\SetVlineSkip{0.35ex}

\renewenvironment{proof}[1][Proof.]{%
  \Trivlist
  \item[\hspace*{1em}\hskip\labelsep{\it #1\enskip}]\parskip=5pt plus 1pt minus 1pt\relax\ignorespaces
}{%
  \unskip\nobreak\hfill\Halmos
  \endTrivlist\addvspace{0pt}
}

\usepackage{etoolbox}
\newcommand{\classparagraphs}{\parindent=1em\parskip=0pt\relax}
\AtBeginEnvironment{algorithm}{\classparagraphs}
\AtBeginEnvironment{table}{\classparagraphs}
\AtBeginEnvironment{figure}{\classparagraphs}
\AtBeginEnvironment{definition}{\par\addvspace{6pt plus 2pt minus 1pt}}
\AtBeginEnvironment{remark}{\par\addvspace{6pt plus 2pt minus 1pt}}

\DeclareTextSymbolDefault{\textsection}{OMS}

\def\tr{^{\intercal}}
\def\Re{{\mathbb R}}
\def\mr#1{\mathrm{#1}}
\def\Sol{\mr{Sol}}
\def\BB{B\&B\xspace}
\def\BC{B\&C\xspace}
\def\rt{$\mt{r}$-$\mt{t}$\xspace}
\def\vc#1{\bm{#1}}
\def\mt#1{\mathtt{#1}}
\def\mc#1{\mathcal{#1}}

\hypersetup{
  pdftitle={Scalable Parallel Branch-and-Cut for Combinatorial Optimization with Linear Side Constraints via Decision Diagrams},
  pdfauthor={Xiao Li, Danial Davarnia},
  pdfkeywords={Decision diagrams, branch-and-cut, scalable parallelization}
}

\begin{document}

\RUNAUTHOR{Li and Davarnia}
\RUNTITLE{Scalable Parallel Branch-and-Cut via Decision Diagrams}
\TITLE{Scalable Parallel Branch-and-Cut for Combinatorial\\ Optimization with Linear Side Constraints\\ via Decision Diagrams}

\ARTICLEAUTHORS{%
\AUTHOR{Xiao Li}
\AFF{Edwardson School of Industrial Engineering, Purdue University, West Lafayette, IN, USA, \EMAIL{li5868@purdue.edu}}
\AUTHOR{Danial Davarnia \Envelope}
\AFF{Edwardson School of Industrial Engineering, Purdue University, West Lafayette, IN, USA, \EMAIL{ddavarn@purdue.edu}}
}

\ABSTRACT{%
Parallel branch-and-bound is difficult to scale because node-processing costs vary widely and coordination incurs substantial overhead. Decision diagrams (DDs) offer a promising alternative, but existing parallel DD-based approaches largely exclude general side constraints, which pose fundamental challenges for DD representations. We develop an exact parallel DD-based branch-and-cut framework for combinatorial optimization with general linear side constraints. The framework represents the combinatorial core using DDs and incorporates side constraints through two novel mechanisms: partial-path filtering, which generalizes classical arc filtering and strengthens DD relaxations by eliminating infeasible combinations of consecutive decisions, and a subgradient-based certificate search, which jointly exploits side constraints for pruning while preserving the DD network structure. These mechanisms enable graph-based bounding and pruning, while branching generates independent DD subproblems. Prescribed DD widths and processing budgets regulate computational effort across nodes, facilitating load balancing without routinely solving costly linear programs. We establish the validity of the pruning rules and prove algorithmic correctness and finite termination. Computational experiments across five benchmark problem families demonstrate near-linear scalability and substantial improvements over FiberSCIP in solution time, memory usage, and speedup on up to 32 cores. Further experiments demonstrate the robustness of parallel speedup to variations in the number and tightness of side constraints.
}


\maketitle
\setlength{\parindent}{0pt}
\setlength{\parskip}{6pt plus 2pt minus 1pt}

\section{Introduction}\label{sec:Intro}

Effective parallelization of branch-and-bound (\BB) remains a fundamental challenge in discrete optimization. Although different branches can be explored concurrently, the search generates its own workload as bounds improve, incumbents change, and nodes are pruned. Subproblems that appear similar can require very different amounts of computation, and a costly linear programming (LP) relaxation can delay the creation of children that other processors could explore. Sharing cuts and branching information can reduce the search, but also introduces communication and synchronization costs \citep{gendron1994,ralphs2018parallel,shinano2018fiberscip}. These difficulties have motivated sustained efforts to improve the scalability of parallel mixed-integer optimization \citep{koch2012million}.
A relaxation that reduces the number of nodes in a sequential search may still leave processors waiting for a few expensive node computations in parallel. The choice of relaxation must therefore account for both bound strength and the ability to distribute computational effort across workers.

Decision diagrams (DDs) offer an appealing basis for addressing this question. A DD represents sequences of decisions as paths through a layered acyclic graph. When an exact representation becomes too large, merging states produces a relaxation whose construction is controlled by a prescribed width. A longest-path computation then provides a dual bound for a maximization problem, and branching on DD states generates subproblems that can be processed independently \citep{bergman2016optimization,bergman2016discrete,kataru:da:ja:2026}. The parallel search framework of \citet{bergman2014ddx10} and \citet{tardivo2026gpu} exploit these properties for pure combinatorial optimization problems. Many real-world optimization problems, however, are not purely combinatorial but instead involve a combinatorial core augmented by general linear side constraints~\citep{fisher1981lagrangian}.
Examples arise in kidney exchange~\citep{barkel2026operational}, sports timetabling~\citep{vanbulck2020robinx}, nurse rostering~\citep{burke2004state}, genome scaffolding~\citep{epain2024global}, and beyond.
Extending the advantages of DD-based approaches established for pure combinatorial problems to this more general setting presents a fundamental challenge. In particular, inequalities that couple decisions across multiple stages can render paths infeasible without affecting the structure of a DD representing only the combinatorial core. Explicitly incorporating the accumulated activities of these inequalities into the DD states can substantially increase the diagram size. An effective extension must therefore exploit the side constraints to accelerate the search while preserving control over the computational effort required at each search-tree node.

We develop an exact parallel branch-and-cut (\BC) framework,
termed DD~\BC, for optimization problems in which feasible
solutions are represented by individual DD paths satisfying
general linear inequalities. These inequalities enter DD-based node processing directly. The choice of node relaxation distinguishes the framework from approaches that add DD bounds to an integer programming (IP) solver. For example, \citet{tjandraatmadja2021incorporating} use propagation and Lagrangian relaxation to account for constraints outside a conflict-graph DD, and pass its bound to SCIP after the node's LP relaxation has been solved. A successful bound eliminates further search below the node, while retaining the cost of that LP solve. In DD B\&C, the worker builds a DD relaxation, filters it using the inequalities, and computes a longest-path bound. Then, specialized graph-based pruning tests operate on the diagram. A node can consequently be pruned or divided into child DD subproblems through graph computations alone. Controlling the DD size and the computational effort devoted to these tests promotes a more uniform distribution of graph-based computational workloads across workers. The method can thus incorporate the side constraints throughout the search while avoiding large node LPs that would disrupt this balance.

The first mechanism in the design of DD~\BC is
partial-path filtering. Problem-specific constraints can sometimes be enforced directly in DD transitions, as in the approach of \citet{coppe2022srflp} for constrained facility layout. Our filter accepts general linear inequalities and tests their implications for sequences of consecutive decisions.
Classical single-arc filtering is a special case of our procedure with partial paths of length one \citep{cire2013multivalued,bergman2016optimization}. Longer partial paths expose conflicts among decisions that individual arc tests can miss. This added flexibility in choosing the partial-path length
and the number of filtering rounds provides explicit control
over the computational effort devoted to strengthening the
relaxation at each node. Original side constraints and valid cuts enter through the same procedure, so constraints can be added during search without designing a new state representation for each one.

The second mechanism underlying the design of DD~\BC jointly
exploits the inequalities to determine whether an entire
search-tree node can be pruned. Lagrangian DD methods incorporate constraints into arc weights to strengthen objective bounds \citep{bergman2015lagrangian,hooker2019improved}. \citet{castro2020mdd}, for example, use multipliers optimized at the root to bound descendants in a constraint-programming search. Our procedure searches for a certificate that the DD relaxation
at a given search-tree node contains no solution that satisfies the side constraints and improves upon the incumbent objective value simultaneously.
The procedure can also certify infeasibility before an incumbent is available. A subgradient method updates the weights, closing the node as soon as a certificate is found. A prescribed iteration budget limits the effort devoted to this test, and an inconclusive test leaves the node available for branching. A DD-flow LP tests the same convex-hull infeasibility condition directly and can be used selectively on small diagrams.

Another closely related line of work \citep{karahaliosColumnElimination} also combines relaxed DDs with Lagrangian relaxation, but follows a fundamentally different algorithmic paradigm centered on the successive refinement of an arc-flow formulation associated with a single DD. The method maintains an evolving DD representation, alternates between solving an arc-flow LP or IP and refining the representation to exclude infeasible sequences, and employs Lagrangian relaxation to accelerate the solution of the arc-flow LP while supporting refinement and arc fixing. The authors also investigate branching on problem-specific disjunctions in the context of vertex coloring with computational experiments on a single CPLEX thread.
In contrast, our DD B\&C framework is organized around DD-based branching. At each search node, a DD is constructed subject to a prescribed width limit, and an incumbent-augmented certificate that explicitly accounts for linear side constraints is used to prune the node directly. When budgeted local processing is inconclusive, branching on DD states generates new DD subproblems that can be distributed among parallel workers. Whereas the successive refinement and repeated solution of LP/IP formulations in the aforementioned work introduce sequential computational dependencies, our framework makes the generation and distribution of DD subproblems an integral part of the algorithmic design. In particular, the construction width, filtering range, and certificate budget jointly regulate the amount of local computational effort expended before pruning or branching. This design integrates the treatment of general linear inequalities with the generation of subproblems of more comparable computational costs, thereby providing a basis for effective load balancing and scalable parallel search.

The treatment of the children completes this design. \citet{gonzalez2020integrated} use DD states to define subproblems and delegate selected ones to an IP solver. DD B\&C processes its children within the same DD framework, using either exact-cutset branching or finite-domain branching to ensure convergence. Each node carries the restrictions and inequalities needed for its local computations, and workers exchange open nodes and incumbent updates. A path calculation traverses the diagram in layer order, giving the worker a direct measure of the work required for each pass. With similar diagram sizes and bounded numbers of passes, inequalities can be processed through tasks whose effort is easier to regulate across processors.
We establish the validity of the pruning rules and finite termination of the search, and relate parallel execution time to the total work, dependencies between parent and child nodes, and coordination overhead. The analysis identifies the conditions under which the proposed node operations can support efficient use of additional processors.

Our computational study encompasses five widely studied
families of constrained combinatorial problems, spanning graph optimization, sequencing, and facility layout. On a parallel benchmark drawn from these instances, DD~\BC achieves family-level geometric-mean speedups ranging from 24.9 to 31.2 at 32~threads relative to its own single-thread running times, substantially outperforming FiberSCIP in solution time, memory usage, and parallel scalability. A further experiment varies the number and tightness of the side constraints and retains high speedups as the constrained problems become more demanding. Together with measurements of worker activity and search effort, these results support the use of DD-based node processing to extend effective parallel exact search to combinatorial problems with general linear side constraints.

The remainder of this paper is organized as follows.
Section~\ref{sec:background} reviews the basics of DDs and DD-based \BB and introduces the problem setting. Section~\ref{sec:filtering} develops the partial-path filtering framework. Section~\ref{sec:prune} presents the DD-based bounding and certificate-based pruning mechanisms, together with an optional acceleration technique based on the DD-flow LP. Section~\ref{sec:Alg} introduces the branching strategies, establishes the correctness and convergence of the proposed
algorithm, and analyzes its parallel execution. Finally,
Section~\ref{sec:computation} presents the computational results.

\medskip\noindent\textbf{Notation.} We use typewriter font for DDs and their graph notation (e.g., \(\mt{D}\), \(\mt{U}\), \(\mt{A}\), \(\mt{u}\), \(\mt{a}\), \(\mt{P}\), \(\mt{l}\), and \(\mt{w}\)), and calligraphic font for solution sets and collections of paths (e.g., \(\mathcal{X}\) and \(\mathcal{P}\)). Vectors are bold lowercase and matrices are uppercase. Individual symbols are defined where they first appear. For a set \(\mathcal{X}\subseteq\mathbb{R}^n\), \(\operatorname{conv}(\mathcal{X})\) denotes its convex hull. All theory is stated in maximization form, and problem families implemented as minimization problems are normalized by sign conversion.

\section{Preliminaries}\label{sec:background}
In this section, we describe the optimization problem under study, review the relevant DD preliminaries and the basics of DD-based branch-and-bound, and introduce different forms of valid cuts that can be incorporated throughout the branch-and-cut procedure.

\subsection{Problem Description and DD Background}\label{subsec:dd_preliminaries}

We study discrete optimization problems with a core combinatorial structure and linear side constraints that can be expressed as
\begin{equation}
\label{eq:main_problem}
z^\star=\max\{\boldsymbol{c}^\top\boldsymbol{x}\mid \boldsymbol{x}\in\mathcal{C},\ A\boldsymbol{x}\le\boldsymbol{b}\},
\end{equation}
where \(\mathcal{C}\subseteq\mathbb{Z}^n\) is a bounded integer set representing the combinatorial structure, and linear constraints \(A\boldsymbol{x}\le\boldsymbol{b}\) with \(A\in\mathbb{R}^{m\times n}\) and \(\boldsymbol{b}\in\mathbb{R}^m\) capture additional requirements.

We use DDs to represent $\mathcal{C}$ through a graphical model. Let \(N:=\{1,\ldots,n\}\) index the decision variables and let \(\operatorname{dom}(x_j)\subseteq\mathbb{Z}\) be the finite domain of variable \(x_j\), for \(j\in N\). A DD is a layered directed acyclic multigraph, denoted by \(\mathtt D=(\mt U,\mt A,\mt l(.))\). Its node set $\mt U$ is partitioned into layers \(\mt U=\bigcup_{j=1}^{n+1}\mt U_j\), with a root node \(\mt r\in\mt U_1\) and a terminal node \(\mt t\in\mt U_{n+1}\).
Its arc set $\mt A$ is partitioned as \(\mt A=\bigcup_{j=1}^n\mt A_j\), where each arc \(\mt a\in\mt A_j\) runs from layer \(j\) to layer \(j+1\). We write \(\mt{tail}(\mt a)\) and \(\mt{head}(\mt a)\) for its tail and head endpoints, respectively. We use \(\delta^-(\mt u)\) and \(\delta^+(\mt u)\) to denote the arcs entering and leaving node \(\mt u\). The \textit{width} of the DD is defined by \(\operatorname{width}(\mathtt D)=\max_j|\mt U_j|\), the size of its largest node layer.

Each root-to-terminal ($\mt r$-$\mt t$) path, defined as \(\mt P=(\mt a_1,\ldots,\mt a_n) \in \mt{A}_1 \times \dotsc \times \mt{A}_n\), encodes a complete assignment of the decision variables. The labeling \(\mt l:\mt A\to\mathbb Z\) assigns each arc \(\mt a\in\mt A_j\) a value \(\mt l(\mt a)\in\operatorname{dom}(x_j)\), interpreted as setting \(x_j=\mt l(\mt a)\).
Arcs leaving a common node carry distinct labels, and every node lies on at least one $\mt r$-$\mt t$ path. Thus, a path \(\mt P=(\mt a_1,\ldots,\mt a_n)\) represents the vector \(\boldsymbol x^{\mt P}\) with \(x_j^{\mt P}=\mt l(\mt a_j)\). We denote the set of all solutions represented by $\mt r$-$\mt t$ paths of \(\mathtt D\) by \(\operatorname{Sol}(\mathtt D)\).

A DD may represent a target set exactly or approximate it from outside or inside. For the integer set \(\mathcal C\), the DD is \textit{exact} if \(\operatorname{Sol}(\mathtt D)=\mathcal C\), \textit{relaxed} if \(\mathcal C\subseteq\operatorname{Sol}(\mathtt D)\), and \textit{restricted} if \(\operatorname{Sol}(\mathtt D)\subseteq\mathcal C\). When an exact DD becomes prohibitively large, its width can be controlled by \textit{merging} nodes within each layer based on their state values, thereby keeping the diagram size manageable at the cost of obtaining a relaxed DD whose paths may represent solutions outside $\mathcal C$. We refer interested readers to Section~6 of \citet{bergman2016discrete} for a detailed treatment of constructing DD relaxations for various combinatorial structures.

Arc weights allow optimization over a DD through a longest-path computation. In particular, for the linear objective function in~\eqref{eq:main_problem}, a weight function \(\mt w:\mt A\to\mathbb R\) assigns weights \(\mt w(\mt a)=c_j\mt l(\mt a)\) to each arc \(\mt a\in\mt A_j\). As a result, maximizing $\boldsymbol{c}^\top\boldsymbol{x}$ over \(\mathcal C\) reduces to a longest-path computation on an exact DD with those arc weights.
For a relaxed DD, the resulting longest-path value provides an upper (dual) bound, whereas for a restricted DD, it provides a lower (primal) bound.
We denote a DD $\mt{D}$ equipped with an arc-weight mapping $\mt{w}$ by $[\mt{D} \mid \mt{w}(.)]$ and refer to it as a \textit{weighted} DD.

Despite their relatively simple representation, DDs have emerged as a powerful tool in optimization owing to their network structure and the ability to construct relaxations within the same representational space through state merging. Over the past two decades, these properties have been exploited to tackle challenging optimization problems across a wide range of domains, often proving effective in settings where traditional methods and solvers struggle. Examples include stochastic optimization \citep{Hooker2022SDD}, two-stage stochastic programming \citep{LozanoSmith2022BDD,salemi:davarnia:2022,MacNeilBodur2024BDD}, mixed-integer programming \citep{davarnia:2021,salemi:da:2023}, and global optimization of mixed-integer nonlinear programs \citep{davarnia:ki:2025,davarnia:ki:qi:2026}, among others. We refer the interested reader to
\citep{castro2022survey,vanhoeve2024introduction} for comprehensive accounts of DD-based optimization techniques and their applications.

\subsection{DD-Based Branch-and-Bound}\label{subsec:ddbb}

When relaxed DDs are used, solving the integer program to optimality generally requires a DD-based branch-and-bound (\BB) procedure~\citep{bergman2016discrete,bergman2016optimization}, which progressively refines the relaxed DD by unmerging previously merged nodes represented by a \BB tree.
Here, we briefly describe this procedure for a DD modeling a combinatorial set $\mathcal{C}$ without side constraints.

We refer to a node in the \BB tree as a \BB node, whereas nodes in a DD are referred to simply as DD nodes.
As in standard branch-and-bound, the DD-based \BB maintains an \emph{incumbent} throughout the search, representing the best feasible solution found so far, with objective value denoted by~$\underline{z}$. Such an incumbent may be obtained using heuristic methods or width-controlled restricted DDs. At each \BB node, a width-limited relaxed DD is constructed to provide a dual bound for the corresponding branch.
The node is pruned if any of the following conditions holds: (i) the optimal path is feasible for the original problem; (ii) the dual bound is no better than the current incumbent; or (iii) the relaxed DD contains no root-to-terminal path.
At any point during the search, the maximum dual bound among all unpruned \BB nodes provides an upper bound $\overline{z}$ for the original problem.

When a \BB node is not pruned, branching is performed by identifying a \emph{cutset} in its associated DD, defined as a set of \emph{exact} DD nodes that intersects every root-to-terminal path. A DD node is exact if every node on every path from the root to that node is unmerged. Once a cutset is identified, a \textit{child DD} is created for each cutset node, with the corresponding exact node serving as the root of the child DD. This produces a new, potentially tighter relaxation with an improved dual bound for that branch. The process continues until the dual bounds converge from above to the optimal value. We refer interested readers to \citet{vanhoeve2024introduction} for a detailed treatment of the DD-based \BB procedure. %

To formalize the notation, at each node $v$ of the \BB tree, we denote by $\mt{D}_v^c$ the relaxed DD created as a child of the DD associated with the parent \BB node, referred to as the \textit{parent DD}, along the corresponding branch. As described previously, the root of $\mt{D}_v^c$ is a member of the exact cutset of the parent DD. In contrast, we denote by $\mt{D}_v^p$ the subgraph consisting of all paths from the root of the parent DD to the root of $\mt{D}_v^c$. We denote by $\mt{D}_v$ the DD obtained by concatenating $\mt{D}_v^p$ above $\mt{D}_v^c$, so that every path first traverses $\mt{D}_v^p$ and then $\mt{D}_v^c$, and refer to it as the DD associated with node $v$.
This representation generalizes the traditional DD-based \BB
framework commonly employed in the DD literature, which typically
retains only the longest-path value in $\mt{D}_v^p$. In the presence
of side constraints, however, it is necessary to retain the entire
subgraph, as a single longest path does not capture the potentially
distinct contributions of all partial paths in $\mt{D}_v^p$ to
the side constraints. For an illustration of why this
information is necessary, we refer the reader to
Appendix~\ref{app:dd_prelim_details}.

Accordingly, the \BB-induced restriction associated with node $v$, denoted by $\mathcal{C}_v$, contains all solutions in $\mathcal{C}$ that satisfy the variable assignments induced by at least one path in $\mt{D}_v^p$. At the root node $v_0$ of the \BB tree, we have $\mathcal{C}_{v_0}=\mathcal{C}$. To compute a dual bound for $\max \{\vc{c}^\top \vc{x} \mid \vc{x} \in \mc{C}_v\}$ at node $v$, it suffices to sum the values of the longest \rt paths in $\mt{D}_v^p$ and $\mt{D}_v^c$, or, equivalently, to compute the value of the longest \rt path in $\mt{D}_v$.

The aforementioned \BB procedure applies to discrete optimization problems whose feasible regions are fully characterized by the combinatorial structure represented by the DD. This limits its direct applicability to problems that also involve side constraints capturing additional requirements beyond the core combinatorial structure. To incorporate such side constraints within the DD-based \BB framework, two fundamental components must be developed. First, the construction of DD relaxations at each \BB node must account for the side constraints. Second, the pruning rules must be adapted to reflect their impact. For parallelization, the methods developed for both components must also possess a sufficiently uniform structure to support efficient distribution across multiple compute cores. We address the first component in Section~\ref{sec:filtering} and the second in Section~\ref{sec:prune}.

\subsection{Cutting Plane Integration}\label{subsec:cuts}

When the feasible region of the discrete optimization problem is defined solely by the combinatorial set, constructing a node $v$ of the \BB tree as described in Section~\ref{subsec:ddbb} requires retaining only the value of the longest \rt path in $\mt{D}_v^p$ to compute the dual bound. In our setting for \eqref{eq:main_problem}, however, this information is insufficient because the side constraints may take different values along different paths in $\mt{D}_v^p$. Therefore, for each such node, we keep the entire subgraph $\mt{D}_v^p$. Accordingly, the \BB-induced restriction associated with node $v$, which we refer to as the \textit{node subproblem}, together with its bound, is defined as follows:

\begin{equation}
\label{eq:dd_node_core}
\mathcal{S}_v := \{\boldsymbol{x} \in \mathcal{C}_v : A\boldsymbol{x} \le \boldsymbol{b}\}, \qquad z_v^\star := \max\{\boldsymbol{c}^\top\boldsymbol{x} \mid \boldsymbol{x} \in \mathcal{S}_v\}.
\end{equation}
By convention, $z_v^\star = -\infty$ when $\mathcal{S}_v = \emptyset$.

In a branch-and-cut (\BC) procedure, cutting planes are used to strengthen a node relaxation while preserving its feasible solutions. A linear inequality $\boldsymbol\alpha^\top\boldsymbol x\le\beta$ is valid at node~$v$ if it is satisfied by every $\boldsymbol x\in\mathcal S_v$, so adding it does not change $\mathcal S_v$. In our framework, such cuts can be incorporated directly into the side constraints of the node subproblem. In particular, at a fixed node~$v$, the system $A\boldsymbol x\le\boldsymbol b$ henceforth denotes the original side constraints together with any local or global cutting planes generated for that node subproblem; accordingly, $m$ denotes the total number of these inequalities. A global cut is valid for the original feasible set $\mathcal S_{v_0}$ and can therefore be used throughout the \BB tree, whereas a local cut is valid only at the node where it is generated and its descendants.

In general, three types of cutting planes may be generated throughout the \BB search. First, cuts may be derived from the core combinatorial structure while accounting for the variable fixings imposed at a given node, which we refer to as combinatorial structure-specific cuts. Second, cuts may be obtained by strengthening the side constraints for a particular branch using established techniques such as disjunctive programming, split cuts, and Chv\'atal--Gomory cuts. Third, cuts may be generated directly from the DD relaxation at a node by exploiting its graphical structure; we refer interested readers to \citet{davarnia2020outer} and \citet{qiu:da:2026} for several such approaches based on cut-generating linear programs and intersection-cut methods. Regardless of the type of cutting plane generated at a node, we incorporate all such cuts into the side-constraint system $A\boldsymbol x\le\boldsymbol b$, thereby obtaining a unified treatment.

\section{Partial-Path Filtering} \label{sec:filtering}

A key component of any \BB scheme is a systematic procedure for constructing a relaxation at each \BB node that can be solved efficiently to obtain a valid dual bound. In DD-based \BB, this is accomplished by constructing a new DD rooted at a node in the exact cutset of its parent DD. In the presence of side constraints, however, these constraints must also be incorporated into the construction of the new DD to obtain sufficiently strong relaxations and, consequently, effective dual bounds.

A direct approach for incorporating side constraints is through \textit{refinement}, whereby solutions violating a constraint are excluded from the DD through an operation known as \textit{separation}; see \citet{bergman2016optimization} for a detailed account. Although separation can tightly incorporate a constraint into a DD, it may be computationally expensive, as the refinement process can substantially increase the size of the diagram and, in the worst case, lead to exponential running time. Moreover, the degree of refinement required can vary considerably across DDs. This variability is particularly undesirable in a parallel \BB setting, where predictable and balanced computational workloads are essential for achieving effective scalability.

At the other end of the spectrum is \textit{filtering} \citep{cire2013multivalued,bergman2016optimization}, which provides a considerably less expensive mechanism for incorporating side constraints. Filtering removes an arc associated with a variable value whenever that value can be certified as infeasible with respect to a constraint, accounting for the most favorable possible values of the remaining variables. Such tests can be performed efficiently and can eliminate certain infeasible portions of a DD without modifying its underlying structure. Their strength, however, is inherently limited, because each filtering decision considers the implication of a constraint for an individual variable value while treating the remaining variables through their most favorable values. Consequently, many infeasible paths may remain in the DD, resulting in a weaker representation of the side constraints.

Refinement and filtering therefore represent two ends of a fundamental tradeoff. Refinement can incorporate side constraints strongly, but at the cost of potentially high and highly variable computational effort. Filtering is computationally inexpensive and predictable, but may capture only limited implications of the side constraints. For a parallel DD-based \BB framework, neither extreme is entirely satisfactory. An effective mechanism should strengthen the DD relaxation while retaining the computational regularity needed for balanced parallel execution.

In this section, we introduce \textit{partial-path filtering}, a generalization of classical filtering that establishes a connection between filtering and refinement within a unified framework. Rather than restricting filtering to individual variable values or performing refinement through full separation, partial-path filtering controls the extent to which the implications of a side constraint are propagated along paths in the DD. By varying this filtering range, the procedure can interpolate between the inexpensive but weaker filtering operation and the stronger but more computationally demanding refinement procedure. This provides a flexible mechanism for trading relaxation strength against computational effort, making the approach adaptable to a broader range of problem structures and computational settings. We establish the fundamental properties of partial-path filtering, characterize its relationship with classical filtering and refinement through separation, and analyze its computational complexity under different filtering settings.

\subsection{Partial-Path Separation and Infeasibility} \label{subsec:IP}

Consider a DD $\mt{D} = (\mt{U}, \mt{A}, \mt{l}(.))$ with $n$ arc layers. We refer to an arc sequence $\mt{P} = (\mt{a}_k, \mt{a}_{k+1}, \dotsc, \mt{a}_l) \in \mt{A}_k \times \mt{A}_{k+1} \times \dotsc \times \mt{A}_l$, for some $1 \leq k \leq l \leq n$, as a \textit{partial path} of $\mt{D}$ if $\mt{head}(\mt{a}_i)=\mt{tail}(\mt{a}_{i+1})$ for all $i\in\{k,\dotsc,l-1\}$. Such a partial path encodes a partial assignment $(x_k, x_{k+1}, \dotsc, x_l)$, where $x_i = \mt{l}(\mt{a}_i)$ for all $i \in \{k, \dotsc, l\}$. We refer to the number of arcs in a partial path as the \textit{length} of the partial path.
Given a weighted DD $[\mt D\mid\mt w(.)]$ and a partial path $\mt{P} = (\mt{a}_k, \dotsc, \mt{a}_l)$, we define the \emph{weight} of $\mt{P}$ as the sum of the weights of its arcs, that is, $\sum_{i=k}^l \mt{w}(\mt{a}_i)$.

\begin{definition} \label{def:separation}
We define the process of ``excluding'' a partial path $\mt{P}$ from $\mt{D}$ as the \textit{separation} of $\mt{P}$ from $\mt{D}$. Formally, after separation, the resulting DD contains no partial path $\bar{\mt{P}} = (\bar{\mt{a}}_k, \bar{\mt{a}}_{k+1}, \dotsc, \bar{\mt{a}}_l)$ with $\mt{tail}(\bar{\mt{a}}_k) = \mt{tail}(\mt{a}_k)$ and $\mt{l}(\bar{\mt{a}}_i) = \mt{l}(\mt{a}_i)$ for all $i \in \{k, \dotsc, l\}$. Specifically, let $\tilde{\mt{D}}$ be the resulting DD after applying separation of $\mt{P}$. Then, we have $\Sol(\tilde{\mt{D}}) = \Sol(\mt{D}) \setminus \{\bar{\vc{x}} \in \Sol(\mt{D}):\text{every } \mt{r}\text{--}\mt{t} \text{ path of } \mt{D} \text{ that encodes } \bar{\vc{x}}\text{ contains a partial path } \bar{\mt{P}}\}$.
\end{definition}

The definition of partial-path separation in Definition~\ref{def:separation} generalizes the standard separation operation used during refinement to exclude a complete solution corresponding to an $\mt{r}$--$\mt{t}$ path in a DD \citep{bergman2016optimization}. Algorithm~\ref{alg:separation} describes this generalized separation procedure.

\begin{algorithm}[!ht]
\renewcommand{\baselinestretch}{1}\selectfont
\caption{Partial-path separation}
\label{alg:separation}

    \Require{A DD $\mt{D} = (\mt{U}, \mt{A}, \mt{l}(.))$ with $n$ arc layers, and a partial path $\mt{P} = (\mt{a}_k, \mt{a}_{k+1}, \dotsc, \mt{a}_l)$ of $\mt{D}$ for some $1 \leq k \leq l \leq n$}
    Let $\tilde{\mt{u}}_k \in \mt{U}_k$ denote the DD node $\mt{tail}(\mt{a}_k)$\;
    \For{$i = k+1, \dotsc, l$}{
        Create a new DD node $\tilde{\mt{u}}_i \in \mt{U}_i$\;
        Add an arc from $\tilde{\mt{u}}_{i-1}$ to $\tilde{\mt{u}}_i$ with label value $\mt{l}(\mt{a}_{i-1})$\;
        \ForAll{$\bar{\mt{a}} \in \delta^+(\mt{tail}(\mt{a}_i)) \setminus \{\mt{a}_i\}$}{
            Add an arc from $\tilde{\mt{u}}_i$ to $\mt{head}(\bar{\mt{a}})$ with label value $\mt{l}(\bar{\mt{a}})$\;
        }
    }
    Remove arc $\mt{a}_k$\;
\end{algorithm}

\begin{proposition} \label{prop:separation}
	Consider a DD $\mt{D} = (\mt{U}, \mt{A}, \mt{l}(.))$ with $n$ arc layers, and a partial path $\mt{P} = (\mt{a}_k, \mt{a}_{k+1}, \dotsc, \mt{a}_l)$ of $\mt{D}$ for some $1 \leq k \leq l \leq n$. Then, Algorithm~\ref{alg:separation} separates $\mt P$ from $\mt D$.
\end{proposition}

In view of Algorithm~\ref{alg:separation}, observe that when $\mt{P}$ is an $\mt{r}$--$\mt{t}$ path, the separation procedure reduces to the classical approach described in the literature; see~\citet{bergman2016optimization}.
In contrast, when $\mt{P}$ consists of a single arc, the separation procedure reduces to removing that arc, since the for-loop in lines~2--6 is not executed due to the empty iterator set.
As a result, the proposed separation method generalizes existing approaches in the literature while offering greater flexibility, which is crucial for exploiting the trade-off between the strength and efficiency of the DD relaxation through the filtering process described in the sequel.

The separation procedure in Algorithm~\ref{alg:separation} adds a new node to each layer of the DD corresponding to the given partial path and connects these nodes to the remaining nodes of the DD accordingly.
This procedure is efficient and, for a fixed partial path, its running time is governed by the length of the partial path and the maximum out-degree of the DD, as shown next.

\begin{proposition} \label{prop:separation-complexity}
	Consider a DD $\mt{D} = (\mt{U}, \mt{A}, \mt{l}(.))$ with $n$ arc layers and width limit $\omega$.
	Let $\mt{P} = (\mt{a}_k, \mt{a}_{k+1}, \dotsc, \mt{a}_l) \in \mt{A}_k \times \mt{A}_{k+1} \times \dotsc \times \mt{A}_l$ be a partial path for some $1 \leq k \leq l \leq n$.
    Assume that the maximum out-degree of nodes is $\tau$.
	Then, Algorithm~\ref{alg:separation} separates $\mt{P}$ from $\mt D$ in $\mathcal{O}\big(\max\{1,(l-k)\tau\}\big)$.
\end{proposition}

A DD model typically represents the set of solutions satisfying a given combinatorial requirement. In the presence of additional constraints, this solution set must be modified to exclude solutions that violate those constraints. The procedure described above facilitates this process by separating partial paths corresponding to such infeasible solutions, which we define formally next.

\begin{definition} \label{def:infeasible}
	A partial path $\mt{P}$ of $\mt{D}$ is said to be \textit{infeasible with respect to an inequality} $\vc{\alpha}\tr \vc{x} \leq \beta$ if every solution $\bar{\vc{x}}$ of $\mt{D}$ encoded by an $\mt{r}$--$\mt{t}$ path that contains $\mt{P}$ as a subpath violates the inequality, that is, $\vc{\alpha}\tr \bar{\vc{x}} > \beta$.
\end{definition}

The next proposition presents an efficient procedure to determine whether a given partial path of a DD is infeasible with respect to an inequality.

\begin{proposition} \label{prop:infeasible}
	Consider a DD $\mt{D} = (\mt{U}, \mt{A}, \mt{l}(.))$ with $n$ arc layers, a partial path $\mt{P} = (\mt{a}_k, \mt{a}_{k+1}, \dotsc, \mt{a}_l)$ of $\mt{D}$ for some $1 \leq k \leq l \leq n$, and an inequality $\vc{\alpha}\tr \vc{x} \leq \beta$. Let $[\mt{D}|\mt{w}(.)]$ be a weighted DD obtained by assigning weights $\mt{w}(\mt{a}) = \mt{l}(\mt{a})\alpha_i$ to each arc $\mt{a} \in \mt{A}_i$ for all $i \in N$. Let $r^*$ be the weight of the shortest directed path from the root node $\mt{r}$ to $\mt{tail}(\mt{a}_k)$, and let $t^*$ be the weight of the shortest directed path from $\mt{head}(\mt{a}_l)$ to the terminal node $\mt{t}$. Then, the partial path $\mt{P}$ is infeasible with respect to $\vc{\alpha}\tr \vc{x} \leq \beta$ if and only if $r^*+t^* + \sum_{i =k}^l \mt{l}(\mt{a}_i)\alpha_i > \beta$.
\end{proposition}

We refer to the process of identifying and separating infeasible partial paths as \textit{partial-path filtering}, as outlined in Algorithm~\ref{alg:filtering}. While the algorithm can be applied to any collection of partial paths $\mc{P}$, it is typically used on partial paths of a fixed length due to its uniform runtime complexity, as established in Proposition~\ref{prop:filtering-complexity}.
Note that performing the sequential filtering procedure in the
order specified in line~8 of the algorithm is critical to
avoiding the redundant filtering of duplicate partial paths,
which could otherwise increase both the computational complexity
of the procedure and the size of the resulting filtered DD.
We refer the reader to the proof for further details.

\begin{algorithm}[!ht]
\renewcommand{\baselinestretch}{1}\selectfont
\caption{Partial-path filtering}
\label{alg:filtering}

    \Require{A DD $\mt{D} = (\mt{U}, \mt{A}, \mt{l}(.))$ with $n$ arc layers, a set $\mc{P}$ of partial paths of $\mt{D}$, and an inequality $\vc{\alpha}^\top \vc{x} \leq \beta$}
    Form the weighted DD $[\mt{D} \mid \mt{w}(.)]$ by assigning weights $\mt{w}(\mt{a}) = \mt{l}(\mt{a}) \alpha_i$ for each arc $\mt{a} \in \mt{A}_i$, for all $i \in [n]$;\;
    Initialize the set of infeasible partial paths as $\bar{\mc{P}} \leftarrow \emptyset$;\;
    Compute one-to-all shortest paths from the root node $\mt{r}$ to every node of the DD, obtaining the value function $r^*(.): \mt{U} \to \mathbb{R}$;\;
    Compute one-to-all shortest paths from the terminal node $\mt{t}$ to every node of the DD with its arcs reversed, obtaining the value function $t^*(.): \mt{U} \to \mathbb{R}$;\;
    \ForAll{$\mt{P} = (\mt{a}_k, \dotsc, \mt{a}_l) \in \mc{P}$}{
        \If{$r^*(\mt{tail}(\mt{a}_k)) + t^*(\mt{head}(\mt{a}_l)) + \sum_{i=k}^l \mt{l}(\mt{a}_i)\alpha_i > \beta$}{
            $\bar{\mc{P}} \leftarrow \bar{\mc{P}} \cup \{\mt{P}\}$;\;
        }
    }
    Sort the partial paths in $\bar{\mc{P}}$ in nonincreasing order of the layer index of their first arc;\;
    \ForAll{$\mt{P}=(\mt{a}_k,\dotsc,\mt{a}_l)\in\bar{\mc{P}}$ in the sorted order}{
        Update the arcs in $\mt{P}$ to account for any rerouting induced by previous partial-path separations;\;
        Separate the partial path $\mt{P}$ from $\mt{D}$;\;
    }
\end{algorithm}

\begin{proposition} \label{prop:filtering-complexity}
	Consider a DD $\mt{D} = (\mt{U}, \mt{A}, \mt{l}(.))$ with $n$ arc layers and width $\omega$, and an inequality $\vc{\alpha}^\top \vc{x} \leq \beta$.
	Assume that the maximum out-degree of nodes is $\tau$.
	Then, Algorithm~\ref{alg:filtering} separates all infeasible partial paths of length $\ell$ with respect to $\vc{\alpha}^\top \vc{x} \leq \beta$ in $\mc{O}((n-\ell + 1)\omega \rho \tau^{\ell})$ where $\rho = \max\{1, (\ell -1)\tau\}$.
\end{proposition}

The complexity result in Proposition~\ref{prop:filtering-complexity} shows that the partial-path filtering procedure can be performed in polynomial time for a fixed partial-path length.
In particular, the classical arc filtering in a binary DD corresponds to the simplest special case with $\ell = 1$ and $\tau = 2$, for which the filtering procedure runs in
$\mathcal{O}(n\omega)$ time, matching the order of the total number of arcs in the DD.
Although the computational cost of partial-path filtering grows exponentially with the length of the partial paths, targeting partial paths of small length can, in practice,
yield further bound improvements at a reasonable computational cost.

Another important implication of the complexity results in Proposition~\ref{prop:filtering-complexity} is that the entire partial-path filtering procedure can be executed in comparable time for any given DD and inequality, provided that the problem dimension, partial-path length, and width limit are similar.
This uniformity in runtime leads to well-balanced workloads during the DD-based \BB procedure across parallel compute cores, which is a key factor in achieving high scalability in
parallel implementations.
This stands in sharp contrast to the refinement procedure, whose running time depends on the size of the exact DD representing a given inequality, which may be exponential and can therefore vary substantially across different inequalities.

As shown in Proposition~\ref{prop:filtering-complexity}, the filtering procedure is more efficient for partial paths of shorter length.
Therefore, from a computational perspective, to exclude an \rt path that violates a given inequality, we seek subpaths of minimum length that can be filtered, as
prescribed in Proposition~\ref{prop:refinement-filtering}.
Algorithm~\ref{alg:subpath search} provides an efficient method for identifying such subpaths for filtering and is shown in Proposition~\ref{prop:subpath finding} to have a quadratic runtime in the number of arc layers of the DD.

\begin{algorithm}[!ht]
\renewcommand{\baselinestretch}{1}\selectfont
\caption{Identifying minimum-length partial paths for filtering}
\label{alg:subpath search}

    \Require{A DD $\mt{D} = (\mt{U}, \mt{A}, \mt{l}(.))$ with $n$ arc layers; an \rt path $\mt{P} = (\mt{a}_1, \dotsc, \mt{a}_n)$ of $\mt{D}$ whose encoded solution violates $\vc{\alpha}^\top \vc{x} \leq \beta$; and the shortest-path value functions $r^*(.)$ and $t^*(.)$ as defined in lines 3 and 4 of Algorithm~\ref{alg:filtering}.}
    \Ensure{A partial path $\tilde{\mt{P}}$}
    \For{$\ell = 1, \dotsc, n$}{
        \For{$j=1, \dotsc, n-\ell+1$}{
            \If{$r^*(\mt{tail}(\mt{a}_j)) + t^*(\mt{head}(\mt{a}_{j+\ell-1})) + \sum_{i=j}^{j+\ell-1} \mt{l}(\mt{a}_i)\alpha_i > \beta$}{
                \KwRet $\tilde{\mt{P}} = (\mt{a}_j, \dotsc, \mt{a}_{j+\ell-1})$;\;
            }
        }
    }
\end{algorithm}

\begin{proposition} \label{prop:subpath finding}
	Consider a DD $\mt{D} = (\mt{U}, \mt{A}, \mt{l}(.))$ with $n$ arc layers, and an \rt path $\mt{P} = (\mt{a}_1, \dotsc, \mt{a}_n)$ of $\mt{D}$ whose encoded solution violates $\vc{\alpha}^\top \vc{x} \leq \beta$.
	Let $r^*(.)$ and $t^*(.)$ denote the shortest-path value functions as defined in lines 3 and 4 of Algorithm~\ref{alg:filtering}.
	Then, Algorithm~\ref{alg:subpath search} returns an infeasible partial path of minimum length with respect to $\vc{\alpha}^\top \vc{x} \leq \beta$ in time $\mc{O}(n^2)$.
\end{proposition}

\subsection{Connection to Refinement} \label{subsec:refinement}

The previous subsection introduces the notion of partial-path filtering and establishes its time complexity. In this subsection, we examine the relationship between partial-path filtering and the classical refinement procedure when separating an infeasible partial path and an infeasible full path, respectively.

\begin{proposition} \label{prop:refinement-filtering}
	Consider a DD $\mt{D} = (\mt{U}, \mt{A}, \mt{l}(.))$ with $n$ arc layers and an inequality $\vc{\alpha}^\top \vc{x} \leq \beta$.
	If an \rt path $\mt{P}$ is separated through the refinement of $\mt{D}$ with respect to $\vc{\alpha}^\top \vc{x} \leq \beta$, then there exists a partial path of $\mt{D}$ that is a subpath of $\mt{P}$ and can be separated via partial-path filtering with respect to the same inequality.
	Conversely, if a partial path $\mt{P}$ is separated via partial-path filtering with respect to $\vc{\alpha}^\top \vc{x} \leq \beta$, then every \rt path of
	$\mt{D}$ that contains $\mt{P}$ as a subpath can be separated through the refinement of $\mt{D}$ with respect to $\vc{\alpha}^\top \vc{x} \leq \beta$.
\end{proposition}

As an intuition for Proposition~\ref{prop:refinement-filtering}, note that refinement excludes complete \rt paths that violate the inequality, whereas partial-path filtering identifies shorter subpaths whose presence already guarantees violation.
Separating such subpaths therefore removes all complete \rt paths containing them, while any excluded complete \rt path must contain at least one infeasible partial subpath.

As noted earlier, filtering arcs is highly efficient: it can be performed in $\mathcal{O}(n\omega\tau)$ time (see Proposition~\ref{prop:filtering-complexity}),
requires no addition of new nodes to the DD (see Algorithm~\ref{alg:separation}), and simply consists of removing the infeasible arc.
The complementary and more consequential operation is the removal of a DD node, which occurs during the refinement procedure when all \rt paths passing through that node are infeasible with respect to a given inequality.
The following result interprets such node-removal operations arising during refinement from the perspective of filtering.

\begin{proposition} \label{prop:node removal}
	Consider a DD $\mt{D} = (\mt{U}, \mt{A}, \mt{l}(.))$ and an inequality $\vc{\alpha}^\top \vc{x} \leq \beta$.
	A node $\mt{u} \in \mt{U} \setminus \{\mt{t}\}$ is removed during the refinement of $\mt{D}$ with respect to $\vc{\alpha}^\top \vc{x} \leq \beta$ if and only if, for every outgoing arc $\mt{a} \in \delta^+(\mt{u})$, the partial path $\mt{P} = \mt{a}$ can be separated from $\mt{D}$ via partial-path filtering with respect to $\vc{\alpha}^\top \vc{x} \leq \beta$.
\end{proposition}

It follows from Proposition~\ref{prop:node removal} that the nodes of a DD that can be removed during the refinement procedure can be identified efficiently as a direct byproduct of applying partial-path filtering to paths of length one.

Next, we provide a guaranteed procedure for identifying a partial path that can be processed through filtering in place of refinement. To this end, we first introduce a property for selecting such a subpath based on its predecessor and successor nodes.

\begin{definition} \label{def:multi-parent}
We refer to a node $\mt{u}$ of a DD $\mt{D}$ as a \emph{multi-parent} node if it has more than one incoming arc, that is, if $|\delta^-(\mt{u})| > 1$.
Similarly, we say that $\mt{u}$ is a \emph{multi-child} node if it has more than one outgoing arc, that is, if $|\delta^+(\mt{u})| > 1$.
Given a partial path $\mt{P}=(\mt{a}_k,\dotsc,\mt{a}_l)$, we say that $\mt{P}$ \textit{strictly contains} a node $\mt{u}$ if it passes through $\mt{u}$ but neither starts nor ends at that node.
\end{definition}

\begin{proposition} \label{prop:merged-nodes}
	Consider a DD $\mt{D} = (\mt{U}, \mt{A}, \mt{l}(.))$ and an inequality $\vc{\alpha}^\top \vc{x} \leq \beta$.
	Let $\mt{P}$ be an \rt path of $\mt{D}$, and let the partial path $\tilde{\mt{P}}$ be a subpath of $\mt{P}$ that strictly contains all multi-parent and multi-child nodes traversed by $\mt{P}$, excluding $\mt{r}$ and $\mt{t}$.
	In this definition, if $\mt{P}$ does not traverse any multi-parent or multi-child node, then $\tilde{\mt{P}}$ may be chosen as any subpath of $\mt{P}$.
	Then, the solution encoded by $\mt{P}$ violates $\vc{\alpha}^\top \vc{x} \leq \beta$ if and only if $\tilde{\mt{P}}$ is infeasible with respect to $\vc{\alpha}^\top \vc{x} \leq \beta$.
\end{proposition}

As described earlier, DD-based \BB can be viewed as a search process in which branches are created by \emph{unmerging} merged nodes of the DD. The branching nodes are determined by an exact cutset consisting of exact nodes. In a conservative setting, the cutset can be chosen as the set of nodes connected to the root through a unique path, that is, nodes whose predecessors are not multi-parent, thereby mirroring classical branching in integer programming. Such a set forms a valid cutset because every merged node is, by definition, a multi-parent node. We refer to this choice as the \textit{classical cutset}.

We define the \emph{layer} of a cutset as the smallest layer index among the nodes in the cutset. As the \BB process progresses, the layer of the classical cutset at any unpruned node of the \BB tree increases until no multi-parent nodes remain. The following result establishes that partial-path filtering, when combined with DD-based \BB using the classical cutset, converges to the optimal solution of the exact DD obtained by refining the relaxation with respect to a given inequality.

\begin{proposition} \label{ref:BB}
	Consider the discrete problem \eqref{eq:main_problem} with a single side constraint $\vc{\alpha}^\top \vc{x} \leq \beta$.
	Let $\mt{D}$ be a relaxed DD representation of the set $\mc{C} \subseteq \mathbb{Z}^n$.
	Applying DD-based \BB to $\mt{D}$ under the classical cutset policy, let $\mt{D}_v$ denote a relaxed DD associated with node $v$ of the \BB tree.
	Assume that the layer of the classical cutset of $\mt{D}_v$ is $k$, where $2 \leq k \leq n$.
	Define $\widehat{\mt{D}}_v$ to be the DD obtained by applying partial-path filtering to all paths of length $n-k+1$ in $\mt{D}_v$ with respect to
	$\vc{\alpha}^\top \vc{x} \leq \beta$.
	Then, $\Sol(\widehat{\mt{D}}_v) = \Sol(\mt{D}_v) \cap \{\vc{x} \in \Re^n : \vc{\alpha}^\top \vc{x} \leq \beta\}$.
    Furthermore, as the search progresses and $\mt{D}_v$ becomes exact, we obtain $\Sol(\widehat{\mt{D}}_v) = \mc{S}_v$.
\end{proposition}

The result of Proposition~\ref{ref:BB} extends naturally to integer programs with multiple additional constraints.
Furthermore, it implies that, for a fixed partial-path length, there exists a stage in the DD-based \BB process beyond which partial-path filtering is sufficient to enforce the additional side inequalities.
Consequently, the refinement procedure need not be performed, yet convergence to the optimal solution of the original integer program remains guaranteed.

It is well known that DD-based \BB for combinatorial problems is inherently well balanced, as the computational effort required for DD construction and longest-path computations is comparable across \BB nodes when similar width limits are imposed. This property makes DD-based \BB particularly amenable to efficient parallelization; see \cite{bergman2014ddx10}. Whether this favorable property extends to problems with additional general inequalities, however, has remained an open question. A key obstacle is the structural imbalance introduced by the refinement procedure commonly used to incorporate such constraints, while filtering has traditionally been employed primarily to trim DDs rather than as a substitute for refinement.

In the presence of additional inequalities, the results of this section address this question by showing that the favorable parallelization properties of DD-based \BB can be extended to more general integer programs when these constraints are incorporated through partial-path filtering during the \BB process. As established earlier, partial-path filtering of fixed length has comparable running-time complexity across \BB nodes whenever the corresponding DDs have similar widths. This stands in contrast to direct refinement, which may create highly unbalanced workloads across \BB nodes because the sizes of the exact DDs associated with different inequalities can vary substantially. Consequently, when nodes are processed in parallel across multiple compute cores, refinement can lead to significant load imbalance, whereas partial-path filtering preserves a more uniform computational structure.

Throughout the remainder of this paper, we use $\mt{D}_v$ to
denote the DD associated with each node $v$ of the \BB tree,
regardless of whether partial-path filtering with respect to the
side constraints has been applied. As established in this section,
the filtered DD provides a valid and potentially stronger relaxation
of the feasible set $\mc{S}_v$, as defined in \eqref{eq:dd_node_core}. Thus, for notational
simplicity and uniformity, we use $\mt{D}_v$ in both cases without
explicitly distinguishing between filtered and unfiltered DDs.

\section{Pruning Policies}
\label{sec:prune}

An important factor in accelerating the \BB procedure is the design of effective pruning policies that avoid processing unnecessary nodes. The earlier such nodes are detected, the less computational time, memory, and effort are required. While the partial-path filtering procedure introduced in Section~\ref{sec:filtering} enables the construction of relaxed DDs that account for the side constraints to strengthen dual bounds, these constraints must also be incorporated into the pruning rules in an efficient and computationally balanced manner to accelerate the search while preserving the workload balance needed for effective parallelization.
In this section, we develop such pruning rules for use at each
node of the DD-based \BB tree. Specifically,
Section~\ref{sec:certificates} introduces various pruning rules,
Section~\ref{sec:ddflow_lp} presents a network-flow-based technique
to accelerate the pruning process, and the final subsection
provides a geometric illustration of these rules.

\subsection{DD-Based Feasibility, Bound, and Infeasibility Pruning Rules}
\label{sec:certificates}

Consider a DD-based \BB procedure for the discrete program \eqref{eq:main_problem}, and let $\underline{z}$ denote an incumbent lower bound.
Let $\mt{D}_v = (\mt{U}, \mt{A}, \mt{l}(.))$ denote the relaxed DD at node $v$ of the \BB tree, which may have been filtered with respect to the side constraints $A\vc{x}\leq\vc{b}$.
In what follows, we assume that $\Sol(\mt{D}_v) \neq \emptyset$, since otherwise $v$ will be trivially pruned because $\mc{S}_v \subseteq \Sol(\mt{D}_v)$.
The following result establishes efficiently computable feasibility- and bound-based pruning rules through a longest-path calculation on the weighted DD $\mt{D}_v$.

\begin{proposition}
\label{prop:dp_validity}
Consider a node $v$ of the DD-based \BB tree. Form the weighted DD $[\mt{D}_v\mid \mt{w}(.)]$ where $\mt{w}(\mt a)=c_j \mt l(\mt a)$ for each $\mt a\in \mt{A}_j$ and $j\in N$. Let $\mt{P}^*$ be a longest \rt path with length $z^*:=\sum_{\mt{a}\in\mt{P}^*}\mt{w}(\mt{a})$. Then,
\begin{itemize}
    \item[(i)] $\mt{P}^*$ can be computed in \(\mathcal O(n\omega\tau)\) time, where $\omega$ and $\tau$ are the width and maximum out-degree of $\mt{D}_v$.
    \item[(ii)] \(z^*\) is a valid upper bound for $z^\star_v$, as defined in the node subproblem~\eqref{eq:dd_node_core}.
    \item[(iii)] If \(z^*\le\underline z\), then node $v$ can be pruned.
    \item[(iv)] If $\vc{x}^{\mt{P}^*} \in \mc{S}_v$, then $v$ can be pruned and the incumbent lower bound updated as $\underline{z} \leftarrow \max\{\underline{z}, z^*\}$.
\end{itemize}
\end{proposition}

While the bound in Proposition~\ref{prop:dp_validity} can be computed efficiently through a longest-path calculation, it may be weak in our setting because the side constraints are not explicitly enforced in this calculation. We next introduce a pruning rule that simultaneously accounts for both the side constraints and the incumbent.

Consider the set
\begin{equation}
\label{eq:Q}
    \mc{Q} := \{\vc{x} \in \Re^n: A\vc{x} - \vc{b} \leq \vc{0}, \, \,  -\vc{c}^\top \vc{x} + \underline z \leq 0\}.
\end{equation}
Note that the existence of an incumbent solution with objective value $\underline{z}$ guarantees that $\mc{Q}\neq\emptyset$.
If no incumbent solution is available, we simply omit the inequality $-\vc{c}^\top\vc{x}+\underline{z}\leq 0$ from the definition of $\mc{Q}$. The following result provides an infeasibility-based pruning rule.

\begin{lemma} \label{lem:infeasible}
    Consider a node $v$ of the DD-based \BB tree. If $\Sol(\mt{D}_v) \cap \mc{Q} = \emptyset$, then node $v$ can be pruned.
\end{lemma}

The condition in Lemma~\ref{lem:infeasible} simultaneously captures both infeasibility-based and bound-based pruning through the definition of $\mc{Q}$. However, verifying this condition directly is computationally difficult because $\Sol(\mt{D}_v)$ is a discrete set. Since DDs possess a graphical structure that is easy to manipulate and well suited for parallelization, our goal is to verify the condition of Lemma~\ref{lem:infeasible} directly on the DD graph. As discussed in Section~\ref{sec:filtering}, however, checking whether $\Sol(\mt{D}_v)\cap\mc{Q}=\emptyset$ through refinement can be computationally prohibitive. In the sequel, we develop an alternative procedure for verifying this condition that exploits the graphical structure of DDs and their efficient longest-path computations.

To this end, we first provide in Lemma~\ref{lem:sufficient_pruning} a sufficient condition for the pruning rule in Lemma~\ref{lem:infeasible}, after which we develop in Proposition~\ref{prop:aggregation} an aggregation-based method for verifying this condition.

\begin{lemma} \label{lem:sufficient_pruning}
    Consider a node $v$ of the DD-based \BB tree. If $\text{conv}\left(\Sol(\mt{D}_v)\right) \cap \mc{Q} = \emptyset$, $v$ can be pruned.
\end{lemma}

\begin{proposition} \label{prop:aggregation}
    Consider a node $v$ of the DD-based \BB tree. Then, $\text{conv}\left(\Sol(\mt{D}_v)\right) \cap \mc{Q} = \emptyset$ if and only if there exists a vector $(\vc{\gamma}, \eta) \in \Re^m_+ \times \Re_+$ such that $(\vc{\gamma}^\top A - \eta\vc{c}^\top) \vc{x} > \vc{\gamma}^\top \vc{b} - \eta \underline{z}$ for all $\vc{x} \in \Sol(\mt{D}_v)$.
\end{proposition}

To verify the condition in Proposition~\ref{prop:aggregation}, we consider two components. First, for a fixed vector $(\vc{\gamma},\eta)\in\Re^m_+\times\Re_+$, we need to determine whether $(\vc{\gamma}^\top A-\eta\vc{c}^\top)\vc{x}>\vc{\gamma}^\top\vc{b}-\eta\underline{z}$ holds for all $\vc{x}\in\Sol(\mt{D}_v)$. Since the left-hand side is linear in $\vc{x}$, this condition can be checked by assigning the corresponding coefficients as arc weights on $\mt{D}_v$, computing the shortest-path value, and comparing it with the right-hand side. Second, we need to determine whether there exists a vector $(\vc{\gamma},\eta)\in\Re^m_+\times\Re_+$ for which this inequality holds. This can be accomplished by optimizing over $(\vc{\gamma},\eta)$ to maximize the corresponding shortest-path value relative to the right-hand side. The resulting formulation is a bilevel optimization problem, described below, whose lower-level problem can be solved efficiently by exploiting the graphical structure of the DD.

\begin{theorem} \label{thm:bilevel}
    Consider a node $v$ of the DD-based \BB tree. Define the bilevel program
    \begin{equation} \label{eq:bilevel}
        z^B =\max_{(\vc{\gamma},\eta)\in[0,1]^{m+1}} \left\{\eta\underline{z} - \vc{\gamma}^\top\vc{b} + \min_{\vc{x} \in \Sol(\mt{D}_v)} (\vc{\gamma}^\top A-\eta\vc{c}^\top)\vc{x} \right\}.
    \end{equation}
    Then,
    \begin{itemize}
    \item[(i)] $z^B \geq 0$.
        \item[(ii)] The conditions in Proposition~\ref{prop:aggregation} hold if and only if $z^B > 0$.
        \item[(iii)] The objective function of the outer-maximization problem in \eqref{eq:bilevel} is concave in $(\vc{\gamma},\eta)$.
        \item[(iv)] A subgradient of the objective function of the outer-maximization problem in \eqref{eq:bilevel} at any point $(\bar{\vc{\gamma}},\bar{\eta})$ is $(A\vc{x}^* - \vc{b}, \underline{z} - \vc{c}^\top \vc{x}^*)^\top$, where $\vc{x}^*$ is an optimal solution of the inner minimization problem at $(\bar{\vc{\gamma}},\bar{\eta})$.
    \end{itemize}
\end{theorem}

The result of Theorem~\ref{thm:bilevel} motivates a subgradient-type algorithm that exploits the DD structure to efficiently compute a subgradient at each iteration through a shortest-path calculation on the DD graph and uses the concavity of the objective function to establish convergence. To ensure convergence in the presence of a potentially unbounded outer maximization problem, we impose a box restriction on $(\vc{\gamma},\eta)$, which can be incorporated into the algorithm through a simple projection step performed in time linear in the number of variables. Algorithm~\ref{alg:certificate_search} presents the resulting procedure, assuming that a maximum number of iterations is prescribed by the user to terminate the algorithm when convergence becomes excessively slow.

Algorithm~\ref{alg:certificate_search} starts from a point $(\vc{\gamma}^0,\eta^0)\in[0,1]^{m+1}$. At iteration $k$, it assigns each arc $\mt{a}\in\mt{A}_j$ the weight $\bigl((A^\top\vc{\gamma}^k)_j-\eta^k c_j\bigr)\mt{l}(\mt{a})$, so that the weight of each \rt path equals $(\vc{\gamma}^{k\top}A-\eta^k\vc{c}^\top)\vc{x}$ for its encoded solution~$\vc{x}$. A shortest \rt path therefore gives an optimal solution $\vc{x}^k$ of the inner minimization problem in \eqref{eq:bilevel}, and hence the outer objective value $z^k$ at $(\vc{\gamma}^k,\eta^k)$. If $z^k>0$, node~$v$ is pruned. Otherwise, the algorithm takes a step of size $s_k$ along the subgradient $(A\vc{x}^k-\vc{b},\,\underline{z}-\vc{c}^\top\vc{x}^k)$ and projects the resulting vector onto $[0,1]^{m+1}$ by projecting each of its components independently onto the interval $[0,1]$. A positive component of this subgradient corresponds to a side constraint violated by $\vc{x}^k$, or to $\vc{c}^\top\vc{x}^k<\underline{z}$, and the step increases the corresponding multiplier. If no positive value is found within $M$ iterations, node~$v$ remains open. When no incumbent is available, the algorithm fixes $\eta^k=0$ and drops the last subgradient component, so that it can still detect that $\Sol(\mt{D}_v)$ contains no solution satisfying the side constraints.

\begin{algorithm}[!ht]
\renewcommand{\baselinestretch}{1}\selectfont
\caption{Subgradient-based pruning test}
\label{alg:certificate_search}
    \Require{A relaxed DD $\mt{D}_v=(\mt{U},\mt{A},\mt{l}(.))$ with $n$ arc layers, side constraints $A\vc{x}\le\vc{b}$, an objective vector $\vc{c}$, an incumbent value $\underline{z}$, an initial point $(\vc{\gamma}^0,\eta^0)\in[0,1]^{m+1}$, step sizes $s_0,\ldots,s_{M-1}>0$, and an iteration budget $M$}
    \Ensure{``prune'' or ``inconclusive''}
    \For{$k=0,\ldots,M-1$}{
        Form the weighted DD $[\mt{D}_v\mid \mt{w}^k(.)]$ by assigning weights $\mt{w}^k(\mt{a})=\bigl((A^\top\vc{\gamma}^k)_j-\eta^k c_j\bigr)\mt{l}(\mt{a})$ for each arc $\mt{a}\in\mt{A}_j$, for all $j\in N$;\;
        Compute a shortest \rt path of $[\mt{D}_v\mid \mt{w}^k(.)]$, and let $\vc{x}^k$ be its encoded solution;\;
        $z^k\gets\eta^k\underline{z}-\vc{\gamma}^{k\top}\vc{b}+(\vc{\gamma}^{k\top}A-\eta^k\vc{c}^\top)\vc{x}^k$;\;
        \If{$z^k>0$}{
            \KwRet ``prune'';\;
        }
        $(\vc{\gamma}^{k+1},\eta^{k+1})\gets$ projection of $(\vc{\gamma}^k,\eta^k)+s_k\,(A\vc{x}^k-\vc{b},\,\underline{z}-\vc{c}^\top\vc{x}^k)$ onto $[0,1]^{m+1}$;\;
    }
    \KwRet ``inconclusive'';\;
\end{algorithm}

The next result establishes the correctness, convergence, and running time of Algorithm~\ref{alg:certificate_search}.

\begin{proposition} \label{prop:certificate_search}
    Consider a node $v$ of the DD-based \BB tree. Assume that $\mt{D}_v$ has at least one \rt path and that $\underline{z}$ is finite. Then,
    \begin{itemize}
        \item[(i)] If Algorithm~\ref{alg:certificate_search} returns ``prune'', then node $v$ can be pruned.
        \item[(ii)] Let $z^B$ be defined as in \eqref{eq:bilevel}. If $z^B=0$, Algorithm~\ref{alg:certificate_search} returns ``inconclusive'' for every budget $M$. If $z^B>0$ and the step sizes are the first $M$ terms of a fixed sequence $(s_k)_{k\ge0}$ with $\sum_{k=0}^{\infty}s_k=\infty$ and $\sum_{k=0}^{\infty}s_k^2<\infty$, then there exists a finite index $\bar{k}$, which does not depend on $M$, such that the algorithm returns ``prune'' within its first $\bar{k}$ iterations whenever $M\ge\bar{k}$.
        \item[(iii)] Each iteration of Algorithm~\ref{alg:certificate_search} runs in $\mathcal{O}(n\omega\tau+(m+1)n)$ time, and the algorithm runs in $\mathcal{O}\bigl(M(n\omega\tau+(m+1)n)\bigr)$ time, where $\omega$ is the width of $\mt{D}_v$ and $\tau$ is the maximum out-degree of its nodes.
    \end{itemize}
\end{proposition}

Algorithm~\ref{alg:certificate_search} offers several practical advantages in our setting. First, our framework does not require computing the optimal value $z^B$ of \eqref{eq:bilevel}; rather, it only seeks a point attaining a positive objective value. The algorithm can therefore terminate as soon as such a value is found, making it particularly well suited for pruning. Second, the computational effort of each iteration depends primarily on the size of the DD. By imposing comparable iteration budgets for DDs of similar sizes across different compute cores, the workload can remain well balanced, which is favorable for parallelization.

Beyond these practical benefits, the proposed algorithm derives
a structural advantage from the way it exploits dual information.
In particular, the parameter $\eta$ enables the pruning test to
unify two distinct pruning mechanisms. For $\eta>0$, dividing
by $\eta$ and setting $\vc{\lambda}=\vc{\gamma}/\eta$ shows
that a pair $(\vc{\gamma},\eta)$ certifies pruning if and only
if the associated Lagrangian upper bound $\max_{\vc{x}\in\Sol(\mt{D}_v)}
    \left\{
        \vc{c}^\top\vc{x}
        +\vc{\lambda}^\top(\vc{b}-A\vc{x})
    \right\}$
is strictly smaller than $\underline{z}$. For $\eta=0$, a
successful pair instead provides a Farkas-type certificate
establishing that no point in
$\text{conv}(\Sol(\mt{D}_v))$ satisfies the side constraints
$A\vc{x}\leq\vc{b}$.
This distinction sets our approach apart from the use of
Lagrangian relaxation in earlier DD-based methods for handling
constraints not explicitly encoded in the DD
\citep{bergman2015lagrangian,hooker2019improved,castro2020mdd,tjandraatmadja2021incorporating}.
These methods seek to strengthen the objective bound and
therefore fix the weight of the objective function at one.
Since our pruning test needs only to determine whether a node
can be pruned, we allow this weight, $\eta$, to vary. The
practical advantage of this additional flexibility is particularly
evident at nodes for which no point in
$\text{conv}(\Sol(\mt{D}_v))$ satisfies the side constraints.
Our approach can certify the infeasibility of such nodes with
$\eta=0$ and multipliers confined to $[0,1]$, without requiring
an incumbent solution. In contrast, in the absence of an
incumbent value, certifying infeasibility through the standard
Lagrangian bound-based approach amounts to establishing that
the Lagrangian dual problem is unbounded, which can be
particularly challenging under a limited iteration budget.

As noted earlier, the condition checked by Algorithm~\ref{alg:certificate_search} is a sufficient condition, based on Lemma~\ref{lem:sufficient_pruning}, for the infeasibility-based pruning rule in Lemma~\ref{lem:infeasible}. Consequently, the algorithm does not prune every node for which the DD solution set does not intersect $\mc{Q}$; rather, it prunes those for which the convex hull of the DD solution set is disjoint from $\mc{Q}$. Although sufficient, this condition captures a substantial portion of infeasible nodes in practice, particularly as the \BB process progresses and the regions represented by the DDs become increasingly segmented, making infeasible node regions more likely to become separated from $\mc{Q}$. The computational results in Section~\ref{sec:computation} demonstrate the effectiveness of this pruning mechanism in reducing the overall solution time. For cases not captured by this sufficient condition, we refer interested readers to Appendix~\ref{app:sufficient_not_necessary}.

\subsection{DD-Flow Acceleration}
\label{sec:ddflow_lp}

As shown in Proposition~\ref{prop:certificate_search}(ii), when the optimal value of the bilevel program \eqref{eq:bilevel} is positive, its detection depends on the iteration budget $M$ in  Algorithm~\ref{alg:certificate_search}. Consequently, if $M$ is not sufficiently large, the algorithm may return ``inconclusive'' and fail to prune the node. Although Section~\ref{sec:Alg} establishes that the convergence is still guaranteed, pruning the node earlier would naturally accelerate the search. An alternative approach for determining exactly whether the sufficient pruning condition in Lemma~\ref{lem:sufficient_pruning} holds is to directly impose a formulation for $\text{conv}(\Sol(\mt{D}_v))$, which, as shown in \cite{davarnia2020outer}, admits a higher-dimensional network-flow representation over the DD graph. Using this idea, we derive an equivalent condition in an alternative variable space as follows.

\begin{proposition}
\label{prop:convhull}
Consider a node $v$ of the DD-based \BB tree, and let $\mt{D}_v = (\mt{U}, \mt{A}, \mt{l}(.))$ denote its relaxed DD. Let $\underline{z}$ be the incumbent lower bound, and define $\mathcal{F}_v :=\bigl\{\vc{y}\in\mathbb{R}_+^{|\mt{A}|} \bigm| \eqref{eq:flow_balance}-\eqref{eq:flow_incumbent}\bigr\}$, where
\begin{align}
  \sum_{\mt{a}\in\delta^+(\mt{u})}y_{\mt{a}}
    -\sum_{\mt{a}\in\delta^-(\mt{u})}y_{\mt{a}}
    &= d_{\mt{u}}, &\quad& \forall\, \mt{u}\in \mt{U}, \label{eq:flow_balance}\\[4pt]
  \sum_{j \in N} a_{ij} \sum_{\mt{a}\in\mt{A}_j}\mt{l}(\mt{a})\,y_{\mt{a}} &\leq b_i
    , && \forall\, i\in \{1,\dotsc, m\}, \label{eq:flow_link}\\[4pt]
    \sum_{j \in N} c_j \sum_{\mt{a}\in\mt{A}_j}\mt{l}(\mt{a})\,y_{\mt{a}} &\geq \underline{z}, && \label{eq:flow_incumbent}
\end{align}
where $a_{ij}$ is the element in row $i$ and column $j$ of $A$,  $\delta^+(\mt{u})$ and $\delta^-(\mt{u})$ denote the sets of arcs leaving and entering DD node~$\mt{u}$, respectively, and $d_{\mt{r}}=-d_{\mt{t}}=1$ with $d_{\mt{u}}=0$ for every $\mt{u}\in \mt{U}\setminus\{\mt{r},\mt{t}\}$. Then
\begin{itemize}
    \item[(i)] $\text{conv}\left(\Sol(\mt{D}_v)\right) \cap \mc{Q} = \emptyset$ if and only if $\mc{F}_v = \emptyset$.
    \item[(ii)] If $\mc{F}_v \neq \emptyset$, the optimal value $\tilde{z}:= \max\left\{ \sum_{j \in N} c_j \sum_{\mt{a}\in\mt{A}_j}\mt{l}(\mt{a})\,y_{\mt{a}} \, \big| \, \vc{y} \in \mc{F}_v\right\}$ provides a valid upper bound for $z^\star_v$, as defined in \eqref{eq:dd_node_core}. Furthermore, if $\mt{D}_v$ is exact and an optimal solution $\tilde{\vc{y}}$ to this problem assigns
positive flow to exactly one arc in each layer, then $\tilde{z}$
provides a valid incumbent lower bound on $z^{\star}_v$.
\end{itemize}

\end{proposition}

Using the formulation above, which we refer to as \textit{DD-flow LP}, the condition in Lemma~\ref{lem:sufficient_pruning} can be checked by determining whether $\mc{F}_v=\emptyset$. Although this test reduces to solving a linear program, applying it at every node of the \BB tree has important drawbacks, particularly in a parallel setting. The formulation describing $\mc{F}_v$ can be large even for DDs of moderate size that are otherwise inexpensive to construct, making the corresponding LP solve a potentially significant computational bottleneck. Moreover, LP solution times can vary substantially across nodes, reintroducing the workload imbalance that commonly arises in traditional \BB methods based on node-level LP relaxations. In contrast, the subgradient-type method proposed in Section~\ref{sec:certificates} relies on shortest-path computations over the DD graph with a prescribed iteration budget, yielding faster and more uniform computational workloads that are better suited for parallelization. Accordingly, in our implementation, we do not use the above DD-flow formulation at every \BB node. Instead, we invoke it only when the DD associated with a node is sufficiently small that the resulting LP can be solved quickly, thereby preserving load balance while still benefiting from the potential acceleration provided by earlier pruning.

\subsection{Geometric Illustration}

This section illustrates the projected geometry of the node relaxation and its pruning rules in Sections~\ref{sec:certificates} and \ref{sec:ddflow_lp}. Consider a node $v$ of the DD-based \BB tree, and let $\mt{D}_v$ denote its relaxed DD.

\begin{figure}[!htbp]
\centering
\includegraphics[width=0.80\textwidth]{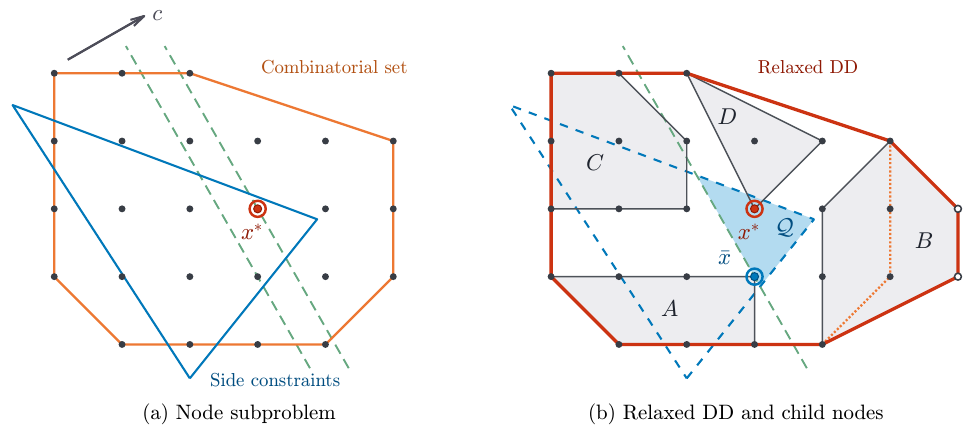}
\caption{Projected geometry illustrating the DD-based pruning rules.\label{fig:dd_lp_geometry}}
\end{figure}

Figure~\ref{fig:dd_lp_geometry}(a) depicts the node subproblem. The solutions in $\mc{C}_v$ are shown as black dots, and their convex hull is depicted as the region enclosed by the orange boundary. The triangular polytope outlined in blue represents the feasible region defined by the side constraints $A\boldsymbol{x}\le\boldsymbol{b}$. The dots lying within this polytope thus constitute the feasible
set $\mc{S}_v$ of the node subproblem. The arrow $\boldsymbol{c}$ indicates the direction of objective improvement, and the green dashed lines represent level sets of the objective function. Therefore, the optimal solution $\vc{x}^*$ to the node subproblem,
with optimal objective value $z^{\star}_v$, is depicted by
the red circle.

Figure~\ref{fig:dd_lp_geometry}(b) illustrates the geometry of
the relaxed DD $\mt{D}_v$. The dots represent the solutions
encoded by $\mt{D}_v$, and the region enclosed by the red
boundary corresponds to their convex hull. The two hollow
circles indicate solutions represented by $\mt{D}_v$ that
do not belong to $\mc{C}_v$, while the orange dotted line
depicts the portion of the boundary of $\text{conv}(\mc{C}_v)$
that differs from the red boundary. The blue dashed line
delineates the side-constraint polytope, as in
Figure~\ref{fig:dd_lp_geometry}(a).

\FloatBarrier

Suppose that branching at this node produces four child DDs whose solution sets correspond to the gray regions \(A\)--\(D\) illustrated in Figure~\ref{fig:dd_lp_geometry}(b). In region~\(A\), the longest path in the associated weighted DD yields the solution \(\bar{\boldsymbol{x}}\), depicted by the blue circle, which satisfies both the original problem constraints and the side constraints. Hence, by Proposition~\ref{prop:dp_validity}(iv), its objective value provides a valid lower bound, allowing the incumbent to be updated. Furthermore, the corresponding child node is pruned by feasibility. The green dashed line passing through
\(\bar{\boldsymbol{x}}\) represents the level set
\(\boldsymbol{c}^\top \boldsymbol{x}=\underline{z}\) associated with
the updated incumbent value, and the blue shaded region denotes the
corresponding set \(\mc{Q}\) defined in \eqref{eq:Q}.

Region~\(B\) lies entirely outside the side-constraint polytope, and therefore does not intersect \(\mc{Q}\). The longest-path bound is insufficient to prune the corresponding child node and fails to detect its infeasibility. Algorithm~\ref{alg:certificate_search} and Proposition~\ref{prop:convhull}, however, exploit the sufficient condition established in Lemma~\ref{lem:sufficient_pruning} to certify that none of the represented solutions satisfies the side constraints, thereby pruning the child node by infeasibility.

Region~\(C\) illustrates a case complementary to that of
region~\(B\). Although it intersects the side-constraint polytope
and its longest-path bound exceeds \(\underline{z}\), it has an
empty intersection with \(\mc{Q}\). Hence, by
Algorithm~\ref{alg:certificate_search} and
Proposition~\ref{prop:convhull}, the corresponding child node
can be pruned by the combination of infeasibility and bound as captured in Lemma~\ref{lem:sufficient_pruning}.

Region~\(D\) illustrates the case in which none of the pruning
rules succeeds. Since the region contains \(\vc{x}^*\), which
belongs to \(\mc{Q}\), its intersection with \(\mc{Q}\) is
nonempty. Consequently, the longest-path bound is insufficient
to prune the node, Algorithm~\ref{alg:certificate_search} returns
``inconclusive'', and the set \(\mc{F}_v\) defined in
Proposition~\ref{prop:convhull} is nonempty. As none of
these pruning tests succeeds, the corresponding child node
must be further explored through branching, motivating the
branching strategies developed in the next section.

\section{Branching and Parallel Analysis}
\label{sec:Alg}

When a node survives pruning, the \BB process branches on it by
dividing its feasible set among a finite number of child nodes,
which are enqueued for processing. In this section,
we introduce DD-based branching operations tailored to combinatorial structures with side constraints, present
the resulting DD-based \BC algorithm, establish its correctness
and convergence guarantees, and analyze its parallel execution.

\subsection{Branching}
\label{sec:branching_props}

Consider a node~$v$ of the DD-based \BB tree that survives the
pruning rules developed in Section~\ref{sec:prune}. In this
section, we investigate two complementary branching strategies
that account for the side constraints and together ensure
convergence of the \BB algorithm.

\begin{definition}
\label{def:exact_cutset_branching}
Given an unpruned node~$v$ of the DD-based \BB tree, let $\Gamma_v=\{\mt{u}_1,\ldots,\mt{u}_{|\Gamma_v|}\}$ be an exact cutset of its associated DD $\mt{D}_v$ whose nodes all lie strictly below the root of $\mt{D}_v^c$. We define \textit{exact-cutset branching}
at node~$v$ as the branching operation that creates one child
node~$v_k$ for each $\mt{u}_k\in\Gamma_v$. The prefix subgraph $\mt{D}_{v_k}^p$ of $v_k$ consists of all paths in $\mt{D}_v$ from its root to $\mt{u}_k$, and the relaxed DD $\mt{D}_{v_k}^c$ of $v_k$ is constructed with $\mt{u}_k$ as its root. Following the definition in Section~\ref{subsec:ddbb}, we refer to $\mt{D}_{v_k}$ as the DD obtained by concatenating $\mt{D}_{v_k}^p$ above $\mt{D}_{v_k}^c$. The node subproblem of $v_k$ is then given by~\eqref{eq:dd_node_core}.
\end{definition}

In words, child node~$v_k$ retains the portion of $\mt{D}_v$
above $\mt{u}_k$ unchanged while reconstructing the portion
below it. Retaining all prefixes is necessary to preserve their distinct contributions to the side constraints. Throughout the remainder of this section, we assume that each
relaxed DD $\mt{D}_v^c$ is constructed with a width limit
$\omega\geq\max_{j\in N}|\operatorname{dom}(x_j)|$ and that
DD nodes within a layer are merged only when their number
exceeds $\omega$. These conditions ensure that no state
merging occurs in the first node layer below the root of
$\mt{D}_v^c$, thereby guaranteeing the existence of an exact
cutset strictly below the root. Without these conditions,
the root itself could constitute the only exact cutset, in
which case exact-cutset branching would merely reproduce
node~$v$ without making progress in the search.

Unlike the traditional DD-based \BB approach for pure combinatorial
optimization problems, which relies exclusively on exact-cutset
branching, the presence of side constraints renders this branching
strategy alone insufficient to guarantee convergence. To ensure
convergence to optimality while leveraging the strengths of
classical \BB branching, we therefore introduce a complementary
branching rule that partitions the domain of a single variable.

\begin{definition}
\label{def:domain_branching}
Given an unpruned node~$v$ of the DD-based \BB tree, let $\operatorname{dom}_v(x_j)$
denote the set of admissible values of variable~$x_j$ at node~$v$
for each $j\in N$. We define \textit{finite-domain branching} as
the branching operation that partitions the domain
$\operatorname{dom}_v(x_j)$ of some unfixed variable~$x_j$, $j\in N$,
into $r$ nonempty, pairwise disjoint sets $V_1,\ldots,V_r$,
where $1<r\leq|\operatorname{dom}_v(x_j)|$, and creates one child
node~$v_k$ for each~$V_k$, with feasible set $\mathcal S_{v_k}:=\{\boldsymbol{x}\in\mathcal S_v:x_j\in V_k\}$, for all $k=1,\ldots,r$.
The DD $\mt{D}_{v_k}$ of $v_k$ is obtained by copying $\mt{D}_v$,
removing every arc in $\mt{A}_j$ whose label lies outside $V_k$, and
removing the DD nodes and arcs that no longer lie on an \rt path.
Hence, before any further filtering, $\Sol(\mt{D}_{v_k})=\{\boldsymbol{x}\in\Sol(\mt{D}_v):x_j\in V_k\}$.
For an unfixed binary variable, this operation reduces to
binary branching, which fixes $x_j=0$ in one child and $x_j=1$
in the other.
\end{definition}

The two branching strategies introduced divide $\mathcal S_v$ along
fundamentally different directions. Exact-cutset branching
divides the feasible set according to DD states: all paths
entering $\mt{u}_k$ share the same state, and reconstructing the
DD below $\mt{u}_k$ allows for a reduction in the relaxation
error introduced by state merging. This strategy, however,
cannot distinguish between paths that share the same state
but contribute differently to the side constraints, nor does
it exploit the solution of the relaxation to guide branching.

Finite-domain branching, in contrast, partitions the feasible
set according to the values of a single variable, thereby
operating directly in the variable space in which the side
constraints are defined. It allows branching on any unfixed
variable, including those deep within the relaxed portion of
the DD, where state merging may result in substantial loss of
information. Furthermore, as in classical \BB, the branching
variable and the corresponding domain partition can be selected
based on an optimal solution to the LP relaxation presented in
Proposition~\ref{prop:convhull} (ii), so as to exclude the current
LP-optimal point from the relaxations of all child nodes.
This property is essential to establishing convergence when
the DD is exact.

To relate the DD of a child node to the DD of its parent, we impose the following requirement on node merging in exact-cutset branching.

\begin{definition}\label{def:merging}
Given an unpruned node~$v$ of the DD-based \BB tree and an exact cutset $\Gamma_v$ of $\mt{D}_v$, let $v_k$ be the child node created by exact-cutset branching for $\mt{u}_k\in\Gamma_v$. We say that the relaxed DD $\mt{D}_{v_k}^c$ follows a \textit{uniform merging policy} if every \rt path of
  $\mt{D}_{v_k}^c$ has the same sequence of arc labels as some path of $\mt{D}_v$ from $\mt{u}_k$ to its
  terminal.
  \end{definition}

In words, the child DD may split a DD node of the parent DD into several DD nodes, but it never merges partial paths from $\mt{u}_k$ that end at different DD nodes of the parent DD. The following lemmas establish the validity of both branching rules and the nesting properties of their resulting DD relaxations.

\begin{lemma} \label{lem:cutset_branching}
    Consider an unpruned node~$v$ of the DD-based \BB tree, and let
$\mc{V}=\{v_1,\dotsc,v_{|\Gamma_v|}\}$ denote the set of child
nodes generated by exact-cutset branching at node~$v$. Then,
the following properties hold:
\begin{itemize}
    \item[(i)] The feasible sets of the child nodes cover
    $\mc{S}_v$, i.e.,
    $\bigcup_{u\in\mc{V}}\mc{S}_u=\mc{S}_v$, where $\mc{S}_u$
    is defined as in \eqref{eq:dd_node_core}.

    \item[(ii)] If the relaxed DDs associated with the child
    nodes are constructed according to the uniform merging
    policy specified in Definition~\ref{def:merging}, then
    $\Sol(\mt{D}_u)\subseteq\Sol(\mt{D}_v)$ for every
    $u\in\mc{V}$.
\end{itemize}
\end{lemma}

\begin{lemma} \label{lem:domain_branching}
    Consider an unpruned node~$v$ of the DD-based \BB tree, and let
$\mc{V}=\{v_1,\dotsc,v_r\}$ denote the set of child nodes
generated by finite-domain branching on variable~$x_j$ at
node~$v$, where $j\in N$ and
$1<r\leq|\operatorname{dom}_v(x_j)|$. Then, the following
properties hold:
\begin{itemize}
    \item[(i)] The feasible sets of the child nodes form a
    partition of $\mc{S}_v$, i.e.,
    $\bigcup_{u\in\mc{V}}\mc{S}_u=\mc{S}_v$ and
    $\mc{S}_u\cap\mc{S}_{u'}=\emptyset$ for all distinct
    $u,u'\in\mc{V}$, where $\mc{S}_u$ is defined as in
    \eqref{eq:dd_node_core}.

    \item[(ii)] The solution set represented by each child DD
    is contained in that represented by the parent DD, i.e.,
    $\Sol(\mt{D}_u)\subseteq\Sol(\mt{D}_v)$ for every
    $u\in\mc{V}$.
\end{itemize}
\end{lemma}

Algorithm~\ref{alg:ddflow} presents the complete DD~\BC
procedure, integrating the partial-path filtering techniques
developed in Section~\ref{sec:filtering}, the pruning rules
introduced in Section~\ref{sec:prune}, and the branching
strategies described above. At an unpruned node~$v$ whose
associated DD $\mt{D}_v$ is relaxed but not exact, the algorithm
applies exact-cutset branching. Once $\mt{D}_v$ becomes exact,
the algorithm switches to finite-domain branching.
At a node associated with an exact DD, the algorithm solves
the DD-flow LP presented in Section~\ref{sec:ddflow_lp}
and selects a branching variable~$x_j$ for which the optimal
flow assigns positive values to arcs in $\mt{A}_j$ with at
least two distinct labels. The domain of $x_j$ is then
partitioned so that two such labels belong to different parts
of the partition. If no such variable exists, the optimal
flow encodes a single feasible solution whose objective value
attains the LP bound, and the node is consequently pruned. The algorithm maintains the set~$\mathcal{O}$ of open nodes and associates with each open node~$v$ an upper bound~$\bar z_v$ inherited from its parent.

\begin{algorithm}[!htbp]
\renewcommand{\baselinestretch}{1}\selectfont
\caption{DD-based branch-and-cut (DD~\BC)}
\label{alg:ddflow}
    \Require{A root node $v_0$ with relaxed DD $\mt{D}_{v_0}$, an incumbent value $\underline z$ (with $\underline z=-\infty$ if no feasible solution is known), and an iteration budget $M$ for Algorithm~\ref{alg:certificate_search}}
    \Ensure{An optimal solution, or a proof of infeasibility}
    $\bar z_{v_0}\gets+\infty$, $\mathcal{O}\gets\{v_0\}$;\;
    \While{$\mathcal{O} \neq \emptyset$}{
        Select $v\in\arg\max_{u\in\mathcal{O}}\bar z_u$, and set $\mathcal{O}\gets\mathcal{O}\setminus\{v\}$;\;
        \AlgoHeading{\textbf{Part I: Node pruning}}
        \lIf{$\bar z_v\le\underline z$ \textbf{or} $\Sol(\mt{D}_v)=\emptyset$}{\textbf{continue};}
        Compute a longest \rt path $\mt{P}^*$ of the weighted $\mt{D}_v$ and its length $z^*$ according to Proposition~\ref{prop:dp_validity}, and set $\bar z_v\gets\min\{\bar z_v,z^*\}$;\;
        \lIf{$\bar z_v\le\underline z$}{\textbf{continue};}
        \lIf{$\vc{x}^{\mt{P}^*}\in\mc{S}_v$}{$\underline z\gets\max\{\underline z,z^*\}$ and \textbf{continue};}
        \If{$\mt{D}_v$ is not exact}{
            Apply Algorithm~\ref{alg:certificate_search} on $\mt{D}_v$ with budget $M$;\;
            \lIf{the algorithm returns ``prune''}{\textbf{continue};\label{line:ddflow_after_cert}}
        }\Else{
            Solve the DD-flow LP of Proposition~\ref{prop:convhull}~(ii) on $\mt{D}_v$;\;
            \lIf{$\mc{F}_v = \emptyset$}{\textbf{continue};}
            Let $\tilde{\vc{y}}$ be an optimal solution with value $\tilde z$, and set $\bar z_v\gets\min\{\bar z_v,\tilde z\}$;\;
            \lIf{$\tilde{\vc{y}}$ assigns positive flow to exactly one arc in each layer,}{$\underline z\gets\max\{\underline z,\tilde z\}$ and \textbf{continue};}
        }
        \AlgoHeading{\textbf{Part II: Branching}}
        \If{$\mt{D}_v$ is not exact}{
            Apply exact-cutset branching (Definition~\ref{def:exact_cutset_branching}) to~$v$.\;
        }\Else{
            Apply finite-domain branching to~$v$ on a variable~$x_j$ for which $\tilde{\vc{y}}$ is positive on arcs of $\mt{A}_j$ with two distinct labels, separating these labels.\;
        }
        \ForAll{children $v'$ created by the branching}{
            Optionally add valid cuts for $v'$ (Section~\ref{subsec:cuts});\;
            Build $\mt{D}_{v'}$ as in Definition~\ref{def:exact_cutset_branching} or~\ref{def:domain_branching}, and apply partial-path filtering (Algorithm~\ref{alg:filtering}) to it;\;
            \lIf{$\Sol(\mt{D}_{v'})\neq\emptyset$}{$\bar z_{v'}\gets\bar z_v$ and $\mathcal{O}\gets\mathcal{O}\cup\{v'\}$;}
        }
    }
    \KwRet the incumbent solution if $\underline z>-\infty$; otherwise, report infeasibility;\;
\end{algorithm}

Algorithm~\ref{alg:ddflow} can be executed in parallel by multiple workers, each of which repeatedly selects an open node from~\(\mathcal O\) and processes it. The workers share the incumbent value~\(\underline z\) and the set of open nodes~\(\mathcal O\). When a worker updates the incumbent, it broadcasts the new value to all other workers. When a worker finishes processing a node, it adds any children that have an \rt path to~\(\mathcal O\). The algorithm terminates when \(\mathcal O\) is empty and all workers are idle.
The following theorem establishes the correctness of Algorithm~\ref{alg:ddflow} both sequentially and in parallel.
\begin{theorem}
\label{thm:sequential_correctness}
With any number of workers, Algorithm
~\ref{alg:ddflow} terminates after processing finitely many nodes and returns an optimal solution or proves infeasibility.
\end{theorem}

Appendix~\ref{app:parameter_settings} describes how several steps of Algorithm~\ref{alg:ddflow} can be adapted in practice to balance workloads across workers and to limit the cost of the DD-flow LP.

\subsection{Self-Contained Tasks and Parallelization Bounds}
\label{sec:parallel_correctness}

Theorem~\ref{thm:sequential_correctness} guarantees that
Algorithm~\ref{alg:ddflow} returns an optimal solution or proves
infeasibility, regardless of the number of workers.
We examine how its running time scales with the
number of workers~\(p\). As discussed in
Section~\ref{sec:filtering}, effective parallel scalability
relies on predictable and balanced computational workloads.
We show that the node-processing tasks in
Algorithm~\ref{alg:ddflow} are self-contained and have bounded
computational workloads, and leverage these properties to
derive an upper bound on the parallel running time.

Consider a parallel execution of Algorithm~\ref{alg:ddflow}
with \(p\) workers. Each \BB node~\(v\) carries its own branching
restrictions, local DD~\(\mt{D}_v\), and node-valid inequalities
incorporated into the side constraints. Processing node~\(v\)
requires only these local data and the current incumbent value
\(\underline z\). Consequently, inter-worker communication is
limited to exchanging open nodes and incumbent updates, and
any idle worker can process any open node.

For this execution, let \(\mathcal W\) denote the total
node-processing time (work), \(\mathcal D\) denote the maximum
cumulative processing time along any \emph{parent--child chain}
(span), that is, a sequence of \BB nodes in which each node is
a child of its predecessor, and \(\Delta_p\) denote the
wall-clock time spent on coordination, including termination
detection. Under an idealized greedy scheduling policy, in
which no worker remains idle while a task is available and
coordination incurs no overhead, \citet{cormen2022introduction}
establish the upper bound \(\mathcal W/p+\mathcal D\) on the
wall-clock running time \(T_p\) with \(p\) workers. Classical parallel \BB generally satisfies neither condition:
processing a node may require access to information held by
other workers, and sharing the incumbent solution and open
nodes incurs additional communication overhead. In contrast, Algorithm~\ref{alg:ddflow} satisfies the first
condition because each node is self-contained. To account for
the second condition, let \(\Delta_p\) denote the coordination
overhead in parallel execution. Incorporating this overhead
into the bound of \citet{cormen2022introduction} yields the
following theorem.

\begin{theorem}
\label{thm:parallel_span}
Consider a parallel execution of Algorithm~\ref{alg:ddflow}
with \(p\) workers, and let \(T_p\) denote its wall-clock running
time. Assume that every open node whose processing has not yet
begun is accessible to any idle worker and that, outside periods
of coordination, any idle worker immediately begins processing
an available node. Then, the running time satisfies
\[
    T_p \leq \frac{\mathcal W}{p}
    + \left(1-\frac{1}{p}\right)\mathcal D
    + \Delta_p.
\]
\end{theorem}

This bound indicates that \(T_p\) approaches the ideal running
time \(\mathcal W/p\) when \(\mathcal D\) and \(\Delta_p\) are
small relative to \(\mathcal W/p\). The following proposition
establishes an upper bound on \(\mathcal D\).

\begin{proposition}
\label{lem:chain_work}
Let \(\Lambda:=\sum_{j\in N}(|\operatorname{dom}(x_j)|-1)\),
\(L_{\max}:=n+\Lambda\), and let \(t_{\max}\) denote the maximum
node-processing time. In any execution of
Algorithm~\ref{alg:ddflow}, every parent--child chain contains
at most \(L_{\max}+1\) nodes. Consequently, $\mathcal D\leq (L_{\max}+1)t_{\max}$.
Furthermore, if the number of filtering rounds and the maximum
length of the partial paths considered in each round are bounded, and all remaining node-processing operations, including the solution of the DD-flow LP, have polynomial complexity in the parameters specified below, then \(t_{\max}\), measured in terms of elementary operations, is polynomial in the maximum DD width, the number of variables \(n\), the number of side constraints \(m\), and the variable domain sizes.
\end{proposition}

The upper bound on \(\mathcal D\) established in
Proposition~\ref{lem:chain_work} depends on the problem size and the
maximum work per node, but not explicitly on the number of nodes
in the \BB tree. In contrast, \(\mathcal W\) aggregates the
processing times of all nodes and therefore grows with the size
of the tree. Consequently, for sufficiently large \BB trees,
\(\mathcal D\) can become negligible relative to \(\mathcal W/p\).
The coordination overhead \(\Delta_p\) depends on the
implementation and the underlying hardware, and the computational
results in Appendix~\ref{app:swfed_telemetry} demonstrate
this overhead. When both \(\mathcal D\)
and \(\Delta_p\) are small relative to \(\mathcal W/p\),
Theorem~\ref{thm:parallel_span} implies that
\(T_p\approx\mathcal W/p\), indicating near-linear parallel
speedup relative to the total work of the execution. Appendix~\ref{app:swfed_telemetry} discusses how this approximation
relates to the parallel speedup achieved relative to a single-worker
execution.

\section{Computational Study}
\label{sec:computation}

In this section, we present an extensive computational study
to evaluate the performance of the proposed DD~\BC method. To ensure a meaningful comparison, we benchmark our method against a state-of-the-art MIP solver with a dedicated extension for parallel execution. We consider five problem families that are representative of mainstream combinatorial optimization problems widely studied in the DD literature and that naturally admit practically relevant side constraints. All computational experiments are conducted on these five problem families, which are summarized in Table~\ref{tab:benchmarks} along with their underlying core combinatorial structures and the corresponding side constraints.

\begin{table}[!htbp]
\TABLE
{Problem families.\label{tab:benchmarks}} {\footnotesize\setlength{\tabcolsep}{3pt}\renewcommand{\arraystretch}{1}
\begin{tabularx}{\textwidth}{@{}l
  >{\hsize=.88\hsize\raggedright\arraybackslash}X
  >{\hsize=.90\hsize\raggedright\arraybackslash}X
  >{\hsize=1.42\hsize\raggedright\arraybackslash}X
  >{\hsize=.80\hsize\raggedright\arraybackslash}X@{}}
\toprule
Label & Problem & Combinatorial core in DD & Side constraints & References \\
\midrule
MWIS & Maximum Weight Independent Set
     & maximum-weight compatible vertex subset
     & positive-weight budget side constraints defined over vertex groups or vertex neighborhoods
     & \citep{bergman2014optimization,rebennack2012maximum} \\[2pt]
SEQ & Single-Machine Total Weighted Tardiness Scheduling
    & job sequence with completion-time state
    & job-family quotas and positive-weight assignment budgets over position windows
    & \citep{cire2013multivalued} \\[2pt]
MaxCut & Maximum Cut
       & two-way vertex partition with crossing-edge reward
       & service-region capacity side constraints over vertices
       & \citep{bergman2016discrete} \\[2pt]
SRFLP & Single-Row Facility Layout Problem
      & department permutation with pairwise distance costs
      & zone and heavy-department position side constraints, plus additional budget, class-quota, and cross-decision side constraints
      & \citep{coppe2022srflp} \\[2pt]
PSP & Pigment Sequencing Problem
    & period-indexed production schedule
    & sparse positive-weight budget side constraints over item--period assignments
    & \citep{coppe2024caching} \\
\bottomrule
\end{tabularx}}
{}
\end{table}

To evaluate the computational performance of the DD~\BC, we benchmark it against SCIP~\citep{achterberg2007constraint},
a widely used open-source solver for MIP and constraint optimization. Our framework is built upon SCIP,
leveraging its existing infrastructure while replacing its core
solving operations with the DD-based relaxation, filtering, and
pruning techniques described in Algorithm~\ref{alg:ddflow}.
SCIP therefore provides a natural baseline for evaluating the
sequential performance of our method. Throughout our experiments,
we use the SCIP~11.0.0 development snapshot \texttt{dfa25b6}
with SoPlex~9.0.0 and default parameter settings.

For the parallel comparison, we employ FiberSCIP,
the shared-memory implementation of the Ubiquity Generator (UG)
framework for SCIP~\citep{shinano2018fiberscip}. In FiberSCIP,
a load coordinator collects unexplored subproblems, distributes
them among idle worker threads, and propagates incumbent updates
across all workers. Each worker runs an independent SCIP instance
to explore its \BB subproblem.

\subsection{Experimental Design}

To minimize researcher discretion in instance selection, we
construct the benchmark pools from established sources. Benchmark~A
consists of standard benchmark libraries widely used in the DD
literature, whereas Benchmark~B consists of parameter grids
specified in the cited DD studies. We include every native
instance in these pools and augment it with side constraints
generated deterministically according to the procedure described
in Appendix~\ref{app:side_generation}.
Table~\ref{tab:benchmark_sources} summarizes the two benchmark
classes and their respective sources. We refer
to each native instance as a \emph{parent} and each resulting
side-constrained instance as a \emph{cell}.

\begin{table}[!htbp]
\TABLE
{Benchmark classes and sources.\label{tab:benchmark_sources}} {\footnotesize\setlength{\tabcolsep}{4pt}\renewcommand{\arraystretch}{1}
\begin{tabularx}{\textwidth}{@{}l>{\hsize=1.15\hsize\raggedright\arraybackslash}X>{\hsize=1.15\hsize\raggedright\arraybackslash}X>{\hsize=.70\hsize\raggedright\arraybackslash}X@{}}
\toprule
Family & Benchmark A & Benchmark B & Benchmark B source \\
\midrule
MWIS & 80 DIMACS clique graphs, complemented and assigned unit vertex weights \citep{johnson1996dimacs} & 180 instances from the published \(G(200,p)\) grid with unit weights \citep{bergman2014optimization} & Published instance files \\
MaxCut & 71 G-set instances \citep{helmberg2000spectral,ye2003gset} & 300 instances from the published \(n\)-by-density design \citep{bergman2016discrete} & Regenerated from the published design \\
SEQ & 375 OR-Library single-machine total weighted tardiness instances \citep{beasley1990orlibrary,crauwels1998local} & 120 instances from the published \(n=15\) grid \citep{cire2013multivalued} & Reconstructed with the authors' archived generator under documented settings \\
SRFLP & 100 traditional SRFLP cores distributed with the cSRFLP artifact \citep{coppe2022srflp} & 1,970 instances from the published constrained-SRFLP grid \citep{coppe2022srflp} & Published instance and constraint files \\
PSP & 59 CSPLib problem 058 (discrete lot sizing) instances \citep{csplibprob058} & 540 instances from the published generated grid \citep{coppe2024caching} & Published instance files \\
\bottomrule
\end{tabularx}}
{}
\end{table}
In practice, modern MIP solvers often obtain high-quality primal
solutions early in the search through primal heuristics and
subsequently devote a substantial portion of their computational
effort to tightening the dual bound. To isolate dual-bound
performance from the effectiveness of primal heuristics, we
design our experiments to assess the ability of the competing
methods to close a common initial optimality gap. For each cell,
we employ SCIP's primal heuristics to obtain an initial feasible
solution and provide the resulting primal bound to all competing
methods. Therefore, the time spent generating this initial solution is
excluded from the reported wall-clock running times.

In our experiments, DD~\BC neither generates cutting planes
during the search nor introduces additional inequalities at any
node. This design choice allows us to evaluate the intrinsic
computational capabilities of the proposed algorithm without
the influence of problem-specific cutting planes. Thus, the
reported results reflect the effectiveness of partial-path
filtering, DD-based pruning and branching rather than the strength of
cuts tailored to individual problem families. These results
also establish a baseline for future variants of DD~\BC that
incorporate cutting-plane techniques.

Table~\ref{tab:experiment_metadata} summarizes the five
experiments conducted in this study. Experiments~1 and~2
assess the single-core competitiveness of DD~\BC against
SCIP on side-constrained instances and investigate how their
relative performance varies with instance structure.
Experiment~3 examines whether, in the absence of side
constraints, DD~\BC achieves performance comparable to that
of the reference DD-based \BB algorithm. Experiment~4
evaluates the parallel scalability of DD~\BC relative to
FiberSCIP under identical thread counts, while Experiment~5
investigates whether the observed parallel speedup is sustained
as the number and tightness of the side constraints increase.
While Experiments~1--3 establish the sequential competitiveness of DD~\BC relative to SCIP and traditional DD-based algorithms, demonstrating comparable and often superior computational performance, the primary objective of the algorithmic design of DD~\BC is to facilitate efficient parallel execution through balanced computational workloads and low communication overhead. Accordingly, we present the single-core results in
Appendix~\ref{app:single_core} and devote Sections~\ref{sec:parallel} and~\ref{sec:side_strength} to Experiments~4 and~5, respectively, which constitute the main focus of our computational study. The DD~\BC settings used in the experiments are given in Appendix~\ref{app:experiments}.

\begin{table}[!htbp]
\TABLE
{Computational experiments.\label{tab:experiment_metadata}} {\footnotesize\setlength{\tabcolsep}{4pt}\renewcommand{\arraystretch}{1}
\begin{tabularx}{\textwidth}{@{}l>{\hsize=1.80\hsize\raggedright\arraybackslash}X>{\hsize=.62\hsize\raggedright\arraybackslash}X>{\hsize=.58\hsize\raggedright\arraybackslash}X@{}}
\toprule
Experiment & Instance design & Solvers & Discussed in \\
\midrule
E1 & Complete augmented Benchmark~A at \(m_{\mathrm{side}}\in\{1,10,50\}\) (2,055 cells) & DD~\BC vs.\ SCIP & Appendix~\ref{sec:aggregate} \\
E2 & Complete augmented Benchmark~B at \(m_{\mathrm{side}}\in\{1,10,50\}\) (9,330 cells) & DD~\BC vs.\ SCIP & Appendix~\ref{sec:boundary} \\
E3 & Complete native Benchmark~A+B at \(m_{\mathrm{side}}=0\) (3,795 parents) & DD~\BC vs.\ DD-Ref\,* & Appendix~\ref{sec:m0} \\
E4 & Selected cohort from E1--E2 (384 cells) at \(p\in\{1,4,8,16,32\}\) threads & DD~\BC vs.\ FiberSCIP & \S\ref{sec:parallel} \\
E5 & 50 parents from the E4 cohort, \(m_{\mathrm{side}}\in\{1,10,20,30,40,50\}\) side constraints at three strength levels, \(p\in\{1,8,32\}\) threads & DD~\BC & \S\ref{sec:side_strength} \\
\bottomrule
\end{tabularx}}
{*\,DD-Ref denotes the family-specific reference DD-based branch-and-bound and is used only at \(m_{\mathrm{side}}=0\).}
\end{table}

\subsection{Parallel Performance}
\label{sec:parallel}
\label{sec:parallel_results}

\begin{figure}[!htbp]
\centering
\includegraphics[width=0.9\textwidth]{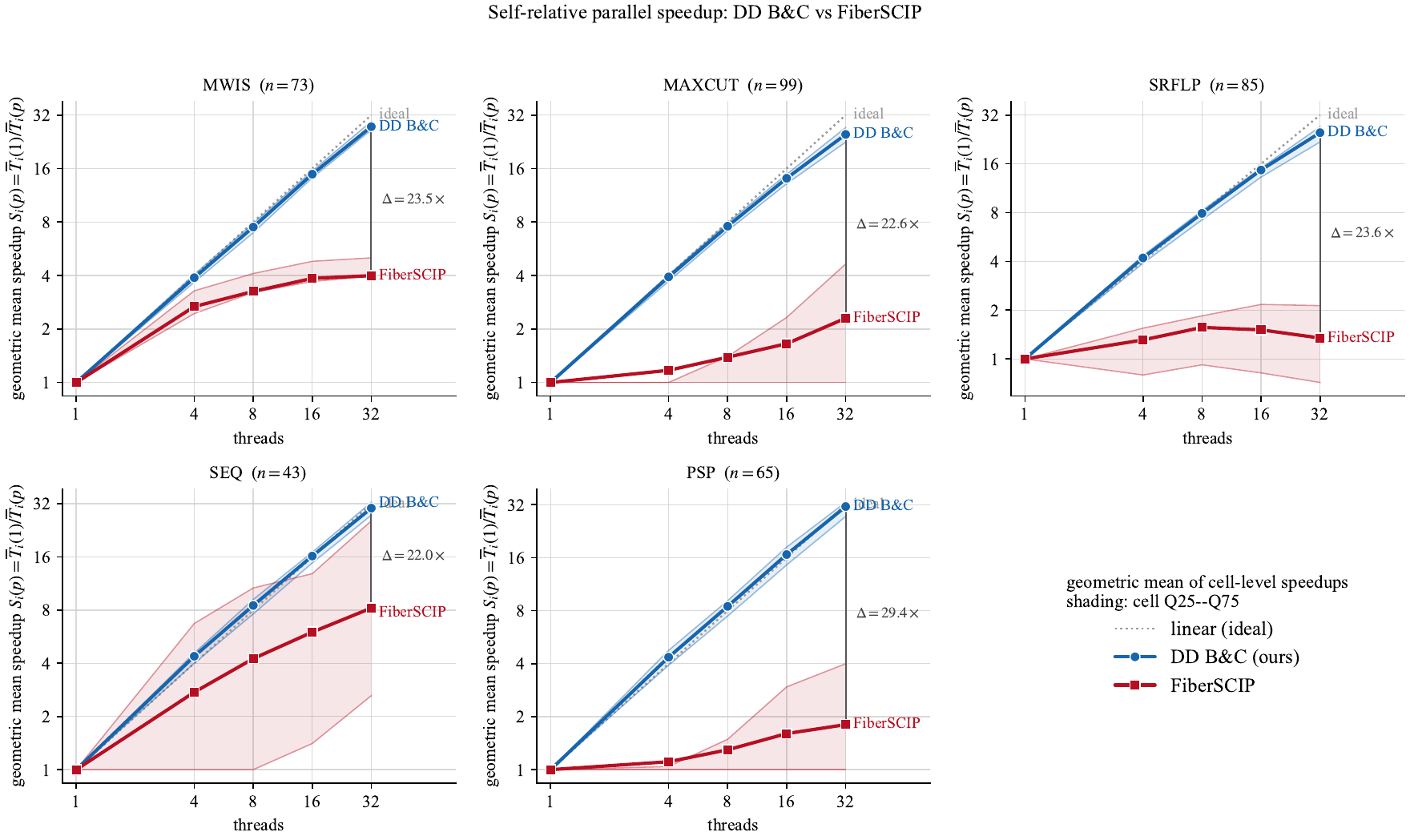}
\caption{Self-relative parallel speedup on 365 paired cells (MWIS 73, MaxCut 99, SRFLP 85, SEQ 43, PSP 65).  Lines are family geometric means, bands are the 25th--75th percentiles across cell speedups, and the dotted line is ideal scaling; black labels give the additive 32-thread gap between means. Higher values indicate better performance. \label{fig:parallel_speedup}}
\end{figure}

\begin{figure}[!htbp]
\centering
\includegraphics[width=0.9\textwidth]{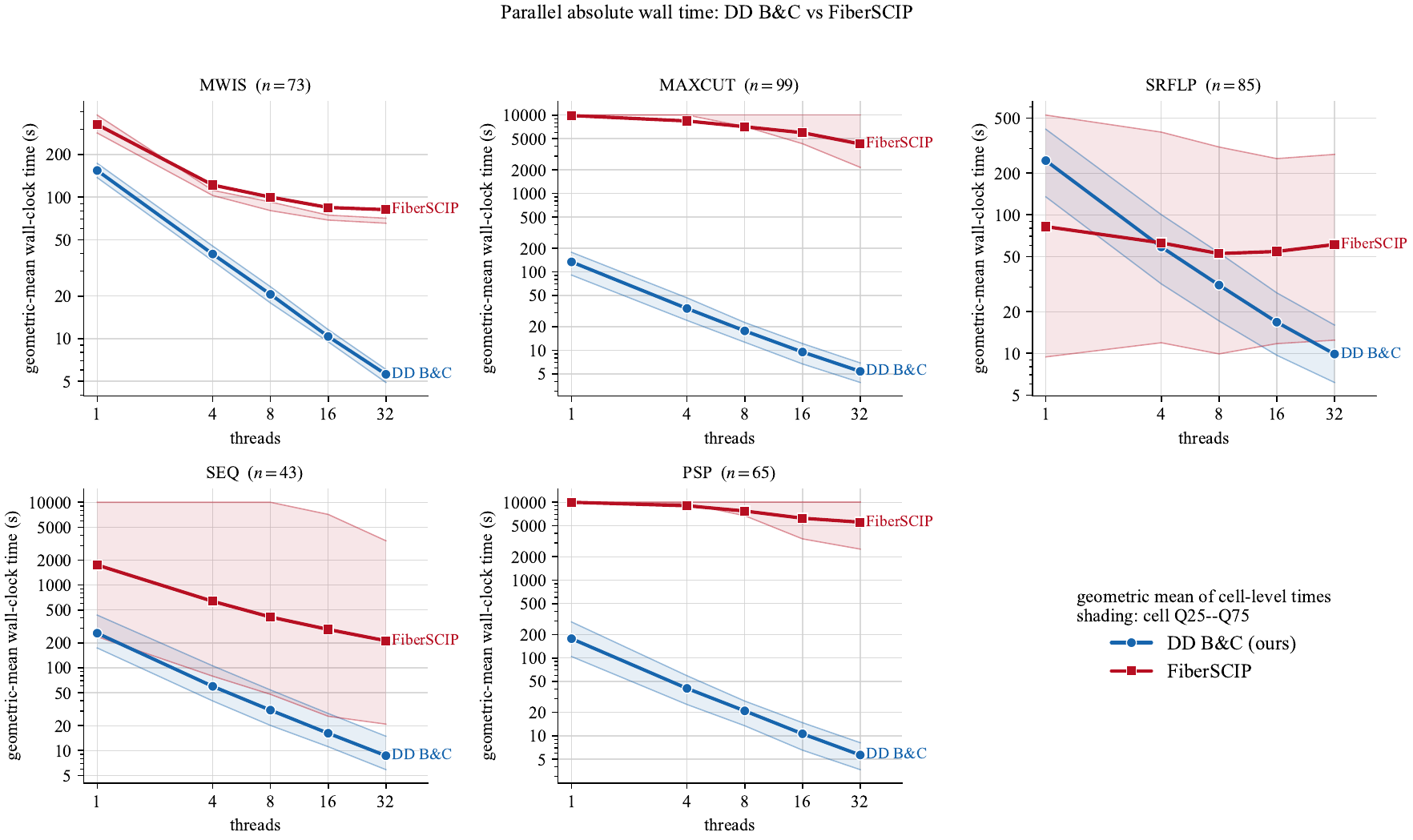}
\caption{Absolute wall-clock proof time on the same samples as Figure~\ref{fig:parallel_speedup}. Lines are family geometric means, and bands are the 25th--75th percentiles across cell-level three-run mean times. Censored FiberSCIP runs enter at 10,000 seconds, so its geometric-mean centers are lower bounds wherever censoring occurs. Lower values indicate better performance. \label{fig:parallel_abswall}}
\end{figure}

Experiment~4 evaluates the parallel scalability of DD~\BC
on a subset of cells from Experiments~1 and~2, using FiberSCIP
as a reference for comparison at identical thread counts.
Specifically, we select cells for which the single-core
wall-clock time required by DD~\BC to prove optimality is
strictly between 60 and 600 seconds. We adopt self-relative
speedup as the primary performance metric to assess the
parallel scalability of each method relative to its own
single-core performance. Figures~\ref{fig:parallel_speedup}
and~\ref{fig:parallel_abswall} report the self-relative speedup
and absolute wall-clock time required to prove optimality,
respectively, across problem families.

As shown in Figure~\ref{fig:parallel_speedup}, the speedup of
DD~\BC increases with the number of threads across all problem
families, with no apparent saturation at the largest thread
count tested. At 32~threads, DD~\BC achieves geometric-mean
speedups of 27.5, 30.2, 24.9, 24.9, and 31.2 for MWIS, SEQ,
MaxCut, SRFLP, and PSP, respectively, demonstrating near-linear
parallel scalability across a diverse range of problem structures.
In contrast, FiberSCIP exhibits substantially lower geometric-mean
speedups across all problem families at every multithreaded
configuration. Its speedup peaks at 8~threads for SRFLP before
declining and plateaus beyond 16~threads for MWIS, while
continuing to increase for MaxCut, SEQ, and PSP. Note that all
single-thread FiberSCIP runs for PSP reach the time limit;
the reported speedups for this family are therefore computed
using censored single-thread running times and should be
interpreted accordingly.

Appendix~\ref{app:swfed_telemetry} relates the empirical speedups
reported in Figure~\ref{fig:parallel_speedup} to the three terms
of the parallel running-time bound established in
Theorem~\ref{thm:parallel_span}. At 32~threads, the number of
DD builds and the node-processing time per DD build remain
within 1.7\,\% and 7.1\,\% of their respective single-thread
values. At the same thread count, coordination accounts for
only 0.5--2.8\,\% of total worker time across four problem
families and 12.3\,\% for SRFLP, while the idle fraction does
not exceed 1.6\,\%. The reported end-to-end running times
also include operations such as model loading, root-node
processing, and final verification, whose computational costs
do not decrease proportionally with the number of threads.
At 32~threads, these largely fixed costs account for much
of the remaining deviation from ideal linear speedup.

Figure~\ref{fig:parallel_abswall} complements the speedup analysis
by comparing the absolute wall-clock running times of the two
methods. For the instances considered, DD~\BC achieves lower
geometric-mean running times than FiberSCIP for MWIS, MaxCut,
SEQ, and PSP at every thread count. For SRFLP, FiberSCIP achieves
a lower geometric mean of the capped running times in the
single-thread configuration, whereas DD~\BC outperforms FiberSCIP
from four threads onward. At 32~threads, DD~\BC achieves
geometric-mean running times of 5.6, 5.4, 8.7, 9.9, and
5.7 seconds for MWIS, MaxCut, SEQ, SRFLP, and PSP, respectively,
compared with 81.5, 4{,}281.3, 212.4, 61.1, and 5{,}548.7 seconds
for FiberSCIP. These results demonstrate that the superior
parallel scalability of DD~\BC also translates into substantial
reductions in absolute running times across all five problem
families.

As is common in multithreaded computing, the timing of
interactions among threads may vary across executions. To
account for this variability, we perform three independent
runs for each cell at each thread count and report the mean
values. Appendix~\ref{app:parallel_repeatability} shows that DD~\BC
exhibits substantially greater stability than FiberSCIP in
search tree size and, consequently, in running time, and
discusses the algorithmic features underlying this stability.

Memory consumption is an important factor in parallel scalability.
In Experiment~4, the memory footprint of DD~\BC grows substantially
more slowly than that of FiberSCIP as the number of threads
increases. This disparity reflects a fundamental difference in
how the two frameworks replicate solver state across workers. A common approach in parallel MIP solvers is to equip each worker with an independent copy of the solver environment, including the full model representation and substantial auxiliary data structures~\citep{ralphs2018parallel}. FiberSCIP follows this approach, with each solver thread maintaining a local SCIP instance of the presolved problem~\citep{shinano2018fiberscip}.
In contrast, DD~\BC maintains a single representation of the base problem and shares global search state among workers.
Each worker maintains only the node-local DD and the LP workspace required to process its assigned node. Consequently, increasing the number of workers incurs additional memory requirements primarily for node-processing workspaces rather than for replicating entire solver environments, resulting in more favorable memory scalability.

\begin{figure}[!htbp]
\centering
\includegraphics[width=0.9\textwidth]{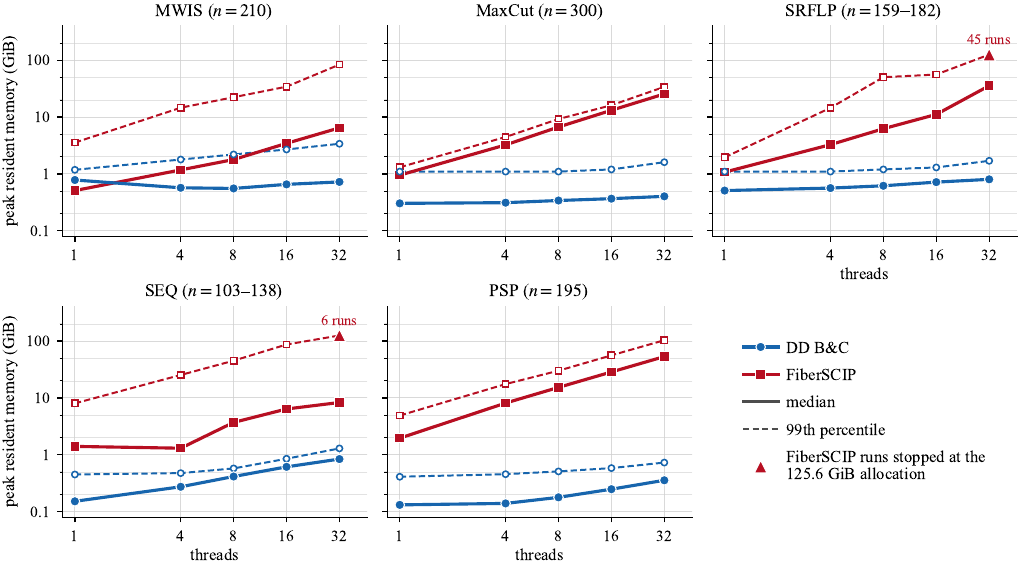}
\caption{Peak resident memory per run in Experiment~4. Solid lines represent medians, and dashed lines represent the 99th percentiles. Triangles indicate FiberSCIP runs terminated upon exceeding the allocated memory limit of 125.6~GiB. The corresponding 99th-percentile values for FiberSCIP therefore represent lower bounds on actual peak memory requirements. Lower values indicate better performance.}\label{fig:parallel_memory}
\end{figure}

The results of Experiment~4 quantitatively confirm this difference in memory scalability, as presented in Figure~\ref{fig:parallel_memory}. As the thread count increases from one to 32, the median peak resident memory per run increases from 0.31 to 0.62~GiB for DD~\BC, compared with an increase from 0.98 to 21.9~GiB for FiberSCIP. The disparity is even more pronounced at the 99th percentile, which increases from 1.1 to 2.4~GiB for DD~\BC and from 6.7 to at least 125.2~GiB for FiberSCIP. At 32~threads, 51 FiberSCIP runs exceed their memory allocation of 125.6~GiB, whereas none of the DD~\BC runs across the 384 cells exceeds its substantially smaller allocation of 62.8~GiB. These results highlight the favorable memory scalability of DD~\BC, particularly at higher thread counts. Appendix~\ref{app:memory_diagnostics} provides details on the memory allocations and the methodology used to measure peak memory consumption.

\subsection{Parallel Scalability under More Numerous and Tighter Side Constraints}
\label{sec:side_strength}

Experiment~5 investigates whether the parallel speedup of
DD~\BC is sustained as the side constraints become more
numerous and tighter. Unlike Experiment~4, in which the
side constraints of each cell remain fixed, this experiment
systematically varies both the number of side constraints
and the tightness of their right-hand sides while keeping
the underlying parent instances unchanged.

We randomly sample 50 native parents from the cohort of Experiment~4, with ten parents selected from each problem family. For each parent, we generate 50 new side constraints and calibrate their right-hand sides so that approximately 80\,\%, 50\,\%, and 20\,\% of sampled native-feasible solutions satisfy all of them. These levels define \emph{weak}, \emph{medium}, and \emph{strong} side constraints. An instance with \(m_{\mathrm{side}}\in\{1,10,20,30,40,50\}\) side constraints retains the first \(m_{\mathrm{side}}\) rows at a given strength level, thereby ensuring that the feasible sets are nested with respect to both the number and the strength of the side constraints. All instances derived from a parent share a common initial incumbent. Each instance is solved with \(p\in\{1,8,32\}\) threads, three repetitions, and a time limit of 3,000 seconds. Appendix~\ref{app:side_strength} details the instance construction, the run settings, and the two paired comparisons, with their bootstrap confidence intervals and equivalence margins, that were specified before the experiments.

All 6,480 runs for MWIS, MaxCut, SEQ, and SRFLP terminate
with proven optimality. Of the 1,620 PSP runs, 1,565 prove
optimality, 52 reach the time limit (43 at one thread and
nine at eight threads), and three terminate due to insufficient
memory. The time-limit terminations occur exclusively in
instances at the medium or strong constraint levels derived
from three PSP parents. All three out-of-memory terminations
correspond to the 32-thread repetitions of parent
\texttt{psp\_50\_5\_90\_1\_0} with \(m_{\mathrm{side}}=50\) at the strong
constraint level. Consequently, the 32-thread speedup is
unavailable for this configuration, and the corresponding
parent is excluded from both primary paired comparisons,
leaving 49 parents for statistical analysis. For every
instance, the proven optimal objective values are consistent
across all thread counts and repetitions that terminate with
proven optimality. Table~\ref{tab:side_strength_speedup}
shows the resulting parallel speedups.

\begin{table}[!htbp]
\TABLE
{32-thread speedup as side constraints become more numerous and tighter.\label{tab:side_strength_speedup}}
{\small\setlength{\tabcolsep}{5pt}
\begin{tabular}{@{}l rrrrrr rr@{}}
\toprule
 & \multicolumn{6}{c}{Strong, number of side constraints \(m_{\mathrm{side}}\)} & \multicolumn{2}{c}{\(m_{\mathrm{side}}=50\)} \\
\cmidrule(lr){2-7}\cmidrule(l){8-9}
Family & 1 & 10 & 20 & 30 & 40 & 50 & Weak & Medium \\
\midrule
MWIS   & 31.3 & 33.0 & 29.3 & 28.1 & 29.2 & 30.3 & 29.6 & 32.4 \\
MaxCut & 23.9 & 22.0 & 23.2 & 22.9 & 21.9 & 22.8 & 23.3 & 22.8 \\
SEQ    & 30.2 & 26.4 & 29.6 & 25.5 & 25.0 & 28.3 & 26.4 & 26.3 \\
SRFLP  & 23.0 & 25.2 & 27.1 & 23.5 & 25.9 & 24.5 & 26.6 & 25.7 \\
PSP    & 31.0 & 31.5 & 30.4 & 20.3 & 22.2 & 27.0\rlap{\(^{a}\)} & 31.9 & 25.2 \\
\midrule
Overall & 27.6 & 27.3 & 27.8 & 23.9 & 24.7 & 26.4 & 27.4 & 26.3 \\
Overall, 8 threads & 8.1 & 8.0 & 8.2 & 7.2 & 7.5 & 7.4 & 7.9 & 7.7 \\
\bottomrule
\end{tabular}}
{Entries are geometric means of parent-level speedups over ten parents per family. \(^{a}\)Nine parents; the 32-thread runs of \texttt{psp\_50\_5\_90\_1\_0} end out of memory.}
\end{table}

The constraint-count comparison (\(m_{\mathrm{side}}=50\) versus \(m_{\mathrm{side}}=1\))
yields a 32-thread speedup ratio of 0.957, with a 90\,\%
confidence interval of \([0.905,1.012]\), narrowly failing
to satisfy the prespecified equivalence margins of
\([1/1.10,1.10]\). In contrast, the constraint-strength comparison (strong versus weak) yields a speedup ratio of 0.969, with a confidence interval of \([0.915,1.023]\), which lies entirely within the equivalence
margins. Across MWIS, MaxCut, SEQ, and SRFLP, the family-level
speedup ratios range from 0.92 to 1.07, whereas those for PSP
are between 0.86 and 0.88. The lower ratios observed for PSP
are largely attributable to censored single-thread runs,
for which the computed 32-thread speedups underestimate
the actual speedups. Sensitivity analyses show that excluding
censored instances or moderately inflating their censored
running times yields confidence intervals that satisfy the
equivalence criterion, whereas larger inflation factors
cause the intervals to extend beyond the equivalence margins
again.

Increasing both the number and tightness of the side constraints
substantially alters the underlying optimization problems.
The optimal objective value changes for 31 of the 49 parents
whose optimal values are available under both settings, while
the family-weighted mean running times increase from 165.0\,s
to 254.4\,s at one thread and from 6.0\,s to 9.3\,s at
32~threads. Despite these changes in problem structure and
computational difficulty, the aggregate parallel speedup remains
remarkably stable, ranging from 23.9 to 28.8 at 32~threads
and from 7.2 to 8.3 at 8~threads across all 18 combinations
of constraint cardinality and strength. Overall, these results
provide strong empirical evidence that the parallel scalability
of DD~\BC is robust to increases in both the number and
tightness of the side constraints.

\FloatBarrier

\section*{Acknowledgement}

This work was supported in part by the U.S. Air Force Office of Scientific Research grant FA9550261B176, and the National Science Foundation grant CMMI-2547883.


\bibliographystyle{informs2014}
\bibliography{references}

\newpage
\setcounter{section}{0}
\renewcommand{\thesection}{\Alph{section}}
\renewcommand{\theHsection}{app.\Alph{section}}
\section*{Appendix}
The appendix is organized into three parts.
Appendix~\ref{app:correctness_proofs} provides proofs of the propositions, lemmas, and theorems established in the main text, following their order of appearance.
Appendix~\ref{app:additional_discussion} demonstrates that the sufficient pruning condition in Section~\ref{sec:certificates} is not necessary and provides further discussion of state merging during branching. Finally, Appendix~\ref{app:experiments} presents additional implementation details and describes the measurement procedures employed in the computational experiments. It also reports the single-core Experiments~1--3.

\section{Proofs of Results Stated in the Main Text}
\label{app:correctness_proofs}
\label{app:filtering_proofs}
\label{app:node_work_details}

\begin{proof}[Proof of Proposition~\ref{prop:separation}.]
According to Definition~\ref{def:separation}, we first show that the DD produced by Algorithm~\ref{alg:separation} contains no partial path $\bar{\mt{P}} = (\bar{\mt{a}}_k, \bar{\mt{a}}_{k+1}, \dotsc, \bar{\mt{a}}_l) \in \mt{A}_k \times \mt{A}_{k+1} \times \dotsc \times \mt{A}_l$ with $\mt{tail}(\bar{\mt{a}}_k) = \mt{tail}(\mt{a}_k)$ and $\mt{l}(\bar{\mt{a}}_i) = \mt{l}(\mt{a}_i)$ for all $i \in \{k, \dotsc, l\}$.
	Starting from the node $\mt{tail}(\mt{a}_k)$, we follow arcs whose labels match those of $\mt{P}$.
	By line~7 of the algorithm, the original path $\mt{P}$ cannot be followed since the arc $\mt{a}_k$ is removed.
	The only outgoing arc from $\mt{tail}(\mt{a}_k)$ with label $\mt{l}(\mt{a}_k)$ is the arc created in line~4 connecting $\mt{tail}(\mt{a}_k)$ to the newly created node
	$\tilde{\mt{u}}_{k+1}$; denote this arc by $\bar{\mt{a}}_k$.
	Proceeding similarly, for each $i = k+2, \dotsc, l$, there is a unique arc with label $\mt{l}(\mt{a}_{i-1})$ created in line~4 that connects $\tilde{\mt{u}}_{i-1}$ to $\tilde{\mt{u}}_i$.
	Denote these arcs by $\bar{\mt{a}}_{i-1}$.
	Thus, the constructed sequence $(\bar{\mt{a}}_k, \bar{\mt{a}}_{k+1}, \dotsc, \bar{\mt{a}}_{l-1}) \in \mt{A}_k \times \mt{A}_{k+1} \times \dotsc \times \mt{A}_{l-1}$
	satisfies $\mt{tail}(\bar{\mt{a}}_k) = \mt{tail}(\mt{a}_k)$ and $\mt{l}(\bar{\mt{a}}_i) = \mt{l}(\mt{a}_i)$ for all $i \in \{k, \dotsc, l-1\}$.
	However, the algorithm does not create any arc from $\tilde{\mt{u}}_l$ to a node in layer $l+1$ with label $\mt{l}(\mt{a}_l)$.
	Therefore, the sequence cannot be extended to form a partial path of length $l-k+1$ with the required labels.
	Consequently, the partial path $\mt{P}$ is excluded from $\mt{D}$.

Next, we show that this procedure neither adds any new solution to $\Sol(\mt{D})$ nor removes any solution in $\Sol(\mt{D})$ that does not overlap with the solution encoded by $\mt{P}$. For the first claim, it suffices to consider a solution encoded by a path $\widehat{\mt{P}}=(\widehat{\mt{a}}_1,\dotsc,\widehat{\mt{a}}_n)$ of the DD returned by Algorithm~\ref{alg:separation} that traverses at least one newly added node $\tilde{\mt{u}}_i$ for some $k+1\leq i\leq l$, since otherwise $\widehat{\mt{P}}$ is already a path in $\mt{D}$ and therefore encodes a solution in $\Sol(\mt{D})$.
Let $i^*$ be the largest index such that $\tilde{\mt{u}}_{i^*}$ is traversed by $\widehat{\mt{P}}$. By Algorithm~\ref{alg:separation}, the path must then traverse all nodes $\tilde{\mt{u}}_i$ for $i=k+1,\dotsc,i^*$, since each $\tilde{\mt{u}}_i$ can only be reached from $\tilde{\mt{u}}_{i-1}$. Construct a new path by replacing $\widehat{\mt{a}}_j$ with $\mt{a}_j$ for all $j=k,\dotsc,i^*-1$; by line~4 of the algorithm, these arcs have the same labels as the corresponding arcs of $\widehat{\mt{P}}$. Next, replace $\widehat{\mt{a}}_{i^*}$ with the arc in $\mt{D}$ connecting $\mt{tail}(\mt{a}_{i^*})$ to $\mt{head}(\widehat{\mt{a}}_{i^*})$, which has the same label as $\widehat{\mt{a}}_{i^*}$ by line~6 of the algorithm. All remaining arcs of $\widehat{\mt{P}}$ are left unchanged, since they already belong to $\mt{D}$. The resulting path therefore lies entirely in $\mt{D}$ and has the same sequence of arc labels as $\widehat{\mt{P}}$. Hence, it encodes the same solution, showing that the procedure does not add any new solution to $\Sol(\mt{D})$.

For the second claim, it suffices to consider a solution encoded by a path $\widehat{\mt{P}}=(\widehat{\mt{a}}_1,\dotsc,\widehat{\mt{a}}_n)$ in $\mt{D}$ that does not contain $\mt{P}$ as a subpath. If $\mt{tail}(\widehat{\mt{a}}_k)\neq\mt{tail}(\mt{a}_k)$, then the entire path remains unchanged throughout the algorithm and therefore remains a path in the DD returned by Algorithm~\ref{alg:separation}. Hence, suppose that $\mt{tail}(\widehat{\mt{a}}_k)=\mt{tail}(\mt{a}_k)$ and that $\widehat{\mt{a}}_i=\mt{a}_i$ for all $i=k,\dotsc,i^*$ for some $k\leq i^*<l$. Construct a new path from $\widehat{\mt{P}}$ by replacing each arc $\widehat{\mt{a}}_i$, for $i=k,\dotsc,i^*$, with the newly created arc connecting $\tilde{\mt{u}}_{i}$ to $\tilde{\mt{u}}_{i+1}$, which has the same label by line~4 of the algorithm. Further, replace $\widehat{\mt{a}}_{i^*+1}$ with the arc connecting $\tilde{\mt{u}}_{i^*+1}$ to $\mt{head}(\widehat{\mt{a}}_{i^*+1})$, which has the same label by line~6 of the algorithm. All remaining arcs of $\widehat{\mt{P}}$ are left unchanged. The resulting path therefore lies entirely in the DD returned by Algorithm~\ref{alg:separation} and has the same sequence of arc labels as $\widehat{\mt{P}}$. Hence, it encodes the same solution, showing that the procedure does not remove any solution in $\Sol(\mt{D})$ whose encoding path does not contain $\mt{P}$ as a subpath.
\end{proof}

\begin{proof}[Proof of Proposition~\ref{prop:separation-complexity}.]
The for-loop in lines 2--6 of Algorithm~\ref{alg:separation} performs $l-k$ iterations over $i \in \{k+1, \dotsc, l\}$, while the inner for-loop in lines~5--6 executes
	$|\delta^+(\mt{tail}(\mt{a}_i))| - 1$ iterations for each $i$.
	By the definition, we have $|\delta^+(\mt{tail}(\mt{a}_i))| \leq \tau$, which implies an overall time complexity of $\mathcal{O}\big((l-k)\tau\big)$.
	Finally, the operation in line~7 runs in $\mathcal{O}(1)$ time, yielding the desired result.
\end{proof}

\begin{proof}[Proof of Proposition~\ref{prop:infeasible}.]
For the forward direction, suppose that the partial path $\mt{P}$ is infeasible with respect to $\vc{\alpha}\tr \vc{x} \leq \beta$. We show that $r^* + t^* + \sum_{i=k}^l \mt{l}(\mt{a}_i)\alpha_i > \beta$. Assume by contradiction that $r^* + t^* + \sum_{i=k}^l \mt{l}(\mt{a}_i)\alpha_i \leq \beta$. Let $(\mt{a}^*_1, \dotsc, \mt{a}^*_{k-1})$ and $(\mt{a}^*_{l+1}, \dotsc, \mt{a}^*_n)$ be partial paths attaining the shortest-path values $r^*$ and $t^*$, respectively. Then the concatenated path $\bar{\mt{P}} = (\mt{a}^*_1, \dotsc, \mt{a}^*_{k-1}, \mt{a}_k, \dotsc, \mt{a}_l, \mt{a}^*_{l+1}, \dotsc, \mt{a}^*_n)$ is an $\mt{r}$--$\mt{t}$ path containing $\mt{P}$ as a subpath. Its associated solution satisfies
	\[
	\vc{\alpha}\tr \bar{\vc{x}} = \sum_{i=1}^{k-1} \mt{l}(\mt{a}^*_i)\alpha_i + \sum_{i=l+1}^{n} \mt{l}(\mt{a}^*_i)\alpha_i + \sum_{i=k}^{l} \mt{l}(\mt{a}_i)\alpha_i = r^* + t^* + \sum_{i=k}^{l} \mt{l}(\mt{a}_i)\alpha_i \leq \beta,
	\]
	contradicting the assumption that $\mt{P}$ is infeasible (see Definition~\ref{def:infeasible}). Hence, the desired inequality must hold.

	For the reverse direction, suppose that $r^* + t^* + \sum_{i=k}^{l} \mt{l}(\mt{a}_i)\alpha_i > \beta$. Consider any $\mt{r}$--$\mt{t}$ path $\bar{\mt{P}} = (\bar{\mt{a}}_1, \dotsc, \bar{\mt{a}}_{k-1}, \mt{a}_k, \dotsc, \mt{a}_l, \bar{\mt{a}}_{l+1}, \dotsc, \bar{\mt{a}}_n)$ that contains $\mt{P}$ as a subpath. Then
	\[
	\vc{\alpha}\tr \bar{\vc{x}} = \sum_{i=1}^{k-1} \mt{l}(\bar{\mt{a}}_i)\alpha_i + \sum_{i=l+1}^{n} \mt{l}(\bar{\mt{a}}_i)\alpha_i + \sum_{i=k}^{l} \mt{l}(\mt{a}_i)\alpha_i \geq r^*+t^* + \sum_{i =k}^l \mt{l}(\mt{a}_i)\alpha_i > \beta,
	\]
	where the first inequality holds because any partial path from $\mt{r}$ to $\mt{tail}(\mt{a}_k)$ has weight at least $r^*$, and any partial path from $\mt{head}(\mt{a}_l)$ to $\mt{t}$ has weight at least $t^*$. The strict inequality follows from the assumption. Thus, every $\mt{r}$--$\mt{t}$ path containing $\mt{P}$ violates $\vc{\alpha}\tr \vc{x} \leq \beta$. Therefore, $\mt{P}$ is infeasible with respect to the inequality.
\end{proof}

\begin{proof}[Proof of Proposition~\ref{prop:filtering-complexity}.]
	Since we only consider partial paths of fixed length $\ell$, it suffices to solve the top-down one-to-all shortest path problem from the root node $\mt{r}$ to the nodes at layer
	$n-\ell+1$, which contain the tail nodes of the partial paths that terminate at the terminal node.
	These values are used to compute the quantity in line~6 of Algorithm~\ref{alg:filtering}, which determines whether the selected partial path is infeasible with respect to $\vc{\alpha}^\top \vc{x} \leq \beta$, as characterized in Proposition~\ref{prop:infeasible}.
	Similarly, we only need to solve the bottom-up one-to-all shortest path problem from the terminal node $\mt{t}$ to the nodes at layer $\ell+1$ of the DD.
	Since the number of arcs across the $(n-\ell)$ layers of the DD is bounded by $(n-\ell)\omega \tau$, both computations can be carried out in $\mathcal{O}((n-\ell)\omega \tau)$ time.

	The set $\mc{P}$ contains all partial paths of length $\ell$.
	The total number of nodes that can serve as starting nodes for such paths is bounded by $(n-\ell+1)\omega$.
	From each of these nodes, the number of possible partial paths of length $\ell$ is at most $\tau^\ell$.
	For each such path, the separation procedure can be performed in $\mathcal{O}(\rho)$ time, according to Proposition~\ref{prop:separation-complexity}.

    Furthermore, the sorting operation in line~8 of the algorithm
can be performed in
$\mc{O}(\max\{n,(n-\ell+1)\omega\tau^\ell\})$ time using bucket
sort. Indeed, the cardinality of $\bar{\mc{P}}$ is bounded by
the total number of partial paths in $\mc{P}$ established above. The sorting operation requires a single traversal of $\bar{\mc{P}}$, during which each partial path is assigned to a bucket indexed by the layer of its first arc. Since there are at most $n$ such buckets, the stated complexity follows. Moreover, for nontrivial DDs, we have $\tau\geq 2$, $\ell\geq 1$, and $\omega\geq 1$. Thus, the term $(n-\ell+1)\omega\tau^\ell$ asymptotically dominates $n$. Hence, the sorting complexity reduces to $\mc{O}((n-\ell+1)\omega\tau^\ell)$.

Note that, because the separation operations in lines~9--11
are performed in nonincreasing order of the layer index of
the first arc of each infeasible partial path, each partial
path to be separated retains a unique arc-sequence representation.
This property holds even when some of its arcs have been
rerouted in previous iterations due to the separation of
overlapping partial paths. Indeed, as described in the
separation procedure of Algorithm~\ref{alg:separation}, each
partial path originating at the initial node of a separated
path either remains unchanged or has its arcs rerouted if it
shares an initial arc sequence with the separated path.
The prescribed ordering thus avoids the need to separate
multiple copies of the same partial path.

	Combining these bounds yields an overall time complexity of $\mathcal{O}\big((n-\ell+1)\omega \rho \tau^{\ell}\big)$.
\end{proof}

\begin{proof}[Proof of Proposition~\ref{prop:subpath finding}.]
	Proposition~\ref{prop:infeasible} provides the condition for checking the infeasibility of a partial path, which is implemented in line~3 of
	Algorithm~\ref{alg:subpath search}.
	To identify an infeasible subpath $\tilde{\mt{P}}$ of $\mt{P}$ of minimum length, the algorithm begins by examining partial paths of length~1 and checks all possibilities along the arcs of $\mt{P}$.
	If none are found to be infeasible, the length is increased, and all candidates of the new length are examined in top-down order.
	This process continues until an infeasible partial path is detected.
	Such a path is guaranteed to be found, since in the final iteration the full path $\mt{P}$ itself is examined, which is infeasible by assumption.
	The total number of candidate subpaths considered, as reflected in lines~1 and~2 of Algorithm~\ref{alg:subpath search}, is at most $n(n+1)/2$.
\end{proof}

\begin{proof}[Proof of Proposition~\ref{prop:refinement-filtering}.]
For the forward direction, suppose that an \rt path $\mt{P}$ is separated through the refinement of $\mt{D}$ with respect to $\vc{\alpha}^\top \vc{x} \leq \beta$.
By definition of refinement, the solution encoded by $\mt{P}$ violates $\vc{\alpha}^\top \vc{x} \leq \beta$, that is, $\mt{P}$ is infeasible with respect to this
inequality.
It follows from Proposition~\ref{prop:infeasible} and Algorithm~\ref{alg:filtering} that any infeasible partial path can be separated via partial-path filtering.
In particular, taking the partial path to be $\mt{P}$ itself, it can be separated through partial-path filtering with respect to $\vc{\alpha}^\top \vc{x} \leq \beta$.

For the converse direction, suppose that a partial path $\mt{P}$ is separated via partial-path filtering with respect to $\vc{\alpha}^\top \vc{x} \leq \beta$.
By Algorithm~\ref{alg:filtering} and Proposition~\ref{prop:infeasible}, $\mt{P}$ is infeasible with respect to this inequality.
By Definition~\ref{def:infeasible}, every solution encoded by an \rt path of $\mt{D}$ that contains $\mt{P}$ as a subpath violates $\vc{\alpha}^\top \vc{x} \leq \beta$.
Hence, every such \rt path is separated during the refinement of $\mt{D}$ with respect to this inequality.
\end{proof}

\begin{proof}[Proof of Proposition~\ref{prop:node removal}.]
	For the forward direction, suppose that a node $\mt{u} \in \mt{U}_k$, for some $k \in \{2, \dotsc, n\}$, is removed during the refinement of $\mt{D}$ with respect to
	$\vc{\alpha}^\top \vc{x} \leq \beta$.
	By definition of refinement, every \rt path passing through $\mt{u}$ encodes a solution that violates $\vc{\alpha}^\top \vc{x} \leq \beta$.
	Assume by contradiction that there exists an outgoing arc $\bar{\mt{a}} \in \delta^+(\mt{u})$ such that the partial path $\bar{\mt{P}} = \bar{\mt{a}}$ cannot be separated via partial-path filtering.
	Then $\bar{\mt{P}}$ is feasible with respect to $\vc{\alpha}^\top \vc{x} \leq \beta$ (see Algorithm~\ref{alg:filtering}).
	By Proposition~\ref{prop:infeasible}, we have $r^* + t^* + \mt{l}(\bar{\mt{a}})\alpha_k \leq \beta$, where $r^*$ is the shortest-path value from the root node $\mt{r}$ to $\mt{u}$ and $t^*$ is the shortest-path value from $\mt{head}(\bar{\mt{a}})$ to the terminal node $\mt{t}$ in the weighted DD $[\mt{D}\mid \mt{w}(.)]$ with arc weights
	$\mt{l}(\mt{a})\alpha_i$ for $\mt{a} \in \mt{A}_i$.
	Let $(\mt{a}^*_1, \dotsc, \mt{a}^*_{k-1})$ and $(\mt{a}^*_{k+1}, \dotsc, \mt{a}^*_n)$ be shortest paths attaining $r^*$ and $t^*$, respectively.
	Then the concatenated path $\mt{P} = (\mt{a}^*_1, \dotsc, \mt{a}^*_{k-1}, \bar{\mt{a}}, \mt{a}^*_{k+1}, \dotsc, \mt{a}^*_n)$ is an \rt path passing through $\mt{u}$ with the associated solution $\bar{x}_i = \mt{l}(\mt{a}^*_i)$ for all $i \in [n] \setminus \{k\}$ and $\bar{x}_k = \mt{l}(\bar{\mt{a}})$.
	This solution satisfies $\vc{\alpha}^\top \vc{x} \leq \beta$ as
	\[
	\sum_{i=1}^{k-1} \mt{l}(\mt{a}^*_i)\alpha_i + \sum_{i=k+1}^{n} \mt{l}(\mt{a}^*_i)\alpha_i + \mt{l}(\bar{\mt{a}})\alpha_k = r^* + t^* + \mt{l}(\bar{\mt{a}})\alpha_k \leq \beta,
	\]
	contradicting the assumption that all such paths are infeasible.
	Therefore, every outgoing arc of $\mt{u}$ must be separable via filtering.

	For the reverse direction, assume that for every outgoing arc $\mt{a} \in \delta^+(\mt{u})$, the partial path $\mt{P} = \mt{a}$ can be separated via partial-path filtering.
	By Proposition~\ref{prop:refinement-filtering}, every \rt path containing $\mt{P}$ as a subpath is separated through refinement.
	Since every \rt path passing through $\mt{u}$ must contain one of its outgoing arcs, it follows that all such paths are separated.
	By the definition of node removal, this is equivalent to removing $\mt{u}$ during refinement, completing the proof.
\end{proof}

\begin{proof}[Proof of Proposition~\ref{prop:merged-nodes}.]
	Let $r^*(.)$ and $t^*(.)$ denote the shortest-path value functions from the root node $\mt{r}$ and the terminal node $\mt{t}$, respectively, to each node traversed by
	$\mt{P}$ in the weighted DD $[\mt{D} \mid \mt{w}(.)]$, where arc weights are given by $\mt{l}(\mt{a})\alpha_i$ for $\mt{a} \in \mt{A}_i$ and $i \in [n]$.
	Let $\mt{P} = (\mt{a}_1, \dotsc, \mt{a}_n)$ and $\tilde{\mt{P}} = (\mt{a}_k, \dotsc, \mt{a}_l)$ for some $1 \leq k \leq l \leq n$.
	By the definition of multi-parent and multi-child nodes and the assumptions of the proposition, the nodes $\mt{tail}(\mt{a}_i)$ for all $i \in \{1, \dotsc, k\}$ and $\mt{head}(\mt{a}_j)$ for $j \in \{l, \dotsc, n\}$ are not multi-parent and multi-child, i.e., each has in-degree and out-degree at most one.
	Consequently, there exists a unique path $(\mt{a}_1, \dotsc, \mt{a}_{k-1})$ from $\mt{r}$ to $\mt{tail}(\mt{a}_k)$ and a unique path $(\mt{a}_{l+1}, \dotsc, \mt{a}_n)$ from
	$\mt{head}(\mt{a}_l)$ to $\mt{t}$.

	For the forward direction, suppose that the solution encoded by $\mt{P}$ violates $\vc{\alpha}^\top \vc{x} \leq \beta$, that is, $\sum_{i=1}^n \mt{l}(\mt{a}_i)\alpha_i > \beta$.
	Consider the infeasibility condition for $\tilde{\mt{P}}$ given in Proposition~\ref{prop:infeasible}.
	Using the uniqueness of the prefix and suffix paths, we obtain
	\[
	r^*(\mt{tail}(\mt{a}_k)) + t^*(\mt{head}(\mt{a}_l)) + \sum_{i=k}^l \mt{l}(\mt{a}_i)\alpha_i = \sum_{i=1}^{k-1} \mt{l}(\mt{a}_i)\alpha_i + \sum_{i=l+1}^n \mt{l}(\mt{a}_i)\alpha_i
	+ \sum_{i=k}^l \mt{l}(\mt{a}_i)\alpha_i > \beta.
	\]
	Hence, by Proposition~\ref{prop:infeasible}, the partial path $\tilde{\mt{P}}$ is infeasible with respect to $\vc{\alpha}^\top \vc{x} \leq \beta$.

	For the reverse direction, suppose that $\tilde{\mt{P}}$ is infeasible with respect to $\vc{\alpha}^\top \vc{x} \leq \beta$.
	By Proposition~\ref{prop:refinement-filtering}, every \rt path of $\mt{D}$ containing $\tilde{\mt{P}}$ as a subpath is separated during refinement.
	Since $\mt{P}$ contains $\tilde{\mt{P}}$ as a subpath, it follows that the solution encoded by $\mt{P}$ violates $\vc{\alpha}^\top \vc{x} \leq \beta$.
\end{proof}

\begin{proof}[Proof of Proposition~\ref{ref:BB}.]
	Let $\bar{\mt{P}} = (\bar{\mt{a}}_1, \dotsc, \bar{\mt{a}}_n)$ be an \rt path of $\mt{D}_v$ encoding a solution $\bar{\vc{x}}$.

	For the forward direction, we show that if $\vc{\alpha}^\top \bar{\vc{x}} \leq \beta$, then $\bar{\vc{x}}$ is encoded by an \rt path of $\widehat{\mt{D}}_v$.
	Since $\bar{\mt{P}}$ is a feasible path of $\mt{D}_v$, it does not contain any subpath that is infeasible with respect to $\vc{\alpha}^\top \vc{x} \leq \beta$ by definition of infeasible partial paths.
	Consequently, no subpath of $\bar{\mt{P}}$ is separated during the partial-path filtering process.
	By Proposition~\ref{prop:separation}, each separation preserves every solution whose encoding path does not contain the separated partial path. Therefore, $\bar{\vc{x}}$ is still encoded by an \rt path of $\widehat{\mt{D}}_v$.

	For the reverse direction, we show that if $\vc{\alpha}^\top \bar{\vc{x}} > \beta$, then $\bar{\mt{P}}$ is not a path of $\widehat{\mt{D}}_v$.
	Let $\tilde{\mt{P}} = (\bar{\mt{a}}_{k}, \dotsc, \bar{\mt{a}}_n)$ be a partial path of length $n-k+1$ that forms a subpath of $\bar{\mt{P}}$.
	Since the classical cutset of $\mt{D}_v$ lies at layer $k$, none of the nodes traversed by the partial path $(\bar{\mt{a}}_1, \dotsc, \bar{\mt{a}}_{k-1})$, including $\mt{head}(\bar{\mt{a}}_{k-1})$,
	can be multi-parent nodes.
    There are also no multi-child nodes between $\mt{head}(\bar{\mt{a}}_n)$ and the terminal node $\mt{t}$ as $\mt{head}(\bar{\mt{a}}_n) = \mt{t}$.
	Therefore, $\tilde{\mt{P}}$ strictly contains all multi-parent and multi-child nodes, if any, traversed by $\bar{\mt{P}}$.
	Since $\vc{\alpha}^\top \bar{\vc{x}} > \beta$, Proposition~\ref{prop:merged-nodes} implies that $\tilde{\mt{P}}$ is infeasible with respect to $\vc{\alpha}^\top \vc{x} \leq \beta$ and therefore must be separated through partial-path filtering.
	As a result, $\bar{\mt{P}}$ can no longer exist in the filtered DD $\widehat{\mt{D}}_v$, and hence is not a path of $\widehat{\mt{D}}_v$.

    Finally, it follows from the DD-based \BB procedure that, as the search progresses, the DD associated with a node $v$ eventually becomes exact, i.e., $\Sol(\mt{D}_v) = \mc{C}_v$. Thus, $\Sol(\widehat{\mt{D}}_v) = \Sol(\mt{D}_v) \cap \{\vc{x} \in \Re^n : \vc{\alpha}^\top \vc{x} \leq \beta\} = \mc{C}_v \cap \{\vc{x} \in \Re^n : \vc{\alpha}^\top \vc{x} \leq \beta\} = \mc{S}_v$.
\end{proof}

\begin{proof}[Proof of Proposition~\ref{prop:dp_validity}.]
We first show that $\mc{S}_v\subseteq\Sol(\mt{D}_v)$, whether or not $\mt{D}_v$ has been filtered. In particular, if $\mt{D}_v$ is not filtered, then $\mc{S}_v \subseteq \mc{C}_v  \subseteq\Sol(\mt{D}_v)$ because of \eqref{eq:dd_node_core} and the fact that $\mt{D}_v$ is a relaxed DD associated with the restricted combinatorial set $\mc{C}_v$ at node $v$. If $\mt{D}_v$ has been filtered, let $\mt{D}_v^0$ be the initial relaxed DD before applying partial-path filtering to it. Define $\mc{P} = \{\vc{x} \in \Re^n | A\vc{x} \leq \vc{b}\}$. We can write
\[ \mc{S}_v = \mc{C}_v \cap \mc{P} \subseteq\Sol(\mt{D}_v^0) \cap \mc{P} \subseteq \Sol(\mt{D}_v) \subseteq \Sol(\mt{D}_v^0), \]
where the first equality follows from \eqref{eq:dd_node_core}, the first inclusion holds as $\mt{D}_v^0$ is a relaxed DD associated with the restricted combinatorial set $\mc{C}_v$ at node $v$, the second inclusion is implied by Proposition~\ref{prop:refinement-filtering} as partial-path filtering with respect to $A\vc{x}\le\vc{b}$ removes only solutions of $\mt{D}_v^0$ that violate a side constraint.
Each $\vc{x}\in\mc{S}_v$ is therefore encoded by an \rt path of $\mt{D}_v$, whose weight is $\sum_{j\in N}c_jx_j=\vc{c}^\top\vc{x}$. Hence $z^\star_v\le z^*$; this also holds when $\mc{S}_v=\emptyset$, since then $z^\star_v=-\infty$. Because $\mt{D}_v$ is acyclic with $n$ arc layers, at most $\omega$ nodes per layer, and out-degree at most $\tau$, one pass over its layers computes a longest \rt path in $\mathcal{O}(n\omega\tau)$ time. Finally, if $z^*\le\underline{z}$, then no solution of the node subproblem is better than the incumbent. Therefore, node $v$ can be pruned. If $\vc{x}^{\mt{P}^*}\in\mc{S}_v$, then $z^*=\vc{c}^\top\vc{x}^{\mt{P}^*}\le z^\star_v\le z^*$. Thus, $\vc{x}^{\mt{P}^*}$ is optimal for the node subproblem. Hence the incumbent can be updated to $\max\{\underline{z},z^*\}$, and node $v$ can be pruned.

If the arc weights depend on the states of tail nodes, as in
Appendix~\ref{app:family_theory_connection}, the length $z^*$ may exceed $\vc{c}^\top\vc{x}^{\mt{P}^*}$ in a relaxed DD. In that case, part~(iv) remains valid if the incumbent is updated to $\max\{\underline{z},\vc{c}^\top\vc{x}^{\mt{P}^*}\}$ and node $v$ is pruned only when
$\vc{c}^\top\vc{x}^{\mt{P}^*}=z^*$. Under this equality, the argument above applies unchanged.
\end{proof}

\begin{proof}[Proof of Lemma~\ref{lem:infeasible}.]
Assume that $\Sol(\mt{D}_v)\cap\mc{Q}=\emptyset$. Define $\mc{P} = \{\vc{x} \in \Re^n | A\vc{x} \leq \vc{b}\}$. There are two cases based on whether $\Sol(\mt{D}_v)\cap \mc{P} = \emptyset$. For the positive answer, we have $\mc{S}_v \subseteq \Sol(\mt{D}_v)\cap \mc{P} = \emptyset$, where the inclusion follows from an argument similar to that in the proof of Proposition~\ref{prop:dp_validity}. Thus, $v$ can be pruned by infeasibility.
For the negative answer, consider two subcases.
If $\mc{S}_v = \emptyset$, then $v$ is pruned by infeasibility.
Otherwise, consider $\bar{\vc{x}} \in \mc{S}_v$, which implies that $\bar{\vc{x}} \in \Sol(\mt{D}_v)\cap \mc{P}$ as shown in the proof of Proposition~\ref{prop:dp_validity}. Because $\mc{Q} =  \mc{P} \cap \{\vc{x} \in \Re^n | \vc{c}^\top\vc{x} \geq \underline{z} \}$, we must have $\vc{c}^\top\bar{\vc{x}} < \underline{z}$. Thus no solution of the node subproblem is better than the current incumbent, and node $v$ can be pruned by bound.
\end{proof}

\begin{proof}[Proof of Lemma~\ref{lem:sufficient_pruning}.]
Since $\Sol(\mt{D}_v)\subseteq\text{conv}\bigl(\Sol(\mt{D}_v)\bigr)$, the assumption implies $\Sol(\mt{D}_v)\cap\mc{Q}=\emptyset$, and the result follows from Lemma~\ref{lem:infeasible}.
\end{proof}

\begin{proof}[Proof of Proposition~\ref{prop:aggregation}.]
Define the affine map $\vc{g}:\Re^n\to\Re^{m+1}$ by $\vc{g}(\vc{x})=(A\vc{x}-\vc{b},\,\underline{z}-\vc{c}^\top\vc{x})$. Then $\mc{Q}=\{\vc{x}\in\Re^n:\vc{g}(\vc{x})\le\vc{0}\}$ by \eqref{eq:Q}, and for $\vc{y}=(\vc{\gamma},\eta)\in\Re^m_+\times\Re_+$ and $\vc{x}\in\Re^n$,
\[
\vc{y}^\top\vc{g}(\vc{x})=(\vc{\gamma}^\top A-\eta\vc{c}^\top)\vc{x}-(\vc{\gamma}^\top\vc{b}-\eta\underline{z}).
\]
Thus the inequality in the statement is $\vc{y}^\top\vc{g}(\vc{x})>0$. Every arc of $\mt{A}_j$ has a label in $\operatorname{dom}(x_j)$, so $\Sol(\mt{D}_v)\subseteq\operatorname{dom}(x_1)\times\cdots\times\operatorname{dom}(x_n)$, which is a finite set. $\Sol(\mt{D}_v)$ is nonempty by the assumption in Section~\ref{sec:certificates}. Write $\Sol(\mt{D}_v)=\{\vc{x}^1,\ldots,\vc{x}^p\}$ and define
\[
\mc{M}=\Bigl\{\vc{\mu}\in\Re^p_+:\ \sum_{i=1}^p\mu_i=1,\ \sum_{i=1}^p\mu_i\vc{g}(\vc{x}^i)\le\vc{0}\Bigr\}.
\]
We can write
\begin{align*}
\operatorname{conv}\bigl(\Sol(\mt{D}_v)\bigr)\cap\mc{Q}
&=\Bigl\{\textstyle\sum_{i=1}^p\mu_i\vc{x}^i:\ \vc{\mu}\in\Re^p_+,\ \sum_{i=1}^p\mu_i=1,\ \vc{g}\bigl(\sum_{i=1}^p\mu_i\vc{x}^i\bigr)\le\vc{0}\Bigr\}\\
&=\Bigl\{\textstyle\sum_{i=1}^p\mu_i\vc{x}^i:\ \vc{\mu}\in\mc{M}\Bigr\},
\end{align*}
where the first equality follows from the definition of the convex hull and $\mc{Q}=\{\vc{x}\in\Re^n:\vc{g}(\vc{x})\le\vc{0}\}$, and the second holds because $\vc{g}(\sum_{i=1}^p\mu_i\vc{x}^i)=\sum_{i=1}^p\mu_i\vc{g}(\vc{x}^i)$ for an affine $\vc{g}$ and $\sum_{i=1}^p\mu_i=1$. Hence $\operatorname{conv}(\Sol(\mt{D}_v))\cap\mc{Q}=\emptyset$ if and only if $\mc{M}=\emptyset$.

Given that $\operatorname{conv}(\Sol(\mt{D}_v))\cap\mc{Q}=\emptyset$, we show that a vector $(\vc{\gamma},\eta)$ as in the statement exists. Since $\mc{M}=\emptyset$, Farkas' lemma gives multipliers $\vc{y}\in\Re^{m+1}_+$ and $t\in\Re$ for the inequality and the equality in the definition of $\mc{M}$, respectively, such that $\vc{y}^\top\vc{g}(\vc{x}^i)+t\ge0$ for $i=1,\ldots,p$ and $t<0$. Hence $\vc{y}^\top\vc{g}(\vc{x}^i)\ge-t>0$ for $i=1,\ldots,p$, and $(\vc{\gamma},\eta)=\vc{y}$ satisfies the condition in the statement.

Conversely, suppose that $\vc{y}=(\vc{\gamma},\eta)\in\Re^m_+\times\Re_+$ satisfies $\vc{y}^\top\vc{g}(\vc{x}^i)>0$ for $i=1,\ldots,p$. Every $\vc{\mu}\in\Re^p_+$ with $\sum_{i=1}^p\mu_i=1$ satisfies
\[
\vc{y}^\top\Bigl(\sum_{i=1}^p\mu_i\vc{g}(\vc{x}^i)\Bigr)=\sum_{i=1}^p\mu_i\,\vc{y}^\top\vc{g}(\vc{x}^i)\ge\min_{1\le i\le p}\vc{y}^\top\vc{g}(\vc{x}^i)>0.
\]
If such a $\vc{\mu}$ belonged to $\mc{M}$, then $\vc{y}\ge\vc{0}$ and $\sum_{i=1}^p\mu_i\vc{g}(\vc{x}^i)\le\vc{0}$ would make the left-hand side of the above relation nonpositive. Thus $\mc{M}=\emptyset$, and $\operatorname{conv}(\Sol(\mt{D}_v))\cap\mc{Q}=\emptyset$.

Without an incumbent, $\mc{Q}=\{\vc{x}\in\Re^n:A\vc{x}-\vc{b}\le\vc{0}\}$, and the same argument with $\vc{g}(\vc{x})=A\vc{x}-\vc{b}$ and $\vc{y}=\vc{\gamma}\in\Re^m_+$ proves the statement with $\eta=0$.
\end{proof}

\begin{proof}[Proof of Theorem~\ref{thm:bilevel}.]
With an incumbent, write $\vc{y}=(\vc{\gamma},\eta)$, $Y=[0,1]^{m+1}$, and $\vc{g}(\vc{x})=(A\vc{x}-\vc{b},\,\underline{z}-\vc{c}^\top\vc{x})$ as in the proof of Proposition~\ref{prop:aggregation}. For every $\vc{x}\in\Re^n$,
\[
\eta\underline{z}-\vc{\gamma}^\top\vc{b}+(\vc{\gamma}^\top A-\eta\vc{c}^\top)\vc{x}
=\vc{\gamma}^\top(A\vc{x}-\vc{b})+\eta(\underline{z}-\vc{c}^\top\vc{x})
=\vc{y}^\top\vc{g}(\vc{x}).
\]
Since $\eta\underline{z}-\vc{\gamma}^\top\vc{b}$ does not depend on $\vc{x}$, the objective of the outer maximization in \eqref{eq:bilevel} is $f(\vc{y})=\min_{\vc{x}\in\Sol(\mt{D}_v)}\vc{y}^\top\vc{g}(\vc{x})$,
so that $z^B=\max_{\vc{y}\in Y}f(\vc{y})$.
The set $\Sol(\mt{D}_v)$ is finite, as shown in the proof of Proposition~\ref{prop:aggregation}, and nonempty by the assumption in Section~\ref{sec:certificates}. Thus $f$ is the minimum of the finitely many linear functions $\vc{y}\mapsto\vc{y}^\top\vc{g}(\vc{x})$, $\vc{x}\in\Sol(\mt{D}_v)$, and is therefore continuous and concave. This proves (iii). Since $Y$ is compact, the maximum $z^B$ is attained, and $z^B\ge f(\vc{0})=0$ because $\vc{0}\in Y$. This proves (i).

For (ii), let $\vc{y}\in\Re^{m+1}_+$. Since the minimum defining $f(\vc{y})$ is attained at some $\vc{x}\in\Sol(\mt{D}_v)$,
$\vc{y}^\top\vc{g}(\vc{x})>0$ for all $\vc{x}\in\Sol(\mt{D}_v)$
if and only if $f(\vc{y})>0$, and by the proof of Proposition~\ref{prop:aggregation}, the first condition is the condition in Proposition~\ref{prop:aggregation} for $(\vc{\gamma},\eta)=\vc{y}$. Given that $z^B>0$, let $\vc{y}^\ast\in Y$ attain $z^B$. Then $\vc{y}^\ast\in\Re^{m+1}_+$ and $f(\vc{y}^\ast)=z^B>0$, so $\vc{y}^\ast$ satisfies the condition. Conversely, suppose that some $\vc{y}\in\Re^{m+1}_+$ satisfies the condition, that is, $f(\vc{y})>0$. Since $f(\vc{0})=0$, we have $\vc{y}\neq\vc{0}$, so $t=\max_{1\le i\le m+1}y_i>0$ and $\vc{y}/t\in Y$. Because $f(\lambda\vc{y})=\lambda f(\vc{y})$ for every $\lambda>0$,
\[
z^B\ge f(\vc{y}/t)=f(\vc{y})/t>0.
\]

To prove (iv), let $\bar{\vc{y}}\in\Re^{m+1}$, and let $\vc{x}^\ast\in\Sol(\mt{D}_v)$ attain $f(\bar{\vc{y}})=\bar{\vc{y}}^\top\vc{g}(\vc{x}^\ast)$. For every $\vc{y}\in\Re^{m+1}$,
\[
f(\vc{y})\le\vc{y}^\top\vc{g}(\vc{x}^\ast)
=\bar{\vc{y}}^\top\vc{g}(\vc{x}^\ast)+(\vc{y}-\bar{\vc{y}})^\top\vc{g}(\vc{x}^\ast)
=f(\bar{\vc{y}})+(\vc{y}-\bar{\vc{y}})^\top\vc{g}(\vc{x}^\ast),
\]
where the inequality holds as $\vc{x}^\ast\in\Sol(\mt{D}_v)$. This is the subgradient inequality of the concave function $f$ at $\bar{\vc{y}}$, so $\vc{g}(\vc{x}^\ast)=(A\vc{x}^\ast-\vc{b},\,\underline{z}-\vc{c}^\top\vc{x}^\ast)$ is a subgradient of $f$ at $\bar{\vc{y}}$.

Without an incumbent, fix $\eta=0$ and apply the same argument with $\vc{y}=\vc{\gamma}$, $Y=[0,1]^m$, and $\vc{g}(\vc{x})=A\vc{x}-\vc{b}$.
\end{proof}

\begin{proof}[Proof of Proposition~\ref{prop:certificate_search}.]
Write $\vc{y}=(\vc{\gamma},\eta)$, $\vc{y}^k=(\vc{\gamma}^k,\eta^k)$, $Y=[0,1]^{m+1}$, and $\vc{g}(\vc{x})=(A\vc{x}-\vc{b},\,\underline{z}-\vc{c}^\top\vc{x})$. By the proof of Theorem~\ref{thm:bilevel}, $z^B=\max_{\vc{y}\in Y}f(\vc{y})$ with $f(\vc{y})=\min_{\vc{x}\in\Sol(\mt{D}_v)}\vc{y}^\top\vc{g}(\vc{x})$, and this maximum is attained at some $\vc{y}^\ast\in Y$.

We first show that $z^k=f(\vc{y}^k)$ and $\vc{y}^k\in Y$ in every iteration $k$ that is executed. For an \rt path $\mt{P}=(\mt{a}_1,\ldots,\mt{a}_n)$ of $\mt{D}_v$, the weights in line~2 of Algorithm~\ref{alg:certificate_search} satisfy
\[
 \sum_{j\in N}\mt{w}^k(\mt{a}_j)
 =\sum_{j\in N}\bigl((A^\top\vc{\gamma}^k)_j-\eta^kc_j\bigr)x_j^{\mt{P}}
 =(\vc{\gamma}^{k\top}A-\eta^k\vc{c}^\top)\vc{x}^{\mt{P}},
\]
since $x_j^{\mt{P}}=\mt{l}(\mt{a}_j)$. Since $\Sol(\mt{D}_v)$ is the set of vectors $\vc{x}^{\mt{P}}$ over the \rt paths $\mt{P}$ of $\mt{D}_v$, the vector $\vc{x}^k$ of line~3 satisfies $(\vc{\gamma}^{k\top}A-\eta^k\vc{c}^\top)\vc{x}^k=\min_{\vc{x}\in\Sol(\mt{D}_v)}(\vc{\gamma}^{k\top}A-\eta^k\vc{c}^\top)\vc{x}$. Adding $\eta^k\underline{z}-\vc{\gamma}^{k\top}\vc{b}$ to both sides, line~4 and the identity in the proof of Theorem~\ref{thm:bilevel} give $z^k=\vc{y}^{k\top}\vc{g}(\vc{x}^k)=f(\vc{y}^k)$. Moreover, $\vc{y}^0\in Y$ by the input of Algorithm~\ref{alg:certificate_search}, and line~7 projects onto $Y$, so $\vc{y}^k\in Y$ for every $k$.

\emph{Part (i).} Suppose that the algorithm returns ``prune'' in iteration $k$, that is, $z^k>0$ in line~5. Then
\[
z^B=\max_{\vc{y}\in Y}f(\vc{y})\ge f(\vc{y}^k)=z^k>0,
\]
where the inequality holds as $\vc{y}^k\in Y$. By Theorem~\ref{thm:bilevel}(ii), the condition in Proposition~\ref{prop:aggregation} holds, and Proposition~\ref{prop:aggregation} gives $\operatorname{conv}(\Sol(\mt{D}_v))\cap\mc{Q}=\emptyset$. Hence node $v$ can be pruned by Lemma~\ref{lem:sufficient_pruning}.

\emph{Part (ii).} If $z^B=0$, then $z^k=f(\vc{y}^k)\le z^B=0$ in every iteration $k$, so the test in line~5 never succeeds and the algorithm returns ``inconclusive'' for every budget $M$.

Now let $z^B>0$, and let $K\ge1$ be such that iterations $0,\ldots,K-1$ are executed without pruning. Set $\vc{g}^k=\vc{g}(\vc{x}^k)$ and $\bar{g}=\max_{\vc{x}\in\Sol(\mt{D}_v)}\|\vc{g}(\vc{x})\|_2$. For $k=0,\ldots,K-1$,
\begin{align*}
 \|\vc{y}^{k+1}-\vc{y}^\ast\|_2^2
 &\le \|\vc{y}^k+s_k\vc{g}^k-\vc{y}^\ast\|_2^2\\
 &=\|\vc{y}^k-\vc{y}^\ast\|_2^2
   +2s_k(\vc{y}^k-\vc{y}^\ast)^\top\vc{g}^k+s_k^2\|\vc{g}^k\|_2^2\\
 &\le\|\vc{y}^k-\vc{y}^\ast\|_2^2-2s_k\bigl(z^B-f(\vc{y}^k)\bigr)+s_k^2\bar{g}^2,
\end{align*}
where the first inequality holds as $\vc{y}^{k+1}$ is the projection of $\vc{y}^k+s_k\vc{g}^k$ onto the convex set $Y$ by line~7, $\vc{y}^\ast\in Y$, and this projection is nonexpansive. The last inequality follows from $\|\vc{g}^k\|_2\le\bar{g}$ and from $z^B=f(\vc{y}^\ast)\le f(\vc{y}^k)+(\vc{y}^\ast-\vc{y}^k)^\top\vc{g}^k$, which holds because $\vc{g}^k$ is a subgradient of $f$ at $\vc{y}^k$ by Theorem~\ref{thm:bilevel}(iv). We sum these inequalities over $k=0,\ldots,K-1$ and use $\|\vc{y}^K-\vc{y}^\ast\|_2^2\ge0$, $\|\vc{y}^0-\vc{y}^\ast\|_2^2\le m+1$ for $\vc{y}^0,\vc{y}^\ast\in Y$, and $f(\vc{y}^k)\le\max_{0\le k'<K}f(\vc{y}^{k'})$. This gives
\[
0\le m+1-2\Bigl(\sum_{k=0}^{K-1}s_k\Bigr)\Bigl(z^B-\max_{0\le k<K}f(\vc{y}^k)\Bigr)+\bar{g}^2\sum_{k=0}^{K-1}s_k^2,
\]
which rearranges to
\begin{equation}\label{eq:certificate_search_rate}
 z^B-\max_{0\le k<K}f(\vc{y}^k)
 \le \frac{m+1+\bar{g}^2\sum_{k=0}^{K-1}s_k^2}{2\sum_{k=0}^{K-1}s_k}.
\end{equation}
Let $R_K$ denote the right-hand side of \eqref{eq:certificate_search_rate}. For the fixed step sequence in (ii), $\sum_{k=0}^\infty s_k^2<\infty$ and $\sum_{k=0}^\infty s_k=\infty$ give
\[
R_K\le\frac{m+1+\bar{g}^2\sum_{k=0}^{\infty}s_k^2}{2\sum_{k=0}^{K-1}s_k}\longrightarrow0\qquad\text{as }K\to\infty.
\]
Choose a finite $\bar{k}\ge1$ with $R_{\bar{k}}<z^B$. Since $R_{\bar{k}}$ depends only on $m$, $\bar{g}$, and $s_0,\ldots,s_{\bar{k}-1}$, the index $\bar{k}$ does not depend on $M$. Suppose that $M\ge\bar{k}$ and that iterations $0,\ldots,\bar{k}-1$ are executed without pruning. Then \eqref{eq:certificate_search_rate} with $K=\bar{k}$ gives
\[
\max_{0\le k<\bar{k}}z^k=\max_{0\le k<\bar{k}}f(\vc{y}^k)\ge z^B-R_{\bar{k}}>0,
\]
so $z^k>0$ for some $k<\bar{k}$, and the algorithm returns ``prune'' in iteration $k$, a contradiction. This proves (ii).

For a fixed budget $M$ and $z^B>0$, we have $\bar{g}>0$, since $\bar{g}=0$ would give $\vc{g}(\vc{x})=\vc{0}$ for all $\vc{x}\in\Sol(\mt{D}_v)$ and hence $z^B=0$. The constant steps $s_k=\sqrt{m+1}/(\bar{g}\sqrt M)$, $k=0,\ldots,M-1$, give $\sum_{k=0}^{M-1}s_k^2=(m+1)/\bar{g}^2$ and $\sum_{k=0}^{M-1}s_k=\sqrt{(m+1)M}/\bar{g}$, so $R_M=\bar{g}\sqrt{m+1}/\sqrt M$. Thus $M>(m+1)\bar{g}^2/(z^B)^2$ implies $R_M<z^B$, and the argument above with $K=M$ shows that the algorithm returns ``prune'' within $M$ iterations.

\emph{Part (iii).} In one iteration, forming $A^\top\vc{\gamma}^k-\eta^k\vc{c}$ costs $\mathcal{O}((m+1)n)$, and assigning the arc weights in line~2 costs $\mathcal{O}(|\mt{A}|)$. Line~3 uses the layered pass of Proposition~\ref{prop:dp_validity}(i) with negated weights, which costs $\mathcal{O}(n\omega\tau)$, and reads the $n$ labels of the path. Line~4 evaluates $A\vc{x}^k$ and $\vc{c}^\top\vc{x}^k$ in $\mathcal{O}((m+1)n)$. Line~7 forms the subgradient from these products and projects its $m+1$ coordinates onto $[0,1]$ in $\mathcal{O}(m+1)$. Since every arc of $\mt{A}_j$ leaves one of the at most $\omega$ DD nodes of $\mt{U}_j$, we have $|\mt{A}|\le n\omega\tau$. Moreover, $n\le n\omega\tau$ because $\omega\ge1$ and $\tau\ge1$ on a DD with an \rt path. Summing gives $\mathcal{O}(n\omega\tau+(m+1)n)$ per iteration and $\mathcal{O}\bigl(M(n\omega\tau+(m+1)n)\bigr)$ for at most $M$ iterations.

Without an incumbent, fix $\eta^k=0$ and use $Y=[0,1]^m$ and $\vc{g}(\vc{x})=A\vc{x}-\vc{b}$. The same argument applies with $\|\vc{y}^0-\vc{y}^\ast\|_2^2\le m$ in place of $m+1$ in \eqref{eq:certificate_search_rate}, and with the same running time.
\end{proof}

\begin{proof}[Proof of Proposition~\ref{prop:convhull}.]
Let $\mc{Y}_v$ be the set of $\vc{y}\in\Re^{|\mt{A}|}_+$ satisfying \eqref{eq:flow_balance}, and define the linear map $\pi:\Re^{|\mt{A}|}\to\Re^n$ by $\pi(\vc{y})_j=\sum_{\mt{a}\in\mt{A}_j}\mt{l}(\mt{a})\,y_{\mt{a}}$ for $j\in N$. \citet{davarnia2020outer} show that the projection onto the $\vc{x}$-space of the system formed by \eqref{eq:flow_balance}, $\vc{y}\ge\vc{0}$, and $x_j=\pi(\vc{y})_j$ for $j\in N$ is $\operatorname{conv}(\Sol(\mt{D}_v))$, that is, $\pi(\mc{Y}_v)=\operatorname{conv}(\Sol(\mt{D}_v))$. Substituting $\vc{x}=\pi(\vc{y})$ into the two constraints of \eqref{eq:Q} yields \eqref{eq:flow_link} and \eqref{eq:flow_incumbent}, where the cutoff is omitted from both when there is no incumbent. Hence $\mc{F}_v=\{\vc{y}\in\mc{Y}_v:\pi(\vc{y})\in\mc{Q}\}$, and
\[
\pi(\mc{F}_v)=\pi(\mc{Y}_v)\cap\mc{Q}=\operatorname{conv}\bigl(\Sol(\mt{D}_v)\bigr)\cap\mc{Q}.
\]
Part (i) follows, since $\pi(\mc{F}_v)$ is empty if and only if $\mc{F}_v$ is empty.

For part (ii), let $\mc{F}_v\neq\emptyset$. The objective defining $\tilde z$ is $\vc{c}^\top\pi(\vc{y})$, so the identity above gives $\tilde z=\max\{\vc{c}^\top\vc{x}:\vc{x}\in\operatorname{conv}(\Sol(\mt{D}_v))\cap\mc{Q}\}$. This maximum is attained because $\Sol(\mt{D}_v)$ is finite, and $\tilde z\ge\underline z$ by \eqref{eq:flow_incumbent}. It follows from the proof of Proposition~\ref{prop:dp_validity} that every $\vc{x}\in\mc{S}_v$ lies in $\Sol(\mt{D}_v)$, and it satisfies $A\vc{x}\le\vc{b}$ by \eqref{eq:dd_node_core}. If, in addition, $\vc{c}^\top\vc{x}\ge\underline z$, then $\vc{x}\in\operatorname{conv}(\Sol(\mt{D}_v))\cap\mc{Q}$, so $\vc{c}^\top\vc{x}\le\tilde z$. Otherwise, $\vc{c}^\top\vc{x}<\underline z\le\tilde z$. Hence $z_v^\star\le\tilde z$, which also holds when $\mc{S}_v=\emptyset$, since then $z_v^\star=-\infty$.

For the last claim, recall that $\mt{D}_v$ is acyclic and that $\mt{r}$ and $\mt{t}$ are its only DD nodes with nonzero supply. The flow decomposition theorem \citep[Theorem~3.5]{ahuja1993network} therefore writes every $\vc{y}\in\mc{Y}_v$ as
\[
\vc{y}=\sum_{i=1}^K\mu_i\vc{\chi}^{\mt{P}_i},\qquad \mu_i>0,\quad \sum_{i=1}^K\mu_i=1,
\]
where $\mt{P}_1,\ldots,\mt{P}_K$ are \rt paths of $\mt{D}_v$ and $\vc{\chi}^{\mt{P}}\in\{0,1\}^{|\mt{A}|}$ is the arc-incidence vector of a path $\mt{P}$. In particular, every arc of every $\mt{P}_i$ carries positive flow. Now let $\mt{D}_v$ be exact, and let $\tilde{\vc{y}}$ be positive on exactly one arc of each $\mt{A}_j$, $j\in N$. All paths in the decomposition of $\tilde{\vc{y}}$ then consist of these $n$ arcs, so they coincide with a single \rt path $\mt{P}$, and $\tilde{\vc{y}}=\vc{\chi}^{\mt{P}}$. Since $\mt{P}$ uses exactly one arc of each $\mt{A}_j$, $\pi(\tilde{\vc{y}})=\vc{x}^{\mt{P}}$. As $\mt{D}_v$ is exact, $\vc{x}^{\mt{P}}\in\Sol(\mt{D}_v)\mathrel{\subseteq}\mc{C}_v$ (Section~\ref{subsec:dd_preliminaries}). Since $\tilde{\vc{y}}\in\mc{F}_v$, we have $\vc{x}^{\mt{P}}=\pi(\tilde{\vc{y}})\in\mc{Q}$, so $A\vc{x}^{\mt{P}}\le\vc{b}$ and $\vc{x}^{\mt{P}}\in\mc{S}_v$ by \eqref{eq:dd_node_core}. Therefore, we obtain
\[
\tilde z=\vc{c}^\top\vc{x}^{\mt{P}}\le z_v^\star\le\tilde z,
\]
and $\vc{x}^{\mt{P}}$ is a feasible solution of the node subproblem with value $\tilde z$.
\end{proof}

\begin{proof}[Proof of Lemma~\ref{lem:cutset_branching}.]
Define $\mc{P}=\{\vc{x}\in\Re^n:A\vc{x}\le\vc{b}\}$ for the side constraints of~\eqref{eq:main_problem}. A valid cut at a node does not change the feasible set of that node (Section~\ref{subsec:cuts}), so \eqref{eq:dd_node_core} gives $\mc{S}_u=\mc{C}_u\cap\mc{P}$ for every node $u$ of the \BB tree. Let $\mt{r}$ be the root of $\mt{D}_v$, let $\bar{\mt{r}}$ be the root of $\mt{D}_v^c$ and $\lambda$ its layer, and let $\lambda_k$ be the layer of $\mt{u}_k\in\Gamma_v$, so that $\lambda<\lambda_k$ by Definition~\ref{def:exact_cutset_branching}. It follows from the discussion in Section~\ref{subsec:ddbb} and Definition~\ref{def:exact_cutset_branching} that $\vc{x}\in\mc{C}_{v_k}$ if and only if $\vc{x}\in\mc{C}$ and some path $(\mt{a}_1,\ldots,\mt{a}_{\lambda_k-1})$ of $\mt{D}_v$ from $\mt{r}$ to $\mt{u}_k$ satisfies $x_j=\mt{l}(\mt{a}_j)$ for $j<\lambda_k$.

For part (i), we first show that $\mc{S}_{v_k}\subseteq\mc{S}_v$ for every $k$. Let $\mt{D}_v^0$ be the concatenation of $\mt{D}_v^p$ above $\mt{D}_v^c$ before partial-path filtering. Every path of $\mt{D}_v^p$ ends at $\bar{\mt{r}}$, the root of $\mt{D}_v^c$, so $\bar{\mt{r}}$ is the only DD node of layer $\lambda$ of $\mt{D}_v^0$. According to Algorithm~\ref{alg:filtering}, $\mt{D}_v$ arises from $\mt{D}_v^0$ by finitely many applications of Algorithm~\ref{alg:separation}. In an application to a partial path $(\mt{a}_{k'},\ldots,\mt{a}_{l'})$, map each new DD node $\tilde{\mt{u}}_i\in\mt{U}_i$ to $\mt{tail}(\mt{a}_i)$, $i=k'+1,\ldots,l'$, and every other DD node to itself. The arc added in line~4 from $\tilde{\mt{u}}_{i-1}$ to $\tilde{\mt{u}}_i$ then has the label of $\mt{a}_{i-1}$, which runs from the image $\mt{tail}(\mt{a}_{i-1})$ of $\tilde{\mt{u}}_{i-1}$ to the image $\mt{tail}(\mt{a}_i)$ of $\tilde{\mt{u}}_i$. The arc added in line~6 from $\tilde{\mt{u}}_i$ to $\mt{head}(\bar{\mt{a}})$ has the label of $\bar{\mt{a}}$, which runs from the image $\mt{tail}(\mt{a}_i)$ of $\tilde{\mt{u}}_i$ to $\mt{head}(\bar{\mt{a}})$. Every other arc is an arc of the input DD. Composing these maps gives a map $\phi$ from the DD nodes of $\mt{D}_v$ to those of $\mt{D}_v^0$ with $\phi(\mt{r})=\mt{r}$, with $\phi(\mt{u})$ in the layer of $\mt{u}$, and such that for each arc of $\mt{D}_v$ from $\mt{u}$ to $\mt{u}'$, some arc of $\mt{D}_v^0$ from $\phi(\mt{u})$ to $\phi(\mt{u}')$ has the same label.

Consider $\bar{\vc{x}}\in\mc{S}_{v_k}$, which implies that $\bar{\vc{x}}\in\mc{C}\cap\mc{P}$ and that some path $(\mt{a}_1,\ldots,\mt{a}_{\lambda_k-1})$ of $\mt{D}_v$ from $\mt{r}$ to $\mt{u}_k$ satisfies $\bar{x}_j=\mt{l}(\mt{a}_j)$ for $j<\lambda_k$. Applying $\phi$ arc by arc gives a path $(\mt{a}'_1,\ldots,\mt{a}'_{\lambda_k-1})$ of $\mt{D}_v^0$ from $\mt{r}$ with $\mt{l}(\mt{a}'_j)=\bar{x}_j$ for $j<\lambda_k$. Since $\lambda<\lambda_k$, this path passes through $\bar{\mt{r}}$, the only DD node of layer $\lambda$. Its part $(\mt{a}'_1,\ldots,\mt{a}'_{\lambda-1})$ from $\mt{r}$ to $\bar{\mt{r}}$, which is empty if $\lambda=1$, is therefore a path of $\mt{D}_v^p$ whose labels agree with $\bar{\vc{x}}$. By Section~\ref{subsec:ddbb}, $\bar{\vc{x}}\in\mc{C}_v$, and therefore $\bar{\vc{x}}\in\mc{C}_v\cap\mc{P}=\mc{S}_v$.

Conversely, consider $\bar{\vc{x}}\in\mc{S}_v$. It follows from the proof of Proposition~\ref{prop:dp_validity} that $\bar{\vc{x}}\in\Sol(\mt{D}_v)$, so some \rt path $(\mt{a}_1,\ldots,\mt{a}_n)$ of $\mt{D}_v$ encodes $\bar{\vc{x}}$. Since $\Gamma_v$ is a cutset of $\mt{D}_v$, this path passes through some $\mt{u}_k\in\Gamma_v$, that is, $\mt{head}(\mt{a}_{\lambda_k-1})=\mt{u}_k$. Then $(\mt{a}_1,\ldots,\mt{a}_{\lambda_k-1})$ is a path of $\mt{D}_v$ from $\mt{r}$ to $\mt{u}_k$ with $\bar{x}_j=\mt{l}(\mt{a}_j)$ for $j<\lambda_k$, and $\bar{\vc{x}}\in\mc{C}_v\subseteq\mc{C}$. Hence $\bar{\vc{x}}\in\mc{C}_{v_k}\cap\mc{P}=\mc{S}_{v_k}$. Together with the first inclusion, this yields $\bigcup_{u\in\mc{V}}\mc{S}_u=\mc{S}_v$.

To prove part (ii), fix $k$, and let $\mt{D}_{v_k}^0$ be the concatenation of $\mt{D}_{v_k}^p$ above $\mt{D}_{v_k}^c$ before partial-path filtering. Consider $\bar{\vc{x}}\in\Sol(\mt{D}_{v_k}^0)$, encoded by an \rt path $(\mt{a}_1,\ldots,\mt{a}_n)$ of $\mt{D}_{v_k}^0$. This path first traverses $\mt{D}_{v_k}^p$ and then $\mt{D}_{v_k}^c$, so $\mt{head}(\mt{a}_{\lambda_k-1})=\mt{u}_k$, its part $(\mt{a}_1,\ldots,\mt{a}_{\lambda_k-1})$ is a path of $\mt{D}_v$ from $\mt{r}$ to $\mt{u}_k$ by Definition~\ref{def:exact_cutset_branching}, and $(\mt{a}_{\lambda_k},\ldots,\mt{a}_n)$ is an \rt path of $\mt{D}_{v_k}^c$. Definition~\ref{def:merging} implies that some path $(\mt{a}'_{\lambda_k},\ldots,\mt{a}'_n)$ of $\mt{D}_v$ from $\mt{u}_k$ to $\mt{t}$ satisfies $\mt{l}(\mt{a}'_j)=\mt{l}(\mt{a}_j)$ for $j\ge\lambda_k$. Then $(\mt{a}_1,\ldots,\mt{a}_{\lambda_k-1},\mt{a}'_{\lambda_k},\ldots,\mt{a}'_n)$ is an \rt path of $\mt{D}_v$ that encodes $\bar{\vc{x}}$. Thus, $\Sol(\mt{D}_{v_k}^0)\subseteq\Sol(\mt{D}_v)$. Partial-path filtering applies finitely many separations to $\mt{D}_{v_k}^0$ (Algorithm~\ref{alg:filtering}), and each separation turns a DD $\mt{D}$ into a DD $\tilde{\mt{D}}$ with $\Sol(\tilde{\mt{D}})\subseteq\Sol(\mt{D})$ by Definition~\ref{def:separation}. Therefore, $\Sol(\mt{D}_{v_k})\subseteq\Sol(\mt{D}_{v_k}^0)\subseteq\Sol(\mt{D}_v)$.
\end{proof}

\begin{proof}[Proof of Lemma~\ref{lem:domain_branching}.]
It follows from Definition~\ref{def:domain_branching} and relation \eqref{eq:dd_node_core} at node $v$ that, for $k=1,\ldots,r$, we can write
\[
\mc{S}_{v_k}=\{\vc{x}\in\mc{S}_v:x_j\in V_k\}=\{\vc{x}\in\mc{C}_v:x_j\in V_k,\ A\vc{x}\le\vc{b}\},
\]
which is identical to \eqref{eq:dd_node_core} at $v_k$ with $\mc{C}_{v_k}=\{\vc{x}\in\mc{C}_v:x_j\in V_k\}$ and the side constraints of $v$.

First, we prove part (i). Since $\operatorname{dom}_v(x_j)$ is the set of admissible values of $x_j$ at $v$ (Definition~\ref{def:domain_branching}), $\mc{S}_v\subseteq\{\vc{x}\in\Re^n:x_j\in\operatorname{dom}_v(x_j)\}$. The sets $V_1,\ldots,V_r$ are pairwise disjoint, and $\bigcup_{k=1}^rV_k=\operatorname{dom}_v(x_j)$. Therefore
\[
\bigcup_{k=1}^r\mc{S}_{v_k}
=\Bigl\{\vc{x}\in\mc{S}_v:x_j\in\textstyle\bigcup_{k=1}^rV_k\Bigr\}
=\{\vc{x}\in\mc{S}_v:x_j\in\operatorname{dom}_v(x_j)\}
=\mc{S}_v,
\]
where the last equality follows from the inclusion above. For $k\neq k'$, we have $\mc{S}_{v_k}\cap\mc{S}_{v_{k'}}=\{\vc{x}\in\mc{S}_v:x_j\in V_k\cap V_{k'}\}=\emptyset$, since $V_k\cap V_{k'}=\emptyset$.

To prove part (ii), fix $k$ and write $\mt{D}_v=(\mt{U},\mt{A},\mt{l}(.))$. Let $\mt{A}'=\mt{A}\setminus\{\mt{a}\in\mt{A}_j:\mt{l}(\mt{a})\notin V_k\}$, and let $\mt{D}_{v_k}^0$ be the DD of Definition~\ref{def:domain_branching} before any partial-path filtering. Only arcs of $\mt{A}_j$ are removed, so $\mt{P}=(\mt{a}_1,\ldots,\mt{a}_n)$ is an \rt path of the subgraph with node set $\mt{U}$ and arc set $\mt{A}'$ if and only if it is an \rt path of $\mt{D}_v$ with $\mt{l}(\mt{a}_j)\in V_k$. The second removal deletes only DD nodes and arcs that lie on no \rt path and adds nothing, so $\mt{D}_{v_k}^0$ has the same \rt paths as the above subgraph. Since $x^{\mt{P}}_j=\mt{l}(\mt{a}_j)$, we have $\Sol(\mt{D}_{v_k}^0)=\{\vc{x}\in\Sol(\mt{D}_v):x_j\in V_k\}$.
Algorithm~\ref{alg:ddflow} may then apply partial-path filtering to $\mt{D}_{v_k}^0$. According to Algorithm~\ref{alg:filtering}, this is a finite sequence of separations, and each separation turns a DD $\mt{D}$ into a DD $\tilde{\mt{D}}$ with $\Sol(\tilde{\mt{D}})\subseteq\Sol(\mt{D})$ by Definition~\ref{def:separation}. Therefore, we obtain
\[
\Sol(\mt{D}_{v_k})\subseteq\Sol(\mt{D}_{v_k}^0)=\{\vc{x}\in\Sol(\mt{D}_v):x_j\in V_k\}\subseteq\Sol(\mt{D}_v).
\]
\end{proof}

\begin{proof}[Proof of Theorem~\ref{thm:sequential_correctness}.]
Since $\mc{C}_{v_0}=\mc{C}$ and the addition of valid cuts
does not alter $\mc{S}_{v_0}$ (Section~\ref{subsec:cuts}),
the set $\mc{S}_{v_0}$ defined in \eqref{eq:dd_node_core}
coincides with the feasible set of the original
problem~\eqref{eq:main_problem}. It therefore suffices to
establish that Algorithm~\ref{alg:ddflow} terminates after
processing finitely many nodes and that line~24 returns an
optimal solution to \eqref{eq:main_problem} if
$\mc{S}_{v_0}\neq\emptyset$ and reports infeasibility otherwise.
The proof applies to any number of workers, as the execution
order affects the algorithm only through the incumbent value
used to test each node and the application of the termination
rule. We first establish by induction that every node added
to $\mc{O}$ is associated with a valid relaxation and a valid
upper bound. We then examine the node-processing operations,
showing that the pruning tests in lines~4--15 discard no
feasible solution with an objective value better than that
of the final incumbent, and that the branching operations
in lines~16--23 can always be performed without excluding
any feasible solution of the parent node. Finally, we establish
that the loop in lines~2--23 terminates after finitely many
iterations and that line~24 returns the required output.

Together, these arguments establish the theorem. The induction
guarantees the validity of the relaxation and upper bound used
for processing each node. The pruning analysis establishes that
no discarded node contains a feasible solution better than the
final incumbent and that every incumbent solution is feasible
for the original problem. The branching analysis ensures that
every feasible solution of a branched node belongs to the
feasible set of a child node subsequently added to $\mc{O}$.
Since the algorithm terminates after processing finitely many
nodes, every feasible solution of~\eqref{eq:main_problem}
ultimately belongs to a node discarded by pruning. Consequently,
no feasible solution can improve upon the final incumbent.
It follows that the algorithm returns an optimal solution
whenever the original problem is feasible and correctly reports
infeasibility otherwise.

For each node~$u$, consider the following four properties:
(i)~$\mc{S}_u\subseteq\mc{S}_{v_0}$,
(ii)~$\mc{S}_u\subseteq\Sol(\mt{D}_u)$,
(iii)~$\bar z_u\geq z_u^\star$, and
(iv)~$\Sol(\mt{D}_u)\subseteq\mc{C}_u$ whenever $\mt{D}_u$
is exact. We establish by induction on the depth~$h$ of
node~$u$ in the \BB tree that every node added to $\mc{O}$
satisfies properties~(i)--(iv).

\emph{(Base case)} For $h=0$, the only node is the root node~$v_0$, which is added to $\mc{O}$ in line~1. Property~(i) holds trivially,
property~(ii) follows from the proof of Proposition~\ref{prop:dp_validity}, property~(iii) holds because line~1 initializes $\bar z_{v_0}\gets+\infty$, and property~(iv) follows from Section~\ref{subsec:dd_preliminaries}. Thus, all four properties hold for the root node.

\emph{(Induction hypothesis)} Fix $h\geq 0$ and assume that
every node of depth~$h$ added to $\mc{O}$ satisfies
properties~(i)--(iv).

\emph{(Inductive step)} Every node of depth~$h+1$ is a child
of a node~$v$ of depth~$h$ that has been added to $\mc{O}$,
selected in line~3, and processed in lines~4--23. By the
induction hypothesis, $v$ satisfies properties~(i)--(iv).
We first establish that property~(iii) is preserved throughout
the processing of node~$v$, since the upper bound $\bar z_v$
is inherited by its children in line~23. The bound $\bar z_v$
is updated only in lines~5 and~14. In line~5,
Proposition~\ref{prop:dp_validity}(ii) establishes that
$z^*\geq z_v^\star$, as its proof relies only on property~(ii).
Similarly, in line~14, Proposition~\ref{prop:convhull}(ii)
establishes that $\tilde z\geq z_v^\star$ based on the same
property. Hence, both updates preserve property~(iii) for
node~$v$.
Next, let $\mc{V}$ denote the set of child nodes of $v$ generated in either line~17 or line~19, and consider an arbitrary child~$v'\in\mc{V}$. The addition of valid cuts in line~21 does not alter $\mc{S}_{v'}$ (Section~\ref{subsec:cuts}). By Lemmas~\ref{lem:cutset_branching}(i) and~\ref{lem:domain_branching}(i), we have $\mc{S}_{v'}\subseteq\mc{S}_v$. Combining this inclusion with property~(i) for $v$ yields $\mc{S}_{v'}\subseteq\mc{S}_{v_0}$, establishing property~(i) for $v'$.
Properties~(ii) and~(iv) concern the DD $\mt{D}_{v'}$ constructed and filtered in line~22. We distinguish two cases according to the branching rule used to generate $v'$.
If $v'$ is generated in line~17 through exact-cutset branching,
property~(ii) follows from the proof of Proposition~\ref{prop:dp_validity}, and property~(iv) follows from Section~\ref{subsec:dd_preliminaries}.
If $v'$ is generated in line~19 through finite-domain branching, then the parent DD $\mt{D}_v$ is exact, and the operation in line~12 has therefore been performed. By properties~(ii) and~(iv) for $v$, we have $\mc{S}_v\subseteq\Sol(\mt{D}_v)\subseteq\mc{C}_v$.
Let $V_k$ denote the subset of $\operatorname{dom}_v(x_j)$ defining child~$v'$, let $\mt{D}_{v'}^0$ denote its DD prior to filtering, and let $\mc{P}:=\{\vc{x}\in\Re^n:A\vc{x}\leq\vc{b}\}$ denote the polyhedron defined by the side constraints of $v'$.
The following chain of inclusions holds:
\[
\mc{S}_{v'}
\subseteq\Sol(\mt{D}_{v'}^0)\cap\mc{P}
\subseteq\Sol(\mt{D}_{v'})
\subseteq\Sol(\mt{D}_{v'}^0)
=\{\vc{x}\in\Sol(\mt{D}_v):x_j\in V_k\}
\subseteq\{\vc{x}\in\mc{C}_v:x_j\in V_k\}=\mc{C}_{v'}.
\]
We justify these relations in order. By
Definition~\ref{def:domain_branching} and \eqref{eq:dd_node_core}, $\mc{S}_{v'} =\{\vc{x}\in\mc{S}_v:x_j\in V_k\} \subseteq\mc{P}$.
Since $\mc{S}_v\subseteq\Sol(\mt{D}_v)$ by the induction hypothesis, we obtain $\mc{S}_{v'} \subseteq \{\vc{x}\in\Sol(\mt{D}_v):x_j\in V_k\}\cap\mc{P} = \Sol(\mt{D}_{v'}^0)\cap\mc{P}$,
which establishes the first inclusion. The second inclusion follows from Proposition~\ref{prop:refinement-filtering}, using the same argument as in the proof of Proposition~\ref{prop:dp_validity}. The third inclusion and the two equalities follow from the proof of
Lemma~\ref{lem:domain_branching}. Finally, the fourth inclusion
follows from $\Sol(\mt{D}_v)\subseteq\mc{C}_v$. Consequently, $\mc{S}_{v'}\subseteq\Sol(\mt{D}_{v'}) \subseteq\mc{C}_{v'}$,
establishing properties~(ii) and~(iv) for $v'$.
Note that properties~(i), (ii), and~(iv) hold for every $v'\in\mc{V}$, regardless of whether $v'$ is subsequently added to $\mc{O}$. Finally, if $v'$ is added to $\mc{O}$ in line~23, its upper bound is initialized as $\bar z_{v'}\gets\bar z_v$. Since property~(iii) holds for $v$ and $\mc{S}_{v'}\subseteq\mc{S}_v$, we obtain $\bar z_{v'}=\bar z_v\geq z_v^\star\geq z_{v'}^\star$, which establishes property~(iii) for $v'$. Thus, every node of depth~$h+1$ added to $\mc{O}$ satisfies properties~(i)--(iv), completing the induction.

We next establish the validity of the pruning tests in lines~4--15. The incumbent value $\underline z$ is updated only in lines~7 and~15 through operations of the form $\underline z\gets\max\{\underline z,\cdot\}$ and is therefore nondecreasing throughout the execution of the algorithm. Let $\underline z^{\mathrm{f}}$ denote its value at termination. Since a worker may test a node using an incumbent value retrieved earlier, every value of $\underline z$ used in lines~4--15 satisfies $\underline z\leq\underline z^{\mathrm{f}}$.
We prove the following statement:
\begin{itemize}
    \item[(S1)] If a node~$v$ is discarded in lines~4--15,
    then either $\mc{S}_v=\emptyset$ or
    $\vc{c}^\top\vc{x}\leq\underline z^{\mathrm{f}}$
    for all $\vc{x}\in\mc{S}_v$.
\end{itemize}

By the preceding induction argument, $v$ satisfies properties~(i)--(iv). If $v$ is discarded in line~4 or line~6 because $\bar z_v\leq\underline z$, then property~(iii) implies that $\vc{c}^\top\vc{x}\leq z_v^\star\leq\bar z_v \leq\underline z\leq\underline z^{\mathrm{f}}$ for all $\vc{x}\in\mc{S}_v$. If $v$ is discarded in line~4 because $\Sol(\mt{D}_v)=\emptyset$, then property~(ii) implies that $\mc{S}_v=\emptyset$. If $v$ is discarded in line~7, then $\vc{x}^{\mt{P}^*}\in\mc{S}_v$ and $z^*=\vc{c}^\top\vc{x}^{\mt{P}^*}\leq z_v^\star\leq z^*$ by Proposition~\ref{prop:dp_validity}(ii). Consequently, the incumbent update in line~7 guarantees that $\underline z^{\mathrm{f}}\geq z^*=z_v^\star$.
If $v$ is discarded in line~10 because Algorithm~\ref{alg:certificate_search} returns ``prune'', or in line~13 because $\mc{F}_v=\emptyset$, then $\operatorname{conv}(\Sol(\mt{D}_v))\cap\mc{Q}=\emptyset$ by the proof of Proposition~\ref{prop:certificate_search}(i) or by Proposition~\ref{prop:convhull}(i), respectively,
where the incumbent inequality is omitted from the definition of $\mc{Q}$ in \eqref{eq:Q} if $\underline z=-\infty$. We therefore have
\[
\{\vc{x}\in\mc{S}_v:\vc{c}^\top\vc{x}\geq\underline z\}
\subseteq\Sol(\mt{D}_v)\cap\mc{Q}
\subseteq\operatorname{conv}\bigl(\Sol(\mt{D}_v)\bigr)\cap\mc{Q}=\emptyset,
\]
where the first inclusion follows from property~(ii), \eqref{eq:dd_node_core}, and \eqref{eq:Q}. Hence, if $\underline z=-\infty$, then $\mc{S}_v=\emptyset$. Otherwise, $\vc{c}^\top\vc{x}<\underline z\leq\underline z^{\mathrm{f}}$ for all $\vc{x}\in\mc{S}_v$.
Finally, if $v$ is discarded in line~15, then the optimal flow $\tilde{\vc{y}}$ assigns positive flow to exactly one arc in each layer. By the proof of Proposition~\ref{prop:convhull}(ii) and property~(iv), there exists an \rt path $\mt{P}$ in $\mt{D}_v$ such that $\vc{x}^{\mt{P}}\in\mc{S}_v$ and $\tilde z=\vc{c}^\top\vc{x}^{\mt{P}}=z_v^\star$. Thus, the incumbent update in line~15 guarantees that $\underline z^{\mathrm{f}}\geq\tilde z=z_v^\star$. This establishes (S1) in all cases.
Moreover, each incumbent update in lines~7 and~15 uses the objective value of a solution in $\mc{S}_v$, which is feasible for the original problem since $\mc{S}_v\subseteq\mc{S}_{v_0}$
by property~(i). Since the initial value of $\underline z$ is either $-\infty$ or the objective value of a known feasible solution, it follows that $\underline z^{\mathrm{f}}$ is either $-\infty$ or equals $\vc{c}^\top\hat{\vc{x}}$ for the stored incumbent solution $\hat{\vc{x}}\in\mc{S}_{v_0}$.

We next prove the validity of the branching operations in lines~16--23. Let $v$ be a node that survives the pruning tests in lines~4--15, and let $\mc{V}'$ denote the set of child nodes of $v$ added to $\mc{O}$ in line~23. We establish the following statement:
\begin{itemize}
    \item[(S2)] The branching operation in line~17 or line~19
    can be carried out, and
    $\mc{S}_v=\bigcup_{u\in\mc{V}'}\mc{S}_u$.
\end{itemize}

If $\mt{D}_v$ is not exact, line~17 applies exact-cutset branching. Let $\bar{\mt{r}}$ denote the root of $\mt{D}_v^c$, and let $\lambda\leq n$ be its layer index. The DD nodes in layer $\lambda+1$ are the heads of arcs leaving $\bar{\mt{r}}$, which carry distinct values of $x_\lambda$. By the width assumption in Section~\ref{sec:branching_props}, there are at most $\omega$ such nodes, and none is subject to state merging. Consequently, all these nodes are exact and collectively form an exact cutset strictly below $\bar{\mt{r}}$, as required by Definition~\ref{def:exact_cutset_branching}.
If $\mt{D}_v$ is exact, line~19 applies finite-domain branching. Since $v$ survives the pruning test in line~13, an optimal flow $\tilde{\vc{y}}$ is obtained in line~14. By the proof of Proposition~\ref{prop:convhull}, we can express $\tilde{\vc{y}}=\sum_{i=1}^K\mu_i\vc{\chi}^{\mt{P}_i}$, where $\mt{P}_1,\ldots,\mt{P}_K$ are \rt paths in $\mt{D}_v$ and $\mu_i>0$ for all $i$. Hence, every arc belonging to any of these paths carries positive flow. Suppose, by contradiction, that for each $j\in N$, all arcs in $\mt{A}_j$ carrying positive flow share the same label. Then all paths $\mt{P}_i$ have identical label sequences. Since arcs leaving any DD node carry distinct labels (Section~\ref{subsec:dd_preliminaries}), all paths $\mt{P}_i$ must coincide. Consequently, $\tilde{\vc{y}}$ assigns positive flow to exactly one arc in each layer, and $v$ would have been discarded in line~15, a contradiction. Therefore, there exists a variable $x_j$
for which $\tilde{\vc{y}}$ assigns positive flow to arcs in $\mt{A}_j$ with at least two distinct labels. These labels correspond to the $j$th entries of points in $\Sol(\mt{D}_v)$
and therefore belong to $\operatorname{dom}_v(x_j)$ by property~(iv). Thus, a valid domain partition separating two such labels always exists, establishing the first part of (S2).
To establish the second part of (S2), let $\mc{V}$ denote the set of all child nodes generated by branching at $v$. We have
\[
\mc{S}_v=\bigcup_{u\in\mc{V}}\mc{S}_u
=\bigcup_{u\in\mc{V}'}\mc{S}_u,
\]
where the first equality follows from Lemmas~\ref{lem:cutset_branching}(i) and~\ref{lem:domain_branching}(i). To prove the second equality, observe that a child
$u\in\mc{V}\setminus\mc{V}'$ is not added to $\mc{O}$ in line~23 because $\Sol(\mt{D}_u)=\emptyset$. It follows from property~(ii) for $u$, which holds regardless of whether $u$ is added to $\mc{O}$, that we have $\mc{S}_u=\emptyset$. Excluding such children therefore does not affect the union of their feasible sets, establishing the second equality and completing the proof of (S2).

We next show that the loop in lines~2--23 terminates after a finite number of iterations. For each node~$u$, let $\lambda_u\in\{1,\ldots,n+1\}$ denote the layer index of the root of $\mt{D}_u^c$, and let $\Lambda_u=\sum_{j\in N}(|\operatorname{dom}_u(x_j)|-1)\geq 0$. A child~$u$ of $v$ generated by exact-cutset branching satisfies $\lambda_u\geq\lambda_v+1$ and $\Lambda_u=\Lambda_v$, since the root of $\mt{D}_u^c$ lies strictly below the root of $\mt{D}_v^c$ (Definition~\ref{def:exact_cutset_branching}) and the variable domains remain unchanged. A child~$u$ of $v$ generated by finite-domain branching satisfies $\lambda_u=\lambda_v$ and $\Lambda_u\leq\Lambda_v-1$, since $\mt{D}_u$ is obtained from $\mt{D}_v$ by removing arcs and DD nodes, and $\operatorname{dom}_u(x_j)=V_k$ is a proper subset of $\operatorname{dom}_v(x_j)$ for the branching variable, while the domains of all other variables remain unchanged (Definition~\ref{def:domain_branching}).
Consequently, along any parent--child chain $u_0,\ldots,u_L$, where each node is a parent of the subsequent node in the chain, the number of exact-cutset branching operations is at most $\lambda_{u_L}-\lambda_{u_0}\leq n$, and the number of finite-domain branching operations is at most $\Lambda_{u_0}-\Lambda_{u_L}\leq\Lambda_{v_0}$. Hence, $L\leq n+\Lambda_{v_0}$. Moreover, each node~$v$ generates finitely many children in line~17 or line~19, namely $|\Gamma_v|\leq|\mt{U}|$ or $r\leq|\operatorname{dom}_v(x_j)|$, respectively. Since the \BB tree has bounded depth and each node has finitely many children, the total number of nodes in the tree is finite.
Each node is added to $\mc{O}$ exactly once, either in line~1 or line~23, and is selected for processing at most once in line~3. Furthermore, processing each node requires only finitely many operations, with the certificate search in line~9 limited to at most $M$ iterations of Algorithm~\ref{alg:certificate_search}. Therefore, the algorithm terminates after processing finitely many nodes.

Finally, we establish that line~24 returns the required output. Consider any $\bar{\vc{x}}\in\mc{S}_{v_0}$ and set $u_0=v_0$. If $u_i$ is branched on in line~17 or line~19, then statement (S2) guarantees the existence of a child~$u_{i+1}$ of $u_i$ that is added to $\mc{O}$ in line~23 and satisfies $\bar{\vc{x}}\in\mc{S}_{u_{i+1}}$. Since the \BB tree is finite, this chain must terminate at a node~$u_L$ such that $\bar{\vc{x}}\in\mc{S}_{u_L}$ and $u_L$ is not branched on. In addition, the loop terminates only when $\mc{O}=\emptyset$ and all workers are idle. Thus, $u_L$ must have been selected in line~3 and discarded in lines~4--15. Statement (S1) implies that $\vc{c}^\top\bar{\vc{x}}\leq\underline z^{\mathrm{f}}$.
We now distinguish two cases according to whether the original problem is feasible. If $\mc{S}_{v_0}\neq\emptyset$, then $\underline z^{\mathrm{f}}\geq\vc{c}^\top\bar{\vc{x}}>-\infty$
for any $\bar{\vc{x}}\in\mc{S}_{v_0}$. Consequently, $\underline z^{\mathrm{f}}=\vc{c}^\top\hat{\vc{x}}$ for the stored incumbent solution $\hat{\vc{x}}\in\mc{S}_{v_0}$, and $\vc{c}^\top\vc{x}\leq\vc{c}^\top\hat{\vc{x}}$ for all $\vc{x}\in\mc{S}_{v_0}$. Hence, line~24 returns an optimal solution to \eqref{eq:main_problem}. If, on the other hand, $\mc{S}_{v_0}=\emptyset$, then $\underline z^{\mathrm{f}}$ cannot correspond to the objective value of a feasible solution. It follows that $\underline z^{\mathrm{f}}=-\infty$, and line~24 correctly reports infeasibility. This completes the proof.
\end{proof}

\begin{proof}[Proof of Theorem~\ref{thm:parallel_span}.]
Let \(\mathcal T_{\mathrm c}\subseteq[0,T_p]\) be the set of times at which some worker coordinates, and let \(\mathcal T_{\mathrm{idle}}\) be the set of times in \([0,T_p]\setminus\mathcal T_{\mathrm c}\) at which fewer than \(p\) workers process nodes. Write \(|\cdot|\) for the total length of a set of times, so that \(|\mathcal T_{\mathrm c}|=\Delta_p\) by Section~\ref{sec:parallel_correctness}, and put \(T_{\mathrm{idle}}=|\mathcal T_{\mathrm{idle}}|\). For each node \(v\), let \(\mathcal T(v)\) be the set of times at which \(v\) is processed.

It follows from Theorem~\ref{thm:sequential_correctness} that finitely many nodes are processed, so some node finishes last. Let \(v_0,\ldots,v_L\) be the chain from the root \(v_0\) to such a node, in which each node is a child of its predecessor. Write \(g_k,s_k,f_k\) for the times at which \(v_k\) enters \(\mathcal O\), starts processing, and finishes processing, respectively. According to Algorithm~\ref{alg:ddflow}, \(g_0=0\), \(g_k\le s_k\le f_k\) for \(k=0,\ldots,L\), and \(g_k\le f_{k-1}\) for \(k=1,\ldots,L\), since a child enters \(\mathcal O\) when its parent finishes. We show by induction on \(k\) that \([0,f_k]\subseteq\bigcup_{i=0}^k[g_i,f_i]\). For \(k=0\), \([0,f_0]=[g_0,f_0]\). For \(k\ge1\), \(g_k\le f_{k-1}\) gives \([0,f_k]\subseteq[0,f_{k-1}]\cup[g_k,f_k]\), and the induction hypothesis covers \([0,f_{k-1}]\). Since no node is processed after \(f_L\), the time \((f_L,T_p]\) is spent on termination detection, so \((f_L,T_p]\subseteq\mathcal T_{\mathrm c}\). Hence
\[
\mathcal T_{\mathrm{idle}}\subseteq[0,T_p]\setminus\mathcal T_{\mathrm c}\subseteq[0,f_L]\subseteq\bigcup_{k=0}^L[g_k,f_k].
\]

Fix \(k\). On \([g_k,s_k)\), node \(v_k\) is open and its processing has not begun. By the hypotheses of the theorem, \(v_k\) is then accessible to any idle worker, and outside coordination an idle worker immediately begins processing an available node. Hence \(|\mathcal T_{\mathrm{idle}}\cap[g_k,s_k)|=0\). On \([s_k,f_k]\), the worker processing \(v_k\) does so at every time outside \(\mathcal T_{\mathrm c}\), so \(\mathcal T_{\mathrm{idle}}\cap[s_k,f_k]\subseteq[s_k,f_k]\setminus\mathcal T_{\mathrm c}\subseteq\mathcal T(v_k)\). Together with the last display, we can write
\[
\Bigl|\mathcal T_{\mathrm{idle}}\setminus\bigcup_{k=0}^L\mathcal T(v_k)\Bigr|
\le\sum_{k=0}^L\bigl|\mathcal T_{\mathrm{idle}}\cap[g_k,s_k)\bigr|=0.
\]
Therefore, we obtain
\[
T_{\mathrm{idle}}\le\Bigl|\bigcup_{k=0}^L\mathcal T(v_k)\Bigr|\le\sum_{k=0}^L|\mathcal T(v_k)|\le\mathcal D,
\]
where the last inequality holds as \(v_0,\ldots,v_L\) is a parent--child chain and \(\mathcal D\) is the maximum cumulative processing time along such a chain.

Let \(q(t)\) be the number of workers processing nodes at time \(t\). The sets \(\mathcal T_{\mathrm c}\) and \(\mathcal T_{\mathrm{idle}}\) are disjoint, and \(q(t)=p\) for every \(t\in[0,T_p]\setminus(\mathcal T_{\mathrm c}\cup\mathcal T_{\mathrm{idle}})\), which is a set of length \(T_p-\Delta_p-T_{\mathrm{idle}}\). It follows from the previous discussion that \(q(t)\ge1\) for almost every \(t\in\mathcal T_{\mathrm{idle}}\). Since the work counts the processing time of every worker,
\[
\mathcal W=\int_0^{T_p}q(t)\,dt
\ge p(T_p-\Delta_p-T_{\mathrm{idle}})+T_{\mathrm{idle}}.
\]
Rearranging and using \(T_{\mathrm{idle}}\le\mathcal D\) gives
\[
T_p\le\frac{\mathcal W}{p}
    +\left(1-\frac1p\right)T_{\mathrm{idle}}+\Delta_p
\le\frac{\mathcal W}{p}+\left(1-\frac1p\right)\mathcal D+\Delta_p .
\]
\end{proof}

\begin{proof}[Proof of Proposition~\ref{lem:chain_work}.]

First, note that the bound \(L_{\max}\) can exceed the number of variables \(n\) because a parent--child chain counts \BB nodes, not variables. If \(v_k\) is an exact-cutset child of \(v\), the root of \(\mt D_{v_k}^c\) lies strictly below the root of \(\mt D_v^c\) by Definition~\ref{def:exact_cutset_branching}. Since a DD has \(n+1\) layers, a chain contains at most \(n\) exact-cutset branches. A finite-domain branch, however, may split a domain that an earlier node of the chain has already split. For example, the domain \(\{1,2,3,4\}\) may first be split into \(\{1,2\}\) and \(\{3,4\}\), and the child with domain \(\{1,2\}\) may later be split into \(\{1\}\) and \(\{2\}\). Each finite-domain branch removes at least one value from a domain, so a chain contains at most \(\Lambda\) finite-domain branches.

Let \(\omega\) be the maximum DD width, including the DDs between separations in partial-path filtering, and let \(m\) be the maximum number of side constraints at a node, including cuts (Section~\ref{subsec:cuts}). Write \(d=\max_{j\in N}|\operatorname{dom}(x_j)|\), \(\bar V=(n+1)\omega\), and \(S=(d+1)\bar V\). Every DD \((\mt U,\mt A,\mt l(.))\) has \(n+1\) layers of at most \(\omega\) DD nodes, so \(|\mt U|\le\bar V\). By Section~\ref{subsec:dd_preliminaries}, the arcs leaving a DD node \(\mt u\in\mt U_j\) carry distinct labels in \(\operatorname{dom}(x_j)\), so \(|\delta^+(\mt u)|\le d\). Algorithm~\ref{alg:separation}, applied to a partial path \((\mt a_k,\ldots,\mt a_l)\), preserves this property. The arcs leaving a new DD node \(\tilde{\mt u}_i\) carry distinct labels of arcs in \(\delta^+(\mt{tail}(\mt a_i))\), and at \(\mt{tail}(\mt a_k)\) the arc \(\mt a_k\) is removed and, if \(k<l\), replaced by an arc with the same label. Hence every DD that occurs satisfies \(|\mt A|\le d|\mt U|\le d\bar V\) and \(|\mt U|+|\mt A|\le S\).

In Algorithm~\ref{alg:ddflow}, the test \(\Sol(\mt D_v)=\emptyset\), the longest-path computation, and the scans of an LP solution take a constant number of passes over the DD nodes and arcs, that is, \(\mathcal O(S)\) operations. Since the maximum out-degree satisfies \(\tau\le d\), we have \(n\omega\tau\le S\), and Proposition~\ref{prop:certificate_search}(iii) bounds Algorithm~\ref{alg:certificate_search} by \(\mathcal O(M[S+(m+1)n])\) operations for the fixed budget \(M\). With no incumbent the same bound holds, since the arc passes are unchanged and the row products and the multiplier update omit the incumbent component.

Let \(F\) bound the number of rounds of Algorithm~\ref{alg:filtering} applied to a DD, and let \(\ell\ge1\) bound the length of the partial paths in a round. In a round, the arc weights and the two one-to-all shortest-path computations take \(\mathcal O(S)\) operations. A partial path of length \(\ell'\le\ell\) is determined by its first DD node and by one of at most \(d\) arcs at each of its \(\ell'\) steps, so a round considers at most \(\sum_{\ell'=1}^{\ell}\bar Vd^{\ell'}\le\ell\bar Vd^{\ell}\) partial paths. For each of them, the test in line~6 takes \(\mathcal O(\ell)\) operations, locating its current arcs by their labels in line~10 takes \(\mathcal O(\ell d)\) operations by the out-degree bound, and the separation takes \(\mathcal O(\max\{1,(\ell-1)d\})\subseteq\mathcal O(\ell d)\) operations by Proposition~\ref{prop:separation-complexity}. Hence a round takes \(\mathcal O(S+\ell^2d^{\ell+1}\bar V)\) operations.

By Definitions~\ref{def:exact_cutset_branching} and~\ref{def:domain_branching}, a node has at most \(\max\{|\Gamma_v|,r\}\le\bar V+d\) children, since \(\Gamma_v\subseteq\mt U\) and \(r\le|\operatorname{dom}_v(x_j)|\le d\). Copying the prefix subgraph $\mt{D}_{v_k}^p$ of a child, or copying \(\mt D_v\) and removing arcs and DD nodes, and checking whether a child DD has an \rt path take \(\mathcal O(S)\) operations per child by graph traversal. Let \(T_{\mathrm{aux}}\) bound the combined work per node and its children of the feasibility test, the DD-flow LP, cutset selection, cut generation, and relaxed DD construction. Summing the bounds above gives
\[
t_{\max}=\mathcal O\!\left(
    T_{\mathrm{aux}}+(M+1)[S+(m+1)n]
    +(\bar V+d)\bigl[S+F(S+\ell^2 d^{\ell+1}\bar V)\bigr]
\right).
\]
For bounded \(F\) and \(\ell\), fixed \(M\), and \(T_{\mathrm{aux}}\) polynomial in \(\omega,n,m,d\), this gives the stated
polynomial bound in \(\omega,n,m,d\).

For a node \(u\), let \(\lambda_u\) and \(\Lambda_u\) be as in the proof of Theorem~\ref{thm:sequential_correctness}. Then \(1\le\lambda_u\le n+1\) and \(0\le\Lambda_u\le\Lambda\), since \(\emptyset\neq\operatorname{dom}_u(x_j)\subseteq\operatorname{dom}(x_j)\). As shown in that proof, an exact-cutset child \(u\) of \(v\) satisfies \(\lambda_u\ge\lambda_v+1\) and \(\Lambda_u=\Lambda_v\), and a finite-domain child \(u\) of \(v\) satisfies \(\lambda_u=\lambda_v\) and \(\Lambda_u\le\Lambda_v-1\). Consider a parent--child chain \(u_0,\ldots,u_L\) with \(e\) exact-cutset and \(f\) finite-domain branches, so that \(L=e+f\). Then, $e\le\lambda_{u_L}-\lambda_{u_0}\le n$ and $f\le\Lambda_{u_0}-\Lambda_{u_L}\le\Lambda$, yielding \(L\le n+\Lambda=L_{\max}\), and the chain contains at most \(L_{\max}+1\) nodes. Each node takes at most \(t_{\max}\) processing time, so the cumulative processing time along any chain is at most \((L_{\max}+1)t_{\max}\), which yields \(\mathcal D\le(L_{\max}+1)t_{\max}\).
\end{proof}

\section{Further Discussion}
\label{app:additional_discussion}

\subsection{On the necessity of the pruning condition in Lemma~\ref{lem:sufficient_pruning}}
\label{app:sufficient_not_necessary}

As discussed in Section~\ref{sec:certificates}, the condition in Lemma~\ref{lem:sufficient_pruning} is sufficient for the pruning rule in Lemma~\ref{lem:infeasible}, but it is not necessary. To illustrate, let $n=2$ and $m=1$, and take $A=(1,\,-1)$, $\vc{b}=0$, $\vc{c}=(5,1)$, and $\underline{z}=2$, so that $\mc{Q}=\{\vc{x}\in\Re^2: x_1-x_2\le0,\ 5x_1+x_2\ge2\}$. Consider a node $v$ whose relaxed DD $\mt{D}_v$ has exactly two \rt paths, which encode $\vc{x}^1=(1,0)$ and $\vc{x}^2=(0,1)$. Then, $\vc{x}^1$ violates the side constraint because $A\vc{x}^1=1>\vc{b}$, while $\vc{x}^2$ satisfies it but has an objective value $\vc{c}^\top\vc{x}^2=1<\underline{z}$. Hence, $\Sol(\mt{D}_v)\cap\mc{Q}=\emptyset$, and Lemma~\ref{lem:infeasible} allows node $v$ to be pruned. However, the convex combination $\bar{\vc{x}}=\tfrac12\vc{x}^1+\tfrac12\vc{x}^2=(\tfrac12,\tfrac12)$ satisfies $A\bar{\vc{x}}=0\le\vc{b}$ and $\vc{c}^\top\bar{\vc{x}}=3\ge\underline{z}$. Thus $\bar{\vc{x}}\in\text{conv}\bigl(\Sol(\mt{D}_v)\bigr)\cap\mc{Q}$, and the condition of Lemma~\ref{lem:sufficient_pruning} fails.

By Proposition~\ref{prop:aggregation}, no vector $(\vc{\gamma},\eta)\in\Re^m_+\times\Re_+$ satisfies $(\vc{\gamma}^\top A-\eta\vc{c}^\top)\vc{x}>\vc{\gamma}^\top\vc{b}-\eta\underline{z}$ for all $\vc{x}\in\Sol(\mt{D}_v)$. Theorem~\ref{thm:bilevel}(i) and~(ii) then give $z^B=0$. Hence, by Proposition~\ref{prop:certificate_search}(ii), Algorithm~\ref{alg:certificate_search} returns ``inconclusive'' for every budget $M$, even though Lemma~\ref{lem:infeasible} allows node $v$ to be pruned. The same reasoning applies to every node at which some convex combination of points of $\Sol(\mt{D}_v)$ lies in $\mc{Q}$ while no point of $\Sol(\mt{D}_v)$ does.

\subsection{Parent-node representation in DD-based branching}
\label{app:dd_prelim_details}

State merging at a node layer of a DD reduces the diagram size by allowing multiple partial paths to share a common representation
of their remaining decisions. Partial paths reaching the same state at a given layer admit identical feasible completions with respect to the core combinatorial constraints and can therefore share an exact node. To control the DD width, a relaxed DD may also merge nodes with distinct states into an inexact node, provided that the merged state preserves all feasible transitions associated with the original states \citep{bergman2016discrete,bergman2016optimization}. However, even partial paths reaching the same exact node may differ in their contributions to the side constraints and, consequently, in their remaining side-constraint budgets. As illustrated in the following example, this distinction motivates retaining the entire parent subgraph $\mt{D}_{v_k}^p$ during exact-cutset branching.
\begin{remark}
\label{rem:prefix_resources}
\upshape
Let \(\mathcal C=\{\boldsymbol x\in\{0,1\}^3:x_1+x_2=1\}\) with the side constraint \(5x_1+9x_2+3x_3\le10\). An exact DD may merge partial paths with label values \((1,0)\) and \((0,1)\), since both allow \(x_3\in\{0,1\}\) in the core combinatorial set. The two partial paths consume \(5\) and \(9\) units of the
resource, respectively, so only the first admits a feasible
completion with \(x_3=1\) under the side constraint.
\end{remark}

\section{Computational Details and Supplementary Results}
\label{app:experiments}
\label{app:supp_results}

In this section, we first describe the problem representations
and solver settings employed in the computational experiments,
followed by the experimental design and measurement procedures.
We then report the single-core Experiments~1--3 and present supplementary results for the parallel experiments.

\subsection{Problem representations and solver settings}

\subsubsection{Markovian property}
\label{app:family_theory_connection}

Section~\ref{sec:prune} assumes that an arc \(\mt a\in\mt A_j\)
contributes \(c_j\mt l(\mt a)\) to the objective function. In
our implementation, however, the objective contribution
\(\mt w(\mt a)\) of an arc may also depend on the state of its
tail node. This generalization does not affect the validity
of the results established in Sections~\ref{sec:filtering}
and~\ref{sec:prune}, which require only that, in an exact DD,
the cumulative arc weight along each path equals the objective
value of the solution it represents and that, in a relaxed DD,
every feasible solution of the node subproblem is represented
by a path whose cumulative arc weight is no less than its
objective value. Accordingly, Algorithm~\ref{alg:certificate_search}
uses \(\eta\mt w(\mt a)\) in place of
\(\eta c_j\mt l(\mt a)\), without altering its computational
structure: each evaluation still requires a single shortest-path
computation in~\(\mt D_v\).

\subsubsection{Parameter settings}
\label{app:parameter_settings}

The parameter settings of DD~\BC used in Experiments~1--5
are described below, following the order of operations in
Algorithm~\ref{alg:ddflow}. We present the general default
settings and algorithmic rules common to the problem families.
For each family, we also employ tailored parameter settings
informed by those adopted in the DD literature and the specific
structural characteristics of the underlying problem. These
family-specific settings, together with the source code, are
provided in the \textit{replication package} to facilitate reproducibility.

While Theorem~\ref{thm:sequential_correctness} establishes the
correctness and convergence of Algorithm~\ref{alg:ddflow}, several
of its steps can be adapted in practice, particularly in a parallel
computing environment, to improve load balancing, reduce communication overhead, and accelerate the overall procedure. For instance, as discussed in Sections~\ref{sec:filtering} and \ref{sec:certificates}, the computational complexity of the partial-path filtering operations and the pruning rules implemented in
Algorithm~\ref{alg:certificate_search} is governed by the size and
width of the underlying DDs. Thus, imposing a uniform width limit
across DDs can help achieve a more balanced distribution of
computational workloads. In contrast, solving the DD-flow LP
introduced in Section~\ref{sec:ddflow_lp} can become a computational
bottleneck when the underlying DD is large, potentially leading
to load imbalances.

Algorithm~\ref{alg:ddflow} solves the DD-flow LP whenever a node
is associated with an exact DD. In practice, however, exact DDs
are typically obtained at sufficiently advanced stages of the
\BB process, when their sizes are small enough to allow the
corresponding LPs to be solved fast, thereby mitigating
this potential bottleneck. Nevertheless, if the resulting LP
remains computationally expensive, an alternative is to bypass
its solution and select any variable whose corresponding DD
layer contains arcs with at least two distinct labels,
partitioning its domain so that two such labels belong to
different parts of the partition.

Conversely, although Algorithm~\ref{alg:ddflow} refrains from
solving the DD-flow LP at nodes associated with nonexact DDs
due to the aforementioned computational considerations,
the model can still be exploited at such nodes whenever the
underlying DD is sufficiently small. This can be accomplished
by incorporating an additional DD-flow LP solve immediately
after line~\ref{line:ddflow_after_cert}, potentially strengthening
the upper bound and enabling early pruning. Similarly, the choice between exact-cutset and finite-domain branching can be adapted in practice, as described below.

\paragraph{Incumbent and optimality gap.}
When an incumbent objective value~\(\underline z\) is available, we define the relative optimality gap at node~\(v\) as $g_v:=\frac{\bar z_v-\underline z}{\max\{1,|\bar z_v|\}}$, where \(\bar z_v\) denotes the node's upper bound prior to the subgradient search, assuming a maximization problem. We designate a node~\(v\) as a \emph{priority node} if its depth in the \BB tree is at most one or if
\(|g_v|\leq 0.05\).

\paragraph{Node selection and candidate solutions.} Each idle worker selects the open node with the best bound.
For MWIS only, the node-selection strategy switches to depth-first search when the estimated memory consumption of the open nodes reaches 75\,\% of 6~GiB. Every run is initialized with the shared primal-start solution. Candidate primal solutions are obtained from the optimal \rt path in the DDs associated with each node, DD-flow LP solutions that assign positive flow to exactly one arc per layer, and problem-specific primal heuristics if available. %
A candidate solution is accepted as the new incumbent only if
it satisfies all constraints of the original model and improves
upon the current incumbent objective value~\(\underline z\).

\paragraph{Bound without side constraints.} When an incumbent solution is available, a node is pruned before any further processing if a valid upper bound obtained by ignoring the side constraints does not exceed~\(\underline z\).

\paragraph{DD construction and filtering.} In our implementation, the branching restrictions are determined according to Definitions~\ref{def:exact_cutset_branching} and~\ref{def:domain_branching}, but the corresponding child DDs
are constructed anew rather than obtained by deleting arcs
from the parent DD. The default DD width is 64, with alternative
width limits employed for certain problem families and experiments.
By default, partial-path filtering is applied to paths of
length one, with longer partial paths considered when the
problem structure or the DD size permits.

\paragraph{Subgradient search for pruning.} Algorithm~\ref{alg:certificate_search} incorporates the side constraints and, when an incumbent is available, the inequality \(\vc c^\top\vc x\geq\underline z\). By default, the algorithm
is invoked only if the node DD contains at most 50,000 arcs
and the number of inequalities is between 2 and 20,000.
When an incumbent is available, we additionally require that
\(g_v\leq 0.50\) and that \(v\) be a priority node.
The iteration budget is set to \(M=60\) for priority nodes
and \(M=20\) otherwise. The search terminates and prunes
node~\(v\) as soon as \(z^k>10^{-6}\). It also terminates
early if the improvement in the best value of \(z^k\)
found so far does not exceed \(10^{-9}\) over each of five
consecutive iterations. At each iteration, the multipliers
are projected onto the nonnegative \(\ell_1\)-simplex, as an alternative for the box domain in Algorithm~\ref{alg:certificate_search}, using a geometrically decreasing step-size sequence \(s_k=0.5\cdot 0.95^k\).

\paragraph{DD-flow LP.} Based on Algorithm~\ref{alg:ddflow}, the DD-flow LP may be skipped at nodes associated with exact DDs and solved at nodes associated with relaxed DDs. At a node that survives
the subgradient search, the LP is solved only if the family-specific criterion is satisfied and, when an incumbent is available, \(g_v\geq 10^{-6}\). %
If the LP is infeasible, the node is pruned; otherwise, if the optimal LP value provides a tighter upper bound, it replaces \(\bar z_v\). The LP is solved through SCIP using the dual simplex method implemented in SoPlex, with an iteration limit of 10,000 and a time limit of 5 seconds per solve.

\paragraph{Branching.} The implementation maintains, for each node, a count of the consecutive exact-cutset branching operations performed along the path from the root to that node. This count is reset to zero whenever finite-domain branching is applied. A node is
branched on using exact-cutset branching (Definition~\ref{def:exact_cutset_branching}) if the count is below a parameter \(H_{\mathrm{cut}}\) and a suitable exact cutset is identified according to the family-specific branching rule.
Otherwise, finite-domain branching (Definition~\ref{def:domain_branching}) is applied. We set \(H_{\mathrm{cut}}=8\) by default, except for MaxCut instances with side constraints, for which \(H_{\mathrm{cut}}=n+1\),
where \(n\) is the number of vertices. Thus, \(H_{\mathrm{cut}}\) limits the number of consecutive exact-cutset branching operations rather than the depth of the \BB tree. In experiments where the DD width limit is smaller than the largest variable domain size, finite-domain branching is applied whenever no exact cutset strictly below the root exists, thereby ensuring continued progress of the search.

\subsubsection{Comparator formulations and structural characteristics}
\label{app:scip_boundaries} \label{sec:family_regimes}%

In Experiments~1 and~2, the SCIP formulations employ stable-set
variables for MWIS, assignment or ordering variables for SEQ
and SRFLP, vertex and edge variables for MaxCut, and
time--resource variables for PSP. For SEQ, we use a
position-assignment big-\(M\) formulation incorporating
completion-time and tardiness variables; related formulations
are studied by \citet{keha2009mixed}. These formulations enable
SCIP to exploit different problem-specific structures, including
stable-set inequalities for MWIS and edge-based formulations
and cutting planes for MaxCut. While Experiments~1 and~2
benchmark DD~\BC against SCIP, Experiment~3 compares DD~\BC
with DD-Ref. The differences in DD construction between these
two methods are detailed in Appendix~\ref{app:m0_ddref}.

\subsection{Experimental design and measurement rules}
\label{app:bench_settings}

\subsubsection{Common benchmark and run settings}

All experiments are conducted on cluster nodes equipped with
two 64-core AMD EPYC~7763 processors and 256~GB of memory,
running Rocky Linux~8.10 under the Slurm workload manager.
Release binaries are compiled using GCC~12.2.0. Both DD~\BC
and the single-core comparator are linked against the SCIP~11.0.0
development snapshot \texttt{dfa25b6} and SoPlex~9.0.0.
Single-core runs are pinned to a single physical core, while
each thread in parallel runs is assigned to a distinct
physical core.

All methods use the same input data and shared primal-start
solution. The reported wall-clock running times include instance
loading, model construction, presolve, primal-start installation,
search, solution reconstruction, and verification against the
full model. Instance generation, validation, and computation
of the shared primal-start solution are performed prior to
the start of timing. Table~\ref{tab:common_run_settings}
summarizes the computational time limits imposed in the experiments.
For parallel runs, the time limit applies only to solver
execution, whereas the reported wall-clock running time
encompasses the entire procedure and may therefore exceed
the prescribed solver time limit.

\begin{table}[!htbp]
\TABLE
{Common run settings.\label{tab:common_run_settings}} {\small\setlength{\tabcolsep}{6pt}
\begin{tabular}{@{}llll@{}}
\toprule
Experiments & Solver threads & Repetitions & Time limit \\
\midrule
1--3 & 1 & 1 & 600 seconds (outer clock) \\
4 & 1, 4, 8, 16, 32 & 3 & 10,000 seconds (solver) \\
5 & 1, 8, 32 & 3 & 3,000 seconds (solver) \\
\bottomrule
\end{tabular}}
{Both methods receive the same number of solver threads and the same time limit within each comparison. In Experiment~4, FiberSCIP is allocated more memory than DD~\BC (Appendix~\ref{app:parallel_equal_thread}).}
\end{table}

A run is classified as solved to proven optimality only if it
terminates with status \texttt{OPTIMAL}, and as resolved if it
terminates with either \texttt{OPTIMAL} or \texttt{INFEASIBLE}.
All other outcomes, including time-limit violations, out-of-memory
terminations, missing primal starts, and technical failures,
are classified as unresolved and reported separately according
to their respective failure categories. For Experiment~4,
we adopt the censoring rule described in
Appendix~\ref{app:parallel_equal_thread}.

\subsubsection{Side-constraint generation protocol}
\label{app:side_generation}

The side constraints are generated to preserve a common set of
feasible solutions while excluding sampled alternatives. This
design aims to achieve a balance between the strength of the
side constraints and the relevance of the underlying combinatorial
structure. Specifically, the side constraints should neither be
so restrictive that they dominate the core combinatorial
requirements nor so loose that they become largely redundant
with respect to these requirements. By striking this balance,
we aim to generate more computationally challenging instances
in which both the core combinatorial structure and the side
constraints play a meaningful role. To further investigate
the sensitivity of the proposed algorithm to the side constraints,
Experiment~5 in Section~\ref{sec:side_strength} examines the
impact of varying their number and tightness. The results
demonstrate the robustness of the proposed algorithm across
these settings.

For each parent, we deterministically generate a pool of at most 64 solutions that are feasible for the native instance, with the shared
primal-start solution placed first. Let \(q\) denote the number
of solutions in this pool. We partition the pool into a
\emph{protected set}, consisting of the first \(\lceil 0.8q\rceil\)
solutions, and a \emph{challenge set}, consisting of the remaining
solutions.

Each candidate inequality takes the form
\(\sum_{j\in S_r}a_{rj}x_j\leq b_r\), with integer coefficients
\(a_{rj}\) drawn uniformly from \(\{1,\ldots,5\}\) for MWIS,
SEQ, and PSP, \(\{1,\ldots,10\}\) for SRFLP, and \(\{1,2,3\}\)
for MaxCut, or set to one for quota constraints. The right-hand
side \(b_r\) is set to the maximum activity of the inequality
over the protected set, thereby ensuring that all protected
solutions remain feasible. A candidate inequality is accepted only if it
excludes at least one solution in the challenge set, is not
implied by the variable bounds, and does not duplicate a
previously accepted inequality.

For SEQ, each inequality involves only variables associated
with a single position window. For the remaining problem
families, each inequality contains a random subset of the binary variables, and \(\alpha\) is the fraction of binary variables in this subset, rounded up to a whole number of variables. The number of binary variables is \(n\) for MWIS and MaxCut, \(n^2\) for SRFLP, and \(nh\) for PSP. For \(m_{\mathrm{side}}=1\), 10, and 50, respectively, \(\alpha\) is 0.15, 0.12, and 0.08 for MWIS, 0.20, 0.12, and 0.06 for SRFLP, 0.30, 0.25, and 0.15 for MaxCut, and 0.10, 0.08, and 0.05 for PSP.
All randomized operations use fixed seeds to ensure that
every cell can be reproduced exactly. If the prescribed
number of inequalities cannot be generated, the corresponding
cell is classified as a generation failure and remains in
the denominator when computing aggregate performance statistics.

\subsection{Single-core results (Experiments~1--3)}
\label{app:single_core}

\subsubsection{Single-core comparison on Benchmark~A}
\label{sec:aggregate}

\begin{figure}[!htbp]
\centering
\includegraphics[width=0.9\textwidth]{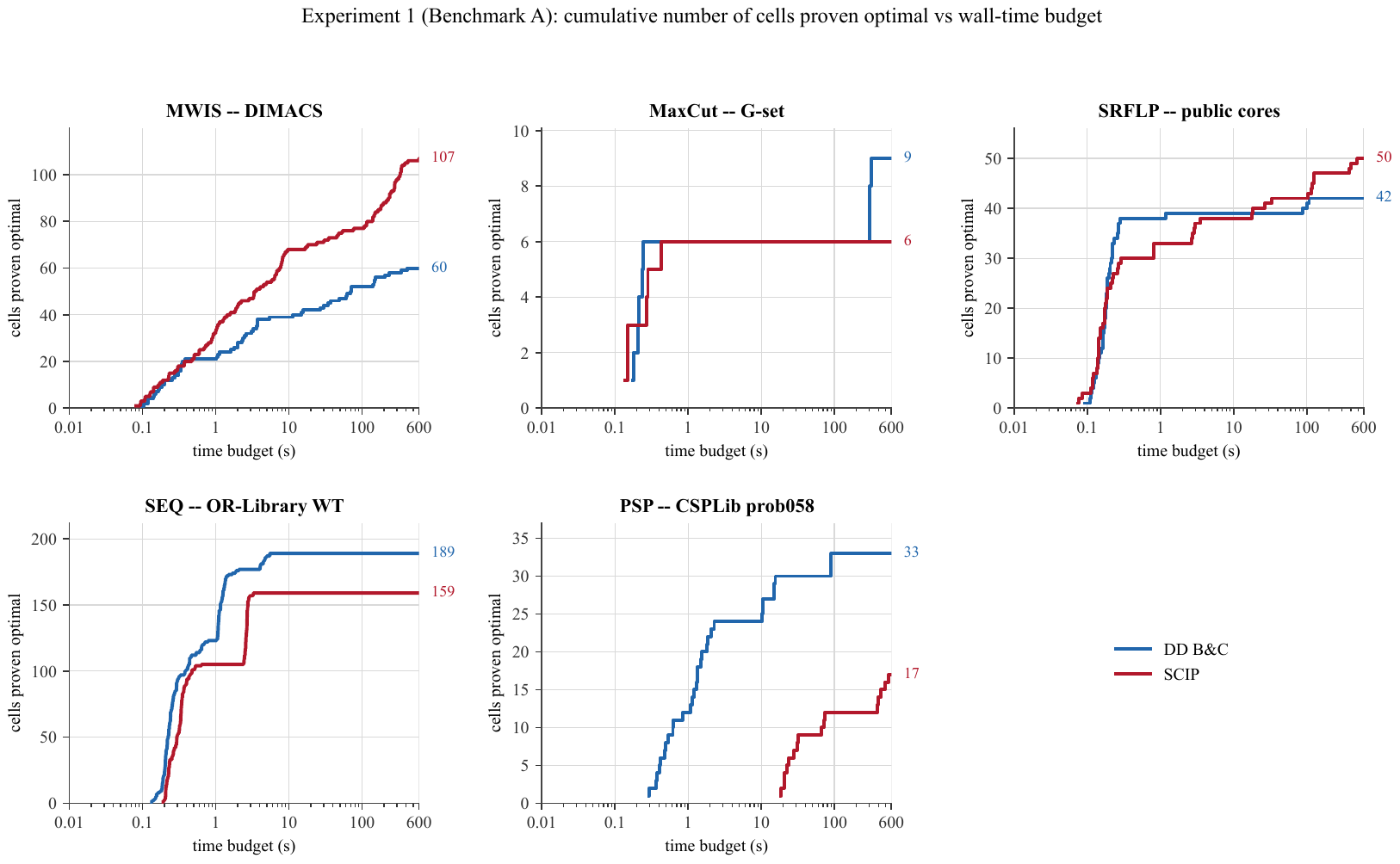}
\caption{Cumulative Benchmark~A cells proved optimal by DD~\BC and SCIP within 600 seconds (logarithmic time axis). \label{fig:e1_cactus}}
\end{figure}

Experiment~1 compares the computational performance of DD~\BC
and SCIP on the 2,055 cells of Benchmark~A.
Figure~\ref{fig:e1_cactus} summarizes the number of cells solved
to proven optimality and the corresponding wall-clock running
times across problem families. The two methods solve nearly
the same number of cells to optimality, with DD~\BC solving
333 and SCIP solving 339. Their relative performance, however,
varies across problem families: DD~\BC solves more cells for
MaxCut, SEQ, and PSP, whereas SCIP solves more cells for MWIS
and SRFLP. Among the cells solved to optimality by both methods,
DD~\BC is substantially more often the faster method.
Specifically, of the 278 jointly solved cells, DD~\BC is faster
on 212 (76\%), SCIP is faster on 50 (18\%), and the remaining 16 fall
within a descriptive tie band of 5\%.

For most instances solved by both methods, the majority of the computational effort is devoted to proving optimality.
For instances solved exclusively by SCIP, the optimality gap
is typically closed at the root node, whereas the corresponding
root-node bounds obtained from the relaxed DDs remain comparatively weak. This difference may be attributed to SCIP's ability to exploit cutting planes and extensive preprocessing, neither of which is incorporated into the DD relaxation in our implementation. However, when branching is necessary, DD~\BC can explore substantially smaller search trees, as observed for PSP, where the median number of explored nodes is 380 for DD~\BC compared with 4,301 for SCIP.

\subsubsection{Single-core comparison on Benchmark~B}
\label{sec:boundary}

\begin{figure}[!htbp]
\centering
\includegraphics[width=0.9\textwidth]{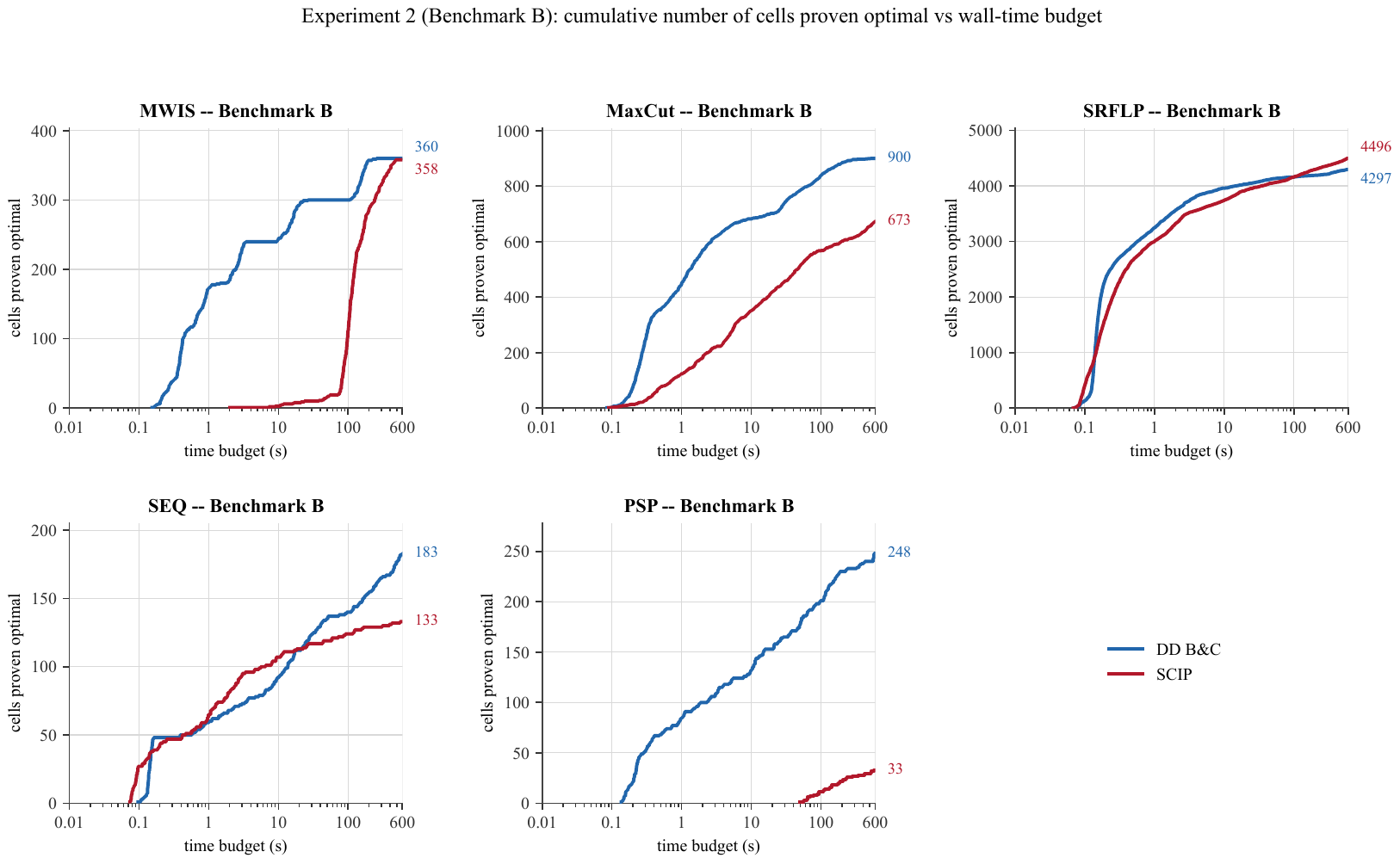}
\caption{Cumulative Benchmark~B cells proved optimal by DD~\BC and SCIP within 600 seconds (logarithmic time axis). \label{fig:benchmark_b_cactus}}
\end{figure}

Experiment~2 extends the same comparison to the 3,110 parents
of Benchmark~B, which comprises parameterized instance grids
from the literature. We consider three levels of side-constraint
cardinality, \(m_{\mathrm{side}}\in\{1,10,50\}\), yielding a total
of 9,330 cells. On this benchmark, summarized in Figure~\ref{fig:benchmark_b_cactus}, DD~\BC solves 295 more cells
to proven optimality than SCIP, outperforming SCIP in the number
of solved cells across all problem families except SRFLP. Among
the 5,307 cells solved to optimality by both methods, DD~\BC is
faster on 3,364 (63\%), SCIP is faster on 1,754 (33\%), and the
remaining 189 fall within the descriptive tie band of 5\%.

Benchmark~B comprises instances generated according to the
parameterized designs established in the DD literature, and the
computational advantage of DD~\BC is more pronounced on this
benchmark. The effectiveness of DD~\BC in tightening dual bounds
follows a pattern similar to that observed for Benchmark~A.
Notably, DD~\BC also demonstrates superior performance in
improving primal bounds: in 236 PSP cells, DD~\BC finds
a solution that strictly improves upon the initial primal
solution and proves its optimality. SCIP identifies an optimal
solution in 54 of these cells but proves optimality in only 21
within the prescribed time limit. Moreover, there is no PSP
cell in Benchmark~B for which SCIP proves optimality and
DD~\BC does not. For the largest SRFLP instances solved
exclusively by SCIP, the optimality gap is typically closed
at the root node, whereas the root-node bounds obtained by
DD~\BC leave a substantial optimality gap.

To provide further insight into how the relative performance
of the two methods varies with the underlying problem structure,
Appendix~\ref{app:e1e2_details} presents detailed computational
results as a function of the defining parameter of each problem
family.

\subsubsection{Side-constraint-free comparison with DD literature}
\label{sec:m0}

\begin{figure}[!htbp]
\centering
\includegraphics[width=0.9\textwidth]{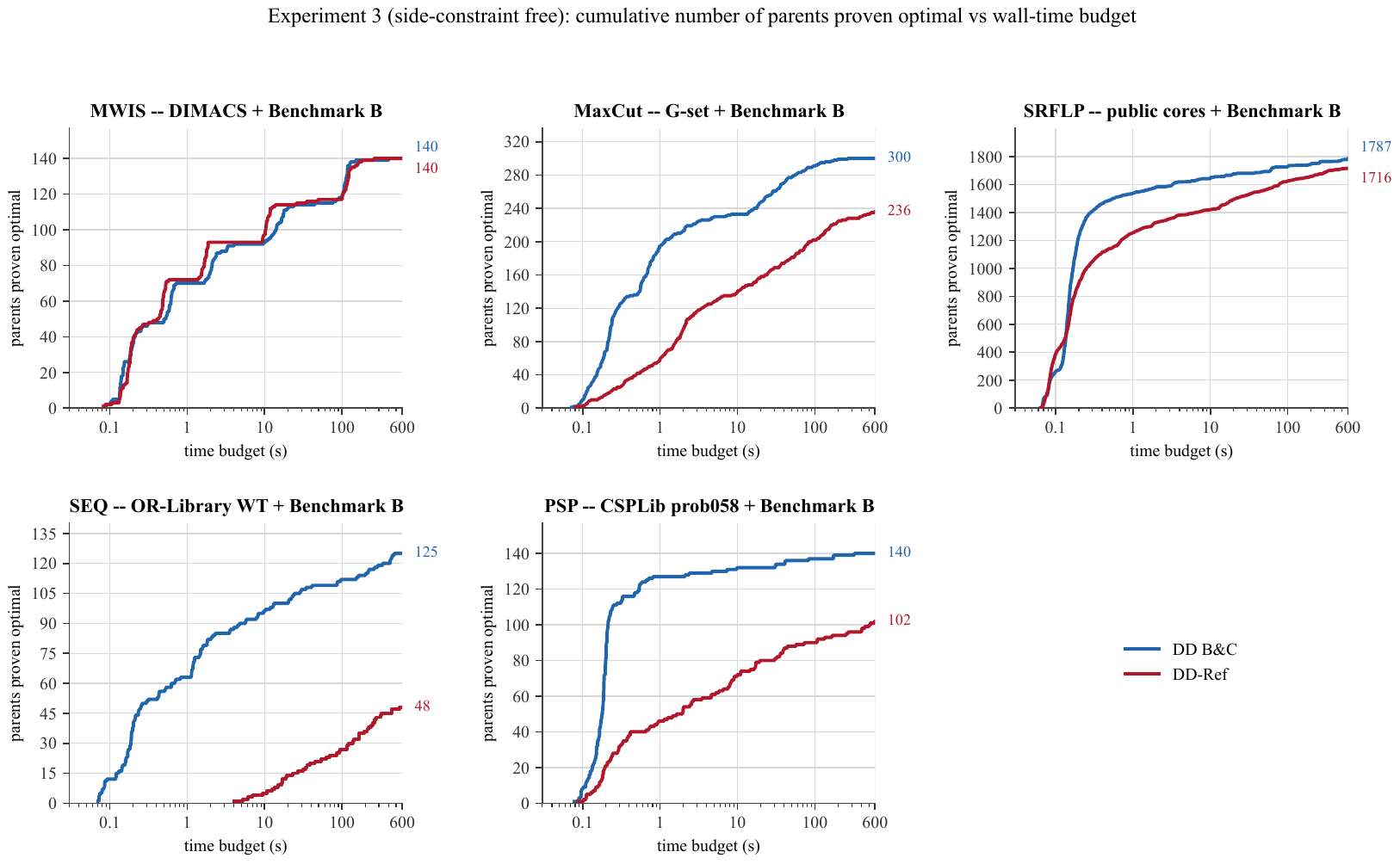}
\caption{Cumulative side-constraint-free (\(m_{\mathrm{side}}=0\)) proofs for DD~\BC and DD-Ref on 3,795 native Benchmark~A and~B parents within 600 seconds (logarithmic time axis). \label{fig:m0_cactus}}
\end{figure}

To assess whether the search structure of DD~\BC offers
computational advantages over traditional DD-based algorithms for pure combinatorial problems,
Experiment~3 compares DD~\BC with the reference DD-based \BB
algorithm (DD-Ref)~\citep{bergman2014optimization,bergman2016discrete,cire2013multivalued,coppe2022srflp,coppe2024caching}
in the absence of side constraints, i.e., \(m_{\mathrm{side}}=0\),
across all 3,795 native parents in Benchmarks~A and~B.
In these implementations, we treat the constraints of the IP
formulation that describe the core combinatorial structure
as side constraints within our DD~\BC framework.
Figure~\ref{fig:m0_cactus} reports the cumulative number of
instances solved to proven optimality by each method.
Overall, DD~\BC solves 2,492 parents to optimality, compared
with 2,242 for DD-Ref. Both methods solve 140 instances of MWIS,
while DD~\BC outperforms DD-Ref in the number of
instances solved across all remaining problem families:
300 versus 236 for MaxCut, 1,787 versus 1,716 for SRFLP,
125 versus 48 for SEQ, and 140 versus 102 for PSP.

Both methods start from the same initial primal solution. For
most instances solved exclusively by DD~\BC, DD-Ref has already
identified an optimal solution by the time limit but fails to
close the remaining optimality gap. The key distinction lies
in the ability of DD~\BC to exploit information beyond the
DD bound alone. Specifically, the partial-path filtering
framework incorporates the incumbent objective value into DD
construction, while the pruning rules exploit inequalities
from the IP formulation that are not necessarily captured
exactly by the relaxed DD. Consequently, DD~\BC requires
substantially fewer \BB nodes to establish optimality. For
instance, among the jointly solved MaxCut, SRFLP, and PSP
instances, DD-Ref explores several times as many nodes as
DD~\BC. Although the additional filtering and pruning operations
increase the computational cost per node, the resulting
reduction in search tree size more than offsets this additional
cost.

These results are particularly noteworthy because they demonstrate
that, even in the absence of additional side constraints, the
proposed framework can effectively exploit both the inequalities
describing the core combinatorial structure and the constraint
induced by the incumbent objective value by treating them as
side constraints and incorporating them into the partial-path
filtering and pruning procedures.
This approach can yield superior computational performance
relative to classical DD-based methods, which rely on the DD
representation of the combinatorial structure without explicitly
exploiting these inequalities during the search. More broadly,
these findings highlight the potential of integrating mathematical
programming formulations into DD-based \BB to enhance its
computational performance, even when the entire underlying
combinatorial requirements are represented by DDs.

\FloatBarrier

\subsubsection{Analysis samples, timing, and parameter sweeps in Experiments~1 and~2}
\label{app:e1e2_details}

We first account for the failed runs included in the denominators
of Experiments~1 and~2. Failures are recorded at the level of
individual solver runs, with every failed run classified as
unresolved. In Experiment~1, a total of 155 runs failed.
DD~\BC exceeded the allocated memory limit in 38 runs
(36 for MWIS and 2 for MaxCut), whereas SCIP exceeded the
memory limit in 108 runs (105 for SRFLP and 3 for MWIS).
An additional nine SCIP runs were terminated by the watchdog
after reaching the prescribed time limit but before recording
their results. In Experiment~2, eight SCIP runs were similarly
terminated by the watchdog, and results for two additional
SCIP runs are missing.

DD~\BC and SCIP were executed in separate batches, and
subsecond running times are particularly sensitive to variability
in process startup. Consequently, running-time comparisons for
cells solved by both methods in under one second should be
interpreted with caution, as they do not constitute comparisons
under identical execution conditions. For descriptive purposes,
two running times are classified as tied if their absolute
difference does not exceed 5\,\% of the smaller running time.

\begin{figure}[!htbp]
\centering
\includegraphics[width=0.9\textwidth]{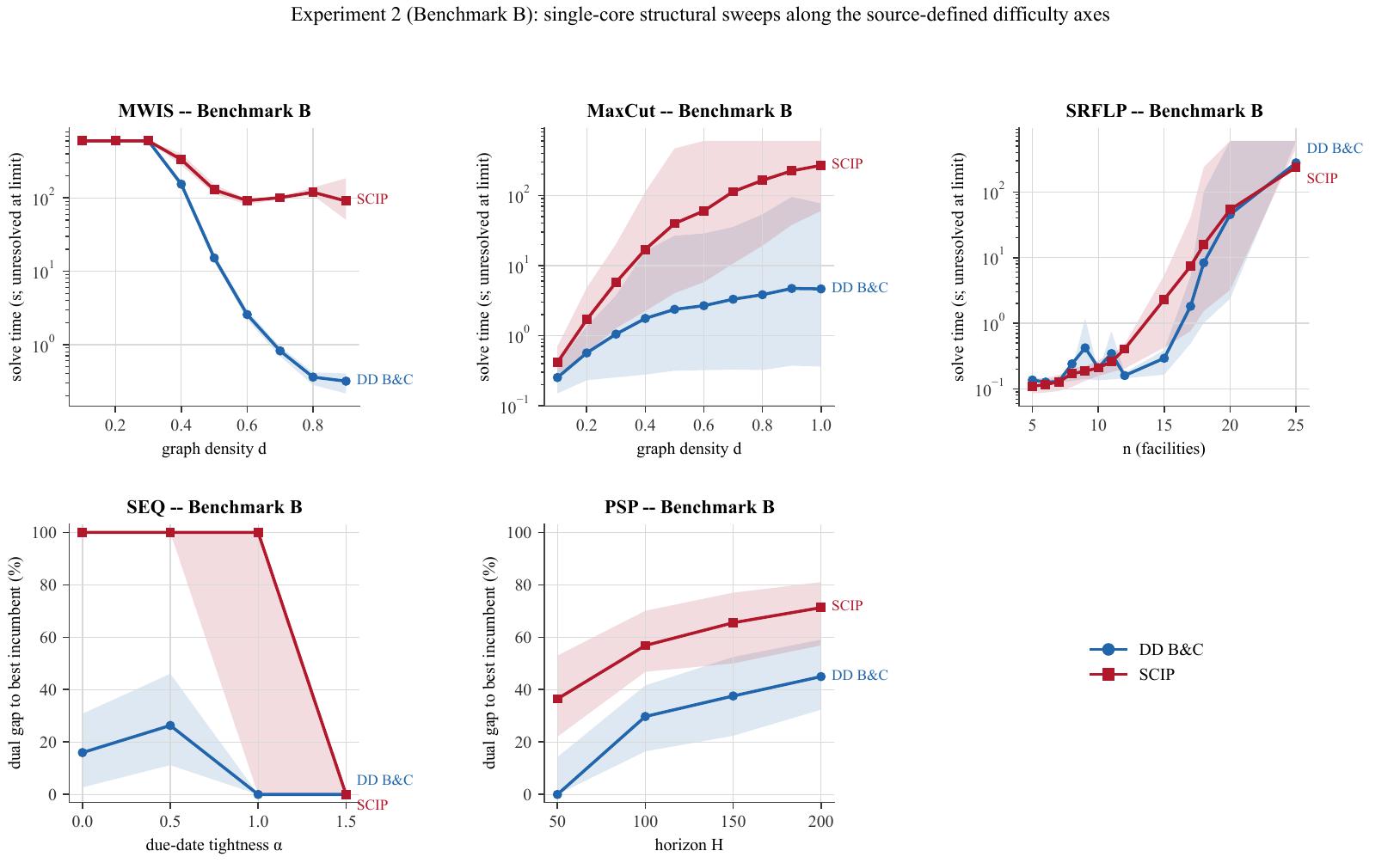}
\caption{Single-core structural sweeps against SCIP. MWIS, MaxCut, and SRFLP show geometric-mean wall time, with unresolved arms set to 600 seconds; SEQ and PSP show median dual gap to the best incumbent found by either solver. Bands give pointwise interquartile ranges. Lower values indicate better performance.\label{fig:benchmark_b_sweeps}}
\end{figure}

Following the original benchmark designs, we report in
Figure~\ref{fig:benchmark_b_sweeps} the computational performance
of both methods as a function of the defining parameter of each
problem family: graph density for MWIS and MaxCut, due-date
tightness for SEQ, the number of facilities for SRFLP, and the
planning horizon for PSP. These parameter sweeps provide insight
into how the relative performance of DD~\BC varies with the
underlying instance structure. For both MWIS and MaxCut, the
running-time advantage of DD~\BC over SCIP becomes increasingly
pronounced as graph density increases, albeit for different
reasons. For MWIS, the running time of DD~\BC decreases sharply
with increasing density, whereas for MaxCut, it increases at
a substantially lower rate than that of SCIP.

Because our algorithm relies on a graph-based DD representation, structural parameters of the underlying problem, such as graph density, directly influence the strength of the DD relaxation.
Compared with conventional LP relaxations, DD-based relaxations
can be more sensitive to these structural characteristics but
are also better positioned to exploit favorable problem
structures. In MWIS, for instance, selecting a vertex precludes
the selection of all its neighbors, thereby restricting subsequent
feasible choices more substantially in denser graphs. This
structural property can be exploited directly through the DD
representation. Consequently, as graph density increases,
DD~\BC yields tighter root-node bounds and explores substantially
fewer nodes, as observed in our computational experiments.

The SEQ and PSP panels of Figure~\ref{fig:benchmark_b_sweeps}
report the percentage optimality gap, computed as $100\max\left\{0,\frac{P^*-b}{|P^*|}\right\}$, where \(P^*\) denotes the best finite incumbent objective value obtained by either method and \(b\) denotes the lower bound obtained by the respective method for the minimization problem. Cells for which no finite \(P^*\) is available or for which \(P^*=0\) are excluded from the analysis, as are runs terminated by the watchdog. Missing lower bounds are assigned a value of zero.

\subsubsection{Side-constraint-free comparison with DD-Ref in Experiment~3}
\label{app:m0_ddref}

Experiment~3 compares DD~\BC with DD-Ref on all 3,795 native parents from Benchmarks~A and~B in the absence of side constraints (\(m_{\mathrm{side}}=0\)), using the common single-core experimental settings. Wherever possible, both methods employ the same DD construction and bound computation procedures. DD-Ref uses a fixed width of 64 across all problem families, whereas DD~\BC employs family-specific width settings.
For MWIS and SEQ, DD~\BC uses a width of 64, and for MaxCut,
it imposes a maximum width of 64. For SRFLP, DD~\BC uses a
width of 3 but constructs an exact DD when only a few
departments remain. For PSP, it uses a width of 4{,}096
when the planning horizon comprises at most 64 periods
and a maximum width of 64 otherwise.

A pair of runs is retained for comparison only if both runs
terminate with an admissible status, pass the shared-primal
and final-model verification checks, and report identical
initial bounds. A total of 145 pairs fail to satisfy these
criteria, and the corresponding parents are classified as
unproved for both methods. DD-Ref runs out of memory on
142 parents (120 MWIS, 17 MaxCut, and 5 SRFLP), whereas
DD~\BC runs out of memory on 42 parents (22 MWIS and
20 MaxCut). Of the 42 failures of DD~\BC, 39 coincide with
failures of DD-Ref, and the remaining three, all from MaxCut,
account for the other excluded pairs. In every excluded pair,
at least one method runs out of memory before reporting its
initial bound. No discrepancy in the reported initial bounds
is observed between any pair of completed runs.

\subsection{Parallelization settings in Experiment~4}
\label{app:parallel_equal_thread}

\paragraph{Cell selection.} Experiment~4 considers a subset of cells from Experiments~1 and~2 for which single-core DD~\BC proves optimality in strictly more than 60 and less than 600 seconds. Easier cells are excluded because, at 32~threads, their ideal running times would fall below the fixed computational costs associated with model construction, primal-start installation, and root-node processing, thereby limiting the meaningful assessment of
parallel scalability. For each problem family, we uniformly sample at random up to 100 eligible cells without replacement, using a fixed seed (\texttt{20260817}). Families with fewer than 100 eligible cells are included in their entirety, and a single parent
instance may contribute multiple cells. The initial sample
is drawn before any parallel experiments are conducted and
is updated once, following the same selection procedure,
when the final single-core results become available. The
resulting experimental cohort comprises 384 cells. The
numbers of selected cells and those retained for comparison
between both methods, respectively, are 73 and 73 for MWIS,
100 and 99 for MaxCut, 46 and 43 for SEQ, 100 and 85 for
SRFLP, and 65 and 65 for PSP.

\paragraph{Solvers and hardware.}  For FiberSCIP, we use the version released in the SCIP Optimization Suite~10.0.1~\citep{hojny2025scip}, comprising SCIP~10.0.1, UG~1.0.1, and SoPlex~8.0.1, with UG's default parameter settings, except that clique lifting for set-partitioning constraints is disabled, consistent with SCIP's default settings. This modification is necessary because UG's racing ramp-up phase enables clique lifting on some threads, which caused crashes in SCIP~10.0.1. DD~\BC
uses the software versions specified in Appendix~\ref{app:bench_settings}. Since the primary objective of Experiment~4 is to assess the parallel scalability of each
method, speedups are computed relative to the corresponding method's single-thread running time, thereby avoiding a direct cross-version comparison in the normalization.
Both methods receive identical problem instances and shared
primal-start solutions and follow the thread counts, numbers
of repetitions, and computational limits specified in Table~\ref{tab:common_run_settings}. To accommodate its larger memory requirements, FiberSCIP is allocated more memory than DD~\BC. %
Runs interrupted by cluster node failures or scheduler-imposed
time limits are repeated. Any other abnormal termination of a FiberSCIP run is classified as an out-of-memory failure if the allocated memory limit is exceeded, as a timeout if the 10,000-second solver time limit is reached, and as a technical failure otherwise.

\paragraph{Timeouts, failures, and retained cells.} A valid run that fails to prove optimality within 10,000 seconds
is classified as \emph{censored}, and its running time is set
to 10,000 seconds, representing a lower bound on its true
time to prove optimality. Out-of-memory terminations, other
technical failures, and missing repetitions do not provide
usable running times; consequently, the corresponding cells
are excluded from the sample of the respective method.
DD~\BC retains all 384 cells, whereas FiberSCIP loses 19 cells.
For 18 of these cells (15 SRFLP and 3 SEQ), at least one
32-thread run exceeds the allocated memory limit, while for
one MaxCut cell, an eight-thread run terminates abnormally
before reaching the time limit. On these 19 cells, DD~\BC
proves optimality in every run, whereas most FiberSCIP runs
reach the time limit. Excluding these cells therefore favors
FiberSCIP in the absolute running-time comparison.
Figures~\ref{fig:parallel_speedup} and~\ref{fig:parallel_abswall}
are based on the 365 cells retained for both methods.
The resulting common sample comprises 5,475 runs per method.
None of the DD~\BC runs is censored, whereas 1,964 FiberSCIP
runs are censored, including all 195 single-thread runs for
PSP. Censoring may distort the reported speedup in either
direction: replacing a censored single-thread running time
with the time limit underestimates the speedup, whereas
replacing a censored multithreaded running time with the
time limit overestimates it. The reported speedups for
FiberSCIP should therefore be interpreted in light of
these censoring effects.

\paragraph{Aggregation.} For a given cell \(i\), solution method, and thread count \(p\), let \(\overline{T}_i(p)\) denote the mean wall-clock running time across the three repetitions. We define the cell-level speedup as
\[
    S_i(p):=\frac{\overline{T}_i(1)}{\overline{T}_i(p)}.
\]
For each problem family and solution method, the figures report
the geometric means of the running times and speedups across
the corresponding cells, with shaded bands spanning the 25th
to the 75th percentiles to illustrate the variability in
performance across cells.

\subsubsection{Run-to-run repeatability}
\label{app:parallel_repeatability}

\begin{figure}[htbp]
\centering
\includegraphics[width=0.9\textwidth]{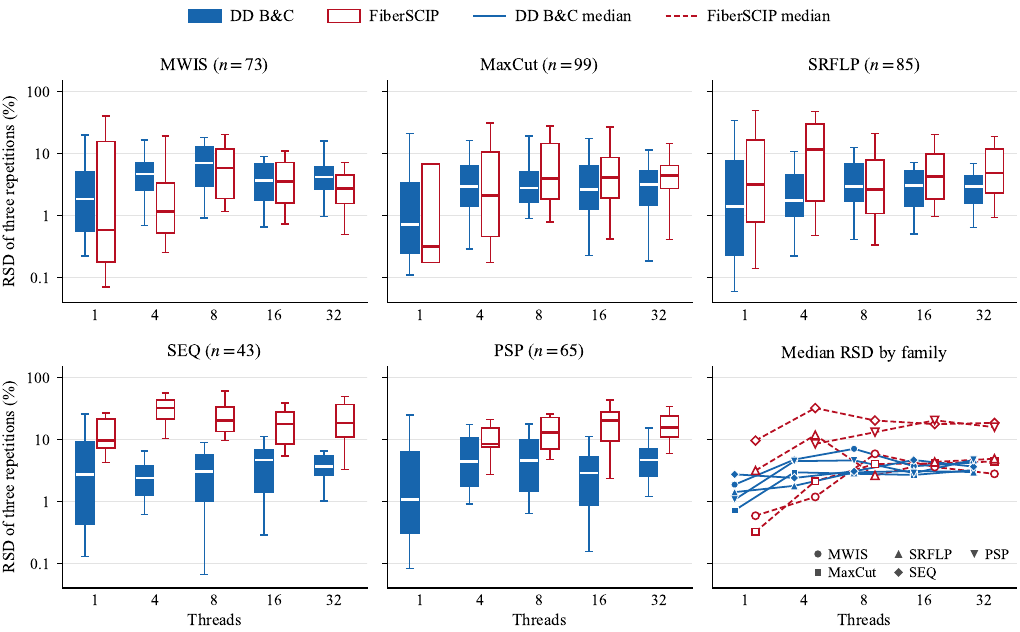}
\caption{Run-to-run variability in wall-clock running times across the three repetitions of each cell. Boxes span the 25th to 75th
percentiles of the cell-level RSDs, with horizontal lines
indicating the medians and whiskers extending to the 5th
and 95th percentiles. Cells with at least one censored
repetition are excluded; consequently, no single-thread box
is shown for FiberSCIP on PSP. The lower-right panel summarizes
the median RSD for each problem family and thread count.
Lower values indicate greater repeatability.\label{fig:parallel_repeatability}}
\end{figure}

Each cell in Experiment~4 is evaluated through three repeated runs at each thread count. We quantify run-to-run repeatability using the relative standard deviation (RSD), defined as $\mathrm{RSD}:=100\,s/\bar{x}$, where $\bar{x}$ and $s$ denote the sample mean and sample standard deviation, respectively, of the wall-clock running times or node counts across the three repetitions. Lower RSD values indicate greater repeatability. Figure~\ref{fig:parallel_repeatability} reports the RSD of wall-clock running times, while Table~\ref{tab:parallel_node_rsd} reports the RSD of node counts. Cells with at least one censored repetition are excluded from this analysis because their complete proof times are unavailable.

\paragraph{Wall-clock times.}
Figure~\ref{fig:parallel_repeatability} illustrates the
distributions of cell-level RSDs across problem families
and thread counts. Across all configurations, DD~\BC maintains
a low median RSD, ranging from 0.7\,\% to 7.0\,\%.
For SEQ and PSP, DD~\BC consistently exhibits greater
repeatability than FiberSCIP at thread counts ranging from
4 to 32. For MWIS, MaxCut, and SRFLP, the two methods exhibit
comparable levels of repeatability, with differences in
median RSDs generally below two percentage points.

\paragraph{Node counts and relation to run times.}
Table~\ref{tab:parallel_node_rsd} reveals that DD~\BC exhibits
nearly deterministic behavior in terms of the number of explored
nodes. Its node counts are identical across the three single-thread
repetitions for all 365~cells, and its median RSD remains at most
0.1\,\% at thread counts of four or higher. In contrast, at
these thread counts, FiberSCIP exhibits substantial variability
in node counts for SEQ (median RSDs ranging from 17\,\% to
26\,\%) and PSP (10\,\% to 22\,\%), and moderate variability
for MWIS (1.2\,\% to 6.0\,\%). For SRFLP, the variability
is concentrated primarily in the upper tail of the distribution,
with the 75th percentile ranging from 6\,\% to 11\,\%,
while the median remains close to zero, as it does for MaxCut.

In a parallel solver, interactions among threads through shared
data may occur at different times across runs, causing repeated
executions under identical settings to explore different search
trees and exhibit different running times. To account for this
variability, we perform three independent runs for each cell
at each thread count and report the mean values. DD~\BC
exhibits substantially greater stability in search tree size
than FiberSCIP. With four or more threads, the number of nodes
explored by DD~\BC remains nearly unchanged across the three
repetitions for every problem family, whereas FiberSCIP exhibits
considerable run-to-run variability, particularly for MWIS,
SEQ, and PSP.

This stability can be attributed to the algorithmic design of
DD~\BC. All workers select nodes from a single shared priority
queue ordered by DD bounds, with ties broken by insertion order,
and no randomized decisions are made during the search. Thus,
repeated executions differ primarily in the assignment of nodes
to workers, the timing of node insertions, and the propagation
of incumbent updates. Our computational results indicate that
these sources of nondeterminism have little impact on the size
of the search tree. In contrast, FiberSCIP begins with a racing
phase in which multiple SCIP instances with different parameter
settings compete. Both the outcome of this phase and the
subsequent distribution of subproblems among workers depend
on the timing of inter-worker communication, introducing
additional sources of run-to-run variability.

\begin{table}[!htbp]
\TABLE
{Run-to-run variability of node counts: median (75th~percentile) of the
cell-level RSD in percent.\label{tab:parallel_node_rsd}}
{\small\setlength{\tabcolsep}{5pt}
\begin{tabular}{@{}ll rrrrr@{}}
\toprule
 & & \multicolumn{5}{c}{Solver threads}\\
\cmidrule(l){3-7}
Family & Method & 1 & 4 & 8 & 16 & 32\\
\midrule
MWIS   & DD~\BC    & 0.0 (0.0)   & 0.1 (0.3)   & 0.0 (0.2)   & 0.0 (0.3)   & 0.0 (0.0)\\
       & FiberSCIP & 0.0 (0.3)   & 1.2 (3.8)   & 2.2 (5.2)   & 6.0 (12.1)  & 4.4 (11.4)\\
MaxCut & DD~\BC    & 0.0 (0.0)   & 0.0 (0.0)   & 0.0 (0.0)   & 0.0 (0.0)   & 0.0 (0.0)\\
       & FiberSCIP & 0.0 (0.7)   & 0.2 (0.3)   & 0.2 (2.4)   & 0.2 (2.9)   & 0.1 (0.4)\\
SRFLP  & DD~\BC    & 0.0 (0.0)   & 0.0 (0.0)   & 0.0 (0.0)   & 0.0 (0.0)   & 0.0 (0.0)\\
       & FiberSCIP & 0.0 (0.0)   & 0.0 (7.2)   & 0.0 (11.1)  & 0.0 (6.0)   & 0.0 (8.2)\\
SEQ    & DD~\BC    & 0.0 (0.0)   & 0.0 (0.0)   & 0.0 (0.0)   & 0.0 (0.0)   & 0.0 (0.0)\\
       & FiberSCIP & 10.5 (14.7) & 17.3 (35.0) & 26.3 (39.9) & 20.2 (34.5) & 23.3 (40.2)\\
PSP    & DD~\BC    & 0.0 (0.0)   & 0.0 (0.0)   & 0.0 (0.0)   & 0.0 (0.0)   & 0.0 (0.0)\\
       & FiberSCIP & --          & 10.3 (13.1) & 11.1 (18.7) & 22.2 (39.9) & 14.4 (30.8)\\
\bottomrule
\end{tabular}}
{Cells with a censored repetition are excluded. DD~\BC reports the nodes it explores whereas FiberSCIP reports UG's total node count.}
\end{table}

\subsubsection{Parallel mechanism telemetry}
\label{app:swfed_telemetry}

Theorem~\ref{thm:parallel_span} relates the parallel running
time~$T_p$ to the total work~$\mathcal{W}$ of the \emph{same}
$p$-worker execution. The speedup ratio~$T_1/T_p$, in contrast,
compares two \emph{distinct} executions: a $p$-worker execution
and a separate single-worker execution with running time~$T_1$.
Since a single worker processes nodes sequentially, $T_1$
essentially corresponds to the total node-processing time of
that execution. Substituting $T_p\approx\mathcal{W}/p$ yields $\frac{T_1}{T_p}\approx p\cdot\frac{T_1}{\mathcal{W}}$, which approaches the ideal speedup of~$p$ only when $\mathcal{W}\approx T_1$, i.e., when the aggregate node-processing time across the $p$ workers is approximately equal to that of the single-worker execution.

Two factors may cause $\mathcal{W}$ and $T_1$ to differ. First,
parallel execution may explore a different set of nodes because
differences in the timing of incumbent updates may lead to
different pruning decisions. Second, the processing time of
individual nodes may increase due to contention among workers
for shared memory resources. The computational results in
this appendix quantify both effects,
showing that, even with 32~threads, the number of DD builds
and the average time per build remain within 1.7\,\% and
7.1\,\% of their respective single-thread values.

To investigate the sources of parallel overhead discussed in Section~\ref{sec:parallel_correctness}, we compare matched
single-thread and 32-thread executions of DD~\BC on the cells considered in Experiment~4.
Specifically, we quantify changes in the total computational work and processing time per unit of work, as well as the proportions of worker time devoted to coordination and idling. We use the number of DD builds as a proxy for computational work and measure the busy time per unit of work as the aggregate node-processing time divided by the number of DD builds. Both quantities are normalized relative to their single-thread counterparts. The coordination and idle fractions measure the proportions of total worker time spent accessing and managing the shared search state and waiting for available nodes, respectively. Table~\ref{tab:parallel_mechanism}
summarizes these measurements.

These measurements characterize the distribution of computational
time during the parallel execution of DD~\BC. They cover only
the phase in which the \(p\) workers process nodes, with the
initial seed work recorded separately. The performance figures,
however, are based on the full end-to-end wall-clock running
times. The ratios of computational work and busy time per unit
of work, with the latter denoted by \(U_{32}\) at 32~threads,
jointly characterize changes in the total work term
\(\mathcal W\) of Theorem~\ref{thm:parallel_span}.

\begin{table}[!htbp]
\TABLE
{Parallel execution measurements at 32 threads.\label{tab:parallel_mechanism}}
{\small\begin{adjustbox}{max width=\textwidth}
\begin{tabular}{lrrrrr}
\toprule
Family & Cells & \shortstack{Computational work\\(1 thread $=1$)} & \shortstack{Busy time per work unit\\(1 thread $=1$)} & \shortstack{Coordination\\(\%)} & \shortstack{Idle\\(\%)} \\
\midrule
MWIS   &  73 & 0.988 & 1.047 &  0.8 & 0.1 \\
MaxCut & 100 & 1.000 & 1.028 &  2.8 & 0.0 \\
SEQ    &  46 & 1.006 & 0.974 &  1.3 & 1.6 \\
SRFLP  & 100 & 1.000 & 1.071 & 12.3 & 0.1 \\
PSP    &  65 & 0.983 & 0.970 &  0.5 & 0.4 \\
\bottomrule
\end{tabular}
\end{adjustbox}}
{Computational work and busy time per work unit are geometric means of per-cell median ratios. Coordination and idle entries are median percentages of total worker time, including busy, coordinating, and idle states.}
\end{table}

These measurements provide empirical insight into the three factors identified in Section~\ref{sec:parallel_correctness} as limiting parallel speedup: the total work \(\mathcal W\), the maximum parent--child chain time \(\mathcal D\), and the coordination overhead \(\Delta_p\).

\paragraph{Comparable total work.}
At 32~threads, the number of DD builds remains within 1.7\,\% of its single-thread value, while the node-processing time per DD build remains within 7.1\,\%. These results indicate that parallel execution neither substantially alters the amount of computational work performed nor introduces significant additional processing costs per unit of work.

\paragraph{Limited dependency-induced idling.}
Although our measurements do not explicitly track parent--child chains and therefore do not directly quantify \(\mathcal D\), the idle fraction provides an indirect measure of the extent to which chain dependencies limit parallel execution. Under the scheduling assumptions of Theorem~\ref{thm:parallel_span}, outside periods of coordination, a worker remains idle only when no unstarted node is available for processing. The observed idle fractions, which do not exceed 1.6\,\%, suggest that dependencies among node-processing tasks rarely prevent workers from performing useful computational work.

\paragraph{Low coordination overhead.}
Coordination accounts for only 0.5--2.8\,\% of total worker time across four problem families and 12.3\,\% for SRFLP, for which DD~\BC nevertheless achieves a speedup of 24.9 at 32~threads. Furthermore, the end-to-end running times underlying Figure~\ref{fig:parallel_speedup} include model loading, primal-start installation, root-node processing, and final verification, whose computational costs do not decrease proportionally with the number of threads. At 32~threads, when the overall running time is reduced to a few seconds, these fixed computational costs become relatively more significant and account for much of the remaining deviation from ideal linear speedup.

\paragraph{Telemetry runs.} The measurements cover all 384 cells at 1, 8, and 32~threads, with three repetitions per configuration, using the same executable and parameter settings as in Experiment~4. All 3,456 runs terminate with proven optimality. However, the single-thread runs exhibit greater variability: in 7.3\,\% of these runs, the busy time per unit of work exceeds 1.5 times that of the fastest run for the corresponding cell, whereas no such observation occurs at 8 or 32~threads. These unusually slow single-thread runs inflate the baseline processing time per unit of work, explaining why \(U_{32}\) falls below one for SEQ and PSP in Table~\ref{tab:parallel_mechanism}.

\paragraph{Memory diagnostics.}
\label{app:memory_diagnostics}

For DD~\BC, peak memory consumption is measured using the
peak resident set size reported by the solver upon termination.
Since FiberSCIP does not report this quantity, we use the
maximum resident set size recorded by Slurm at 30-second
sampling intervals, which may underestimate peak memory
consumption by missing transient peaks. In particular, a
FiberSCIP run lasting less than 30~seconds may terminate
before the first sample is collected, resulting in a
negligible reported memory value.
The memory statistics presented in
Section~\ref{sec:parallel_results} and
Figure~\ref{fig:parallel_memory} are therefore based on the
original cohort of 384 cells, including those subsequently
excluded from the paired running-time analysis. To ensure
a consistent comparison, we exclude from both methods the
815 of the 5,760 combinations of cell, thread count, and
repetition for which the corresponding FiberSCIP run lasts
less than 30~seconds. The 51 FiberSCIP
runs that exceeded their allocated memory limits were
terminated upon exceeding those limits; their recorded peak
memory values therefore constitute lower bounds on the
memory required to complete the corresponding runs.
In the single-thread configuration, DD~\BC consumes more
memory than FiberSCIP in 232 of the 1,004 retained
combinations, of which 195 correspond to MWIS. With four
or more threads, however, DD~\BC exhibits lower memory
consumption than FiberSCIP in every retained combination.

\FloatBarrier
\subsection{Instance design and run settings in Experiment~5}
\label{app:side_strength}

\paragraph{Instance design.}
From the 384-cell cohort of Experiment~4, we randomly select
50 distinct native parents, ten from each problem family,
using the fixed seed \texttt{20260927}. The resulting sample
comprises four parents from Benchmark~A and 46 from
Benchmark~B. The selection is made prior to conducting the
new experiments, and no parent is replaced based on the
observed results. Thus, the sample inherits the single-core
running-time eligibility criterion imposed in Experiment~4.

For each parent, we generate a new coefficient matrix comprising
50 side constraints using the family-specific side-constraint
generator employed in Experiment~4 with a new seed, discarding
the originally generated right-hand sides. Using a pool of
1,024 randomly generated native-feasible solutions, we calibrate
the right-hand sides jointly for all 50 constraints at three
strength levels, such that approximately 80\,\%, 50\,\%, and
20\,\% of the sampled solutions satisfy all 50 constraints,
corresponding to \emph{weak}, \emph{medium}, and \emph{strong}
side constraints, respectively. An instance with
\(m_{\mathrm{side}}\in\{1,10,20,30,40,50\}\) side constraints is constructed
by retaining the first \(m_{\mathrm{side}}\) rows of the coefficient matrix
and their corresponding right-hand sides at the designated
strength level. This construction ensures that the feasible
sets are nested with respect to both the number and the
strength of the side constraints.

To assess the achieved strength levels independently of the
calibration procedure, we generate a separate pool of 1,024
native-feasible solutions. At \(m_{\mathrm{side}}=50\), the average proportions
of solutions retained at the weak, medium, and strong levels
are 79.6\,\%, 49.5\,\%, and 20.1\,\%, respectively. The
corresponding proportions at \(m_{\mathrm{side}}=1\) are 99.2\,\%, 97.2\,\%,
and 92.8\,\%.

For each parent, we select a native-feasible solution that
satisfies all 50 side constraints at the strong level, without
optimizing its objective value. By the nesting property,
this solution is feasible for all 18 instances derived from
the same parent. We therefore use it as a common initial
incumbent across all combinations of constraint cardinality,
strength level, thread count, and repetition.

\paragraph{Run settings and analysis.}
We use the same DD~\BC executable, family-specific parameter settings, and DD widths as in Experiment~4, with \(p\in\{1,8,32\}\) solver threads, three repetitions per instance, and a solver time limit of 3,000 seconds. The parallel driver is employed even in the single-thread configuration (\(p=1\)) to maintain consistency across thread counts. The resulting experimental grid comprises \(50\times6\times3\times3\times3=8{,}100\) runs. All runs are conducted on the same computing cluster as in Experiment~4,
with threads and memory bound to a single processor socket. The execution order is randomized within each thread count to mitigate potential systematic effects.
Although jobs reserve the number of CPU cores required to secure their memory allocations, each run uses only the prescribed number of solver threads.

For parent \(i\), number of side constraints \(m_{\mathrm{side}}\), strength
level \(s\in\{\mathrm{weak},\mathrm{medium},\mathrm{strong}\}\),
and thread count \(p\), let \(\overline T_i(p,k,s)\) denote
the arithmetic mean of the running times across the three
repetitions. The corresponding speedup is defined as
\[
    S_i(p,k,s):=
    \frac{\overline T_i(1,k,s)}{\overline T_i(p,k,s)}.
\]
Runs that reach the time limit are included using their
observed running times. Consequently, when the single-thread
execution reaches the time limit but the corresponding
multithreaded executions do not, the computed speedup
provides a lower bound on the actual speedup. Out-of-memory
runs do not provide usable running times. If all three
repetitions of an instance at a given thread count terminate
due to insufficient memory, the corresponding speedup is
not computed. We report geometric-mean speedups within each
problem family and assign equal weight to the five families
when computing the overall geometric mean.

Two primary comparisons are specified prior to conducting
the experiments: (i) the paired change in 32-thread speedup
as the number of side constraints increases from \(m_{\mathrm{side}}=1\) to
\(m_{\mathrm{side}}=50\) at the strong level, and (ii) the paired change in
32-thread speedup as the constraint strength increases from
the weak to the strong level at \(m_{\mathrm{side}}=50\). For each comparison,
we construct a percentile-based 90\,\% bootstrap confidence
interval for the family-weighted mean of the log speedup
ratios, using 10,000 resamples of the parents within each
problem family and the fixed seed \texttt{20261008}.
The interval endpoints are then exponentiated to obtain
a confidence interval for the corresponding geometric-mean
speedup ratio. We declare the average speedups practically
equivalent only if the resulting confidence interval lies
entirely within the prespecified equivalence margins
\([1/1.10,1.10]\). The 50 parents constitute the sampling
units for statistical inference, whereas the repetitions
are used to account for run-to-run timing variability.

\FloatBarrier

\end{document}